\documentclass[11pt]{amsart}
\usepackage[margin=1.1in]{geometry}
\usepackage[T1]{fontenc}
\usepackage{lmodern,needspace}
\usepackage{amsmath,amssymb,amsthm}
\usepackage{xcolor}
\usepackage{hyperref}
\definecolor{links}{HTML}{0057B8}
\hypersetup{colorlinks=true,linkcolor=links,citecolor=links,urlcolor=links,
pdftitle={Left resolvents, spectral-radius attainment, and Fredholm complements},
pdfauthor={Yaashaa Golovanov},pdfsubject={Generalized inverses and common complements of operator ranges},
pdfkeywords={Left resolvent, common complement, spectral radius, Moore-Penrose inverse, Fredholm pair, Schatten class}}

\newtheorem{theorem}{Theorem}[section]
\newtheorem{lemma}[theorem]{Lemma}
\newtheorem{proposition}[theorem]{Proposition}
\newtheorem{corollary}[theorem]{Corollary}
\theoremstyle{definition}
\newtheorem{definition}[theorem]{Definition}
\newtheorem{example}[theorem]{Example}

\newtheorem{question}[theorem]{Question}
\theoremstyle{remark}
\newtheorem{remark}[theorem]{Remark}

\newcommand{\C}{\mathbb C}
\newcommand{\N}{\mathbb N}
\newcommand{\B}{B(H)}
\newcommand{\reg}{\operatorname{reg}}
\newcommand{\dist}{\operatorname{dist}}
\newcommand{\spann}{\operatorname{span}}
\newcommand{\dsum}{\dotplus}
\newcommand{\Ran}{\operatorname{Ran}}
\newcommand{\Ker}{\ker}
\newcommand{\codim}{\operatorname{codim}}
\newcommand{\Hol}{\operatorname{Hol}}
\newcommand{\GL}{\operatorname{GL}}
\newcommand{\ind}{\operatorname{ind}}
\newcommand{\ord}{\operatorname{ord}}
\newcommand{\germs}[2]{\mathcal O_{#1}(#2)}
\makeatletter
\renewcommand{\@setauthors}{
  \begin{center}
  \normalsize\authors\par
  \vspace{5pt}
  \small
  AMMOC---An International Math Circle in Honor of\par
  Vladimir Arnold and Jerrold Marsden\par
  \vspace{4pt}
  \href{mailto:golovanov@ammoc.org}{golovanov@ammoc.org}\par
  \href{https://orcid.org/0009-0004-4883-4095}{ORCID 0009-0004-4883-4095}\par
  \end{center}
}
\makeatother

\title[Left resolvents and spectral-radius attainment]{Left resolvents, spectral-radius attainment, and Fredholm complements}
\author{Yaashaa Golovanov}

\date{28 December 2026}

\begin{document}
\raggedbottom

\begin{abstract}
Let $A$ be a bounded Hilbert-space operator such that $\lambda I-A$ is surjective with one-dimensional kernel throughout a plane domain. Apostol and Clancey asked whether one vector must have nonzero orthogonal projection onto every such kernel. We give a counterexample on the unit disc with $A=T^*$. Here $T$ is multiplication by $z$ on the space of $f\in H^2$ satisfying $\sum_{j\ge1}w_j|f(1-2^{-j})|^2<\infty$, equipped with the graph norm. The required vector would be a zero-free function. For $\log w_j=2\cdot4^j$, a Poisson estimate rules out every such function.

The subnormal contraction $T$ admits a left resolvent near each compact subset of the disc and no generalized resolvent on the whole disc. The spectral radii of its left inverses form exactly $(1,\infty)$, answering Mbekhta's Problem 4 negatively. For arbitrary $0<w_j<\infty$, the reciprocal-radius supremum is attained precisely when $\sup_j 2^{-j}\log w_j<\infty$.

In three similar models of this counterexample, the polar isometry is a unilateral shift of multiplicity one and minimizes every approximation number of the error among isometries. The compression model shows that $T$ is similar to arbitrarily small rank-one perturbations of the shift.

A separate positive similarity of the unilateral shift answers Mbekhta's Problems 5--7 negatively. An extremal left inverse exists, but the Moore--Penrose inverse has larger spectral radius.

For a Banach-space operator, suppose a closed subspace forms a Fredholm pair with each pencil range on a connected open subset of the left resolvent set. We modify it in finitely many dimensions to obtain a common complement on a connected neighborhood of any prescribed nonempty compact subset. We count the rank-one divisions after normalization. The construction also applies under compact perturbations if the perturbed pencil remains injective on the compact set.
\end{abstract}

\maketitle
\enlargethispage{2pt}

\section{Introduction and notation}

Can analytic left inverses be chosen to satisfy the resolvent identity on an entire component of the left resolvent set? On a separable Hilbert space this is possible near every compact subset, but the weighted multiplication operator constructed here has no such resolvent on the whole unit disc. For a left-invertible operator, existence on the maximal centered disc is equivalent to attainment in the reciprocal-radius distance formula. This connects the global existence question with Mbekhta's Problem~4.

In the question of Apostol and Clancey \cite[p.~167]{AC1}, take $A=T^*$ and suppose $\lambda I-A$ is surjective with one-dimensional kernel on the unit disc. By the closed range theorem, $\Ker(\lambda I-A)^\perp=\Ran(\bar\lambda I-T)$. Thus a vector projects nontrivially onto every kernel precisely when it spans a common complement of these range hyperplanes.

In the example below, $\Ran(\mu I-T)$ consists of the functions vanishing at $\mu$. As $\bar\lambda$ runs through the disc, the projection question therefore asks whether the space contains a zero-free function.

All Banach spaces are complex. We write $B(X,Y)$ for the bounded linear operators from $X$ to $Y$, $B(X)=B(X,X)$, and $\Ker T$ and $\Ran T$ for the kernel and range of $T$. We use $\sigma(T)$, $\rho(T)$ and $r(T)$ for its spectrum, resolvent set and spectral radius. Operator-valued analyticity is in norm. Throughout the Hilbert-space part, $H$ denotes a separable infinite-dimensional Hilbert space. For $T\in\B$, the left spectrum $\sigma_\ell(T)$ consists of the $\lambda$ for which $\lambda I-T$ is not bounded below. We put $\rho_\ell(T)=\C\setminus\sigma_\ell(T)$.

We call $\lambda\mapsto\lambda I-T$ the operator pencil associated with $T$ and abbreviate $\lambda I-T$ to $\lambda-T$. Its range at $\lambda$ is $\Ran(\lambda-T)$. A Fredholm operator has closed range, finite-dimensional kernel and finite-dimensional cokernel. Its index is the dimension of its kernel minus the codimension of its range.

A closed subspace $N$ is a common complement of a family of closed subspaces $M(\lambda)$ in a Banach space $X$, for $\lambda\in U$, if $X=M(\lambda)\dsum N$ for every $\lambda\in U$. The same subspace $N$ must work for all parameters.

Allan's analytic left-inverse theorem, in the form recalled in \cite[p.~2949]{BM99}, gives an analytic $L:\rho_\ell(T)\to\B$ with $L(\lambda)(\lambda-T)=I$. A \emph{left resolvent} on an open $\Omega\subseteq\rho_\ell(T)$ is such a left-inverse function satisfying
\[
L(\lambda)-L(\mu)=(\mu-\lambda)L(\lambda)L(\mu)
\]
for $\lambda,\mu$ in the same component of $\Omega$.

A left resolvent on a connected domain has one fixed kernel, which complements every pencil range there. Conversely, one such complement determines a left resolvent. The algebraic argument in Section~\ref{sec:P4} therefore turns the question about inverse families into a question about a single subspace.

An \emph{inner inverse} of $A$ is an operator $G$ satisfying $AGA=A$. A \emph{generalized inverse}, also called a \emph{reflexive inverse}, is an inner inverse that satisfies $GAG=G$ as well. The regular set $\reg(T)$ consists of the $\lambda\in\C$ for which $\mu-T$ admits such an analytic generalized inverse in a neighborhood of $\lambda$. In an optimization over inner inverses we impose only the first equation. The generalized spectrum is $\sigma_g(T)=\C\setminus\reg(T)$ \cite{Apostol85,Mbekhta89}. One has $\C\setminus\sigma(T)\subseteq\rho_\ell(T)\subseteq\reg(T)$. If $0\in\reg(T)$ we put $d(T):=\dist(0,\sigma_g(T))$, the maximal radius of regularity of $T$. This radius is positive by openness. It is finite since otherwise (F6) below and invertibility for large $|\lambda|$ would force $\sigma(T)$ to be empty.

A \emph{generalized resolvent} is an analytic family $G(\lambda)$ of generalized inverses of $\lambda-T$ satisfying the same resolvent identity as $L$ for parameters in the same component. The analytic generalized inverse supplied by \cite[Theorem~2.5]{Apostol85} need not satisfy this additional identity.

Whenever a parameter set is assumed open and connected, it is also assumed nonempty. We use $\N=\{1,2,\ldots\}$, $\N_0=\{0,1,2,\ldots\}$, $\mathbb D=\{z:|z|<1\}$ and $\mathbb T=\{z:|z|=1\}$.

The symbol $\dsum$ denotes a topological direct sum. We specify orthogonality where it is used. For a vector $h$ and a bounded functional $\varphi$, $(h\otimes\varphi)x=\varphi(x)h$. In a Hilbert space we also write $h\otimes v$ when $\varphi(x)=\langle x,v\rangle$. Inner products are linear in the first variable.

Saphar asked whether a single continuous linear functional can be nonzero on every value of a holomorphic vector spanning the one-dimensional kernels of a surjective operator pencil \cite[p.~213]{Saphar65}. He also recorded Douady's example for an abstract analytic family of lines \cite[pp.~213--214]{Saphar65}. Apostol and Clancey formulated the Hilbert-space question in terms of orthogonal projections \cite[p.~167]{AC1}. Mbekhta asked for a generalized resolvent on the regular set satisfying the resolvent identity \cite[Conjecture (1), p.~100]{Mbekhta89}. On a separable Hilbert space, left resolvents exist near every compact subset of the left resolvent set \cite[Lemma 2.1]{BM99}. Appendix~\ref{app:hilbert} specifies the scope of this theorem.

Zem\'anek formulated the distance equality for left-invertible elements of a complex unital Banach algebra \cite[Conjecture 1, p.~102]{Zemanek94}. For operators on $H$, Badea and Mbekhta proved it \cite[Corollary 2.6]{BM99}. The general algebra formula is proved in \cite[Theorem~1.1]{GolRadius}. In the Hilbert-space setting Badea and Mbekhta obtain the following formula for inner inverses.

\begin{enumerate}
\item[(F1)] \cite[Theorem 2.3]{BM99} If $0\in\reg(T)$ then $d(T)=\sup\{1/r(S): TST=T\}$.
\end{enumerate}
We call an inner inverse $S$ extremal if it attains the supremum in (F1), that is, $1/r(S)=d(T)$.

The reduced minimum modulus is
\[
\gamma(T)=\inf\{\|Tx\| : \dist(x,\Ker T)=1\}
\]
with $\inf\varnothing=+\infty$ and hence $\gamma(0)=+\infty$. One has $\gamma(T)>0$ if and only if $\Ran(T)$ is closed.

\Needspace{4\baselineskip}
For closed-range $T$, the Moore--Penrose inverse $T^+$ is characterized by
\[
TT^+T=T,\quad T^+TT^+=T^+,\quad (TT^+)^*=TT^+,\quad (T^+T)^*=T^+T,
\]
and $\gamma(T)=1/\|T^+\|$, with $1/0=+\infty$. See \cite[Theorem 6]{HarteMbekhta} and \cite[Theorem 2(2.2)]{HarteMbekhtaII}.

A positive similarity means conjugation by a positive invertible operator.

Problem 3.5 of \cite{BM97} asks when the supremum in (F1) is attained under the Fredholm hypotheses of its Theorem 3.1. Problem 4 of \cite{Mbekhta02} asks for attainment for all bounded Hilbert-space operators with $0\in\reg(T)$. We consider the following four questions from \cite[\S4, pp.~245--246]{Mbekhta02}, each under the hypothesis $0\in\reg(T)$:

\begin{enumerate}
\item[\textbf{P4.}] Is the supremum in (F1) attained?
\item[\textbf{P5.}] Is $\lim_{n}\|(T^n)^{+}\|^{1/n}=\lim_n\|(T^{+})^n\|^{1/n}$?
\item[\textbf{P6.}] Is $\|e^{A}T^{+}e^{-A}\|=\|(e^{A}Te^{-A})^{+}\|$ for every $A=A^*\in\B$?
\item[\textbf{P7.}] Is $d(T)=\sup\{1/\|e^{A}T^{+}e^{-A}\|: A=A^*\in\B\}$?
\end{enumerate}
In the remarks following Problems~5 and~7, Mbekhta observes that P5 implies P4 with $d(T)=1/r(T^+)$ and that P6 implies P7 \cite[p.~246]{Mbekhta02}. Indeed, under P6 the Moore--Penrose norm formula changes the supremum in P7 into the one in (F5) below. Lemma~\ref{lem:equiv} identifies P5 and P7 for each fixed $T$.

We write $H^2=H^2(\mathbb D)$ for the scalar Hardy space, $H^2(E)$ for its version with coefficients in a Hilbert space $E$, and $H^\infty(\mathbb D)$ for the bounded analytic functions on $\mathbb D$. We use the usual Hardy norm with normalized boundary measure $d\theta/(2\pi)$.

The unilateral shift $U_+$ acts on the orthonormal basis $e_1,e_2,\ldots$ by $U_+e_n=e_{n+1}$. For a compact operator $K$, its singular values $s_n(K)$, $n\ge1$, are ordered nonincreasingly, counted with multiplicity and continued by zeros when necessary. For $p>0$, $\mathcal S_p$ denotes the compact operators whose singular values have summable $p$th powers.

An isometry $V$ is pure if $\bigcap_{n\ge1}\Ran V^n=\{0\}$; its defect is $\dim\Ker V^*=\codim\Ran V$. For a Hilbert-space operator $A$ we write $|A|=(A^*A)^{1/2}$. A subnormal operator is the restriction of a normal operator to a closed invariant subspace.

Our first operator answers P4 negatively. Its adjoint answers the projection question of Apostol and Clancey \cite[p.~167]{AC1}.

For this construction, the pencil ranges will be the hyperplanes of functions vanishing at the corresponding parameter. A common complementary line must therefore be spanned by a zero-free function. We add weighted point evaluations to the $H^2$ norm so as to exclude zero-free members while retaining division by linear factors at zeros of functions in the space. The samples form a Blaschke sequence, so the multiples of a Blaschke product vanishing at all samples remain in the space, however large the finite weights are. For a zero-free $f\in H^2$, a Poisson estimate bounds $-\log|f(1-2^{-k})|$ above by a function-dependent multiple of $2^k$. Logarithmic weights of order $4^k$ dominate this bound. This is one convenient choice. Proposition~\ref{prop:weight-threshold} gives the exact condition on the weights.

\Needspace{6\baselineskip}
\begin{theorem}[The weighted multiplication counterexample]\label{thm:A}
Let $\varrho_k=1-2^{-k}$ and $w_k=\exp(2\cdot4^{k})$ for $k\ge1$, and let $\mathcal H$ be the Hilbert space of all $f\in H^2$ with $\sum_k w_k|f(\varrho_k)|^2<\infty$, normed by $\|f\|^2=\|f\|_{H^2}^2+\sum_kw_k|f(\varrho_k)|^2$. Let $T=M_z$ be multiplication by the variable on $\mathcal H$. The following assertions hold.
\begin{enumerate}
\item $T$ is a contraction with $\|T\|=1$ and $T^*T\ge I/4$. For $|\lambda|<1$, $\lambda-T$ is injective with closed range of codimension one; for $|\lambda|=1$, $\lambda-T$ is not bounded below; for $|\lambda|>1$, $\lambda-T$ is invertible. Thus $\rho_\ell(T)=\reg(T)=\mathbb D\cup\{|\lambda|>1\}$ and $d(T)=\dist(0,\sigma_\ell(T))=1$.
\item $\{r(S):ST=I\}=(1,\infty)$. Hence $\sup\{1/r(S):ST=I\}=1$ is not attained. Every $S$ with $TST=T$ is a left inverse, so the supremum in \emph{(F1)} is not attained either. This gives a negative answer to \emph{P4} and a nonattaining example in the Fredholm setting of \cite[Problem 3.5]{BM97}, already with $\lambda-T$ Fredholm of index $-1$ for $|\lambda|<1$.
\item $T$ has no left resolvent, and no generalized resolvent, on the open unit disc $\mathbb D$, which is a connected component of $\rho_\ell(T)=\reg(T)$. In particular there is no left resolvent on $\rho_\ell(T)$ and no generalized resolvent on $\reg(T)$.
\item $T$ is subnormal and unitarily equivalent to $U_++K$ for some $K\in\bigcap_{p>0}\mathcal S_p$. Its polar isometry $V=T|T|^{-1}$ is pure, has defect one, and satisfies $T-V\in\mathcal S_p$ for every $p>0$.
\end{enumerate}
\end{theorem}

Apostol and Clancey ask whether, given a connected open set $\Omega$ on which $\lambda-A$ is surjective with one-dimensional kernel, there must be one vector $y\in H$ whose orthogonal projection onto $\Ker(\lambda-A)$ is nonzero for every $\lambda\in\Omega$. Take $A=T^*$ from Theorem~\ref{thm:A} and $\Omega=\mathbb D$. The closed range theorem and part~(1) give surjectivity and
\[
\Ker(\lambda-T^*)=\C k_{\bar\lambda},
\]
where $k_a$ is the reproducing kernel of $\mathcal H$. The projection of $y$ onto this line is nonzero exactly when $y(\bar\lambda)\ne0$. Since every member of $\mathcal H$ vanishes somewhere in $\mathbb D$, no such $y$ exists. This answers the question as stated in \cite[p.~167]{AC1}.

This also realizes the obstruction in Saphar's earlier formulation. If $J:\mathcal H\to H^2$ is the inclusion, then $k_{\bar\lambda}=J^*\sum_{n\ge0}\lambda^n z^n$ is a nowhere vanishing holomorphic choice of kernel vector. The series converges in norm locally uniformly. Every continuous linear functional has the form $x\mapsto\langle x,y\rangle$, and its value at $k_{\bar\lambda}$ is $\overline{y(\bar\lambda)}$.

The remark preceding the question concerns the exceptional set in \cite[Theorem~1]{AC1}. Can it always be omitted? For $T$ itself, every point of $\mathbb D$ is a regular Fredholm point, since $\lambda-T$ has nullity zero and range codimension one throughout the disc. In the convention of \cite[p.~163]{AC1}, a generalized inverse $G(\lambda)$ would satisfy $G(\lambda)(\lambda-T)=I$ by injectivity. A generalized resolvent on all regular Fredholm points would therefore restrict to a left resolvent on $\mathbb D$, contrary to Theorem~\ref{thm:A}(3). Thus exceptional points are sometimes unavoidable. Part~(3) also disproves the global existence assertion in \cite[Conjecture (1), p.~100]{Mbekhta89} on a single component of the regular set.

For each compact subset of $\mathbb D$, a Blaschke product formed from sufficiently late samples has no zeros on a smaller concentric disc containing that compact set and spans a common complement there. No single line works on the whole unit disc.

The obstruction can also be deduced from the graph of Agler and McCarthy \cite[Example~2.6]{AM98} and from a specific choice of the paired Blaschke products of Vasyunin and Makarov \cite[\S3.6(2)]{VM86}. Their problems concern cyclicity and quasisimilarity, respectively. Section~\ref{sec:codim1} gives the deduction and identifies a single similarity class in these constructions. The obstruction persists under similarity. How closely can each representative be approximated by a shift? Theorem~\ref{thm:three-norms} shows that the optimal errors, measured by approximation numbers, are asymptotic to $2^{-n}$ in the discrete model. In the continuous model their negative logarithms grow on the scale of $\sqrt n$. In the compression model only the first error is nonzero.

The same distinction between similarity and the inner product leads to a different question. When a left inverse attains the optimal spectral radius, must the orthogonal choice do so? A positive similarity of the unilateral shift transports an extremal left inverse, but the Moore--Penrose inverse of the resulting operator has larger spectral radius.

\begin{theorem}[Failure of P5, P6 and P7]\label{thm:B}
For each $T\in\B$ with $0\in\reg(T)$, \emph{P5} and \emph{P7} are equivalent. For every $c>1$ there is a positive similarity $T$ of the unilateral shift for which \emph{P5}, \emph{P6} and \emph{P7} all fail. For this operator $d(T)=1$ and $r(T^{+})=c$. The two limits in P5 are $1$ and $c$, respectively, and the supremum in P7 is $1/c$. The supremum in \emph{(F1)} is attained, but $T^{+}$ does not attain it.
\end{theorem}

The weighted example separates existence on a whole component from existence near compact subsets. Our positive Banach-space result starts with a closed subspace whose intersection with each pencil range is finite-dimensional and whose sum with that range is closed of finite codimension. The task is to correct these failures of being a complement near a prescribed compact set.

The \emph{hyper-range} of $A$ is $\bigcap_{n\ge1}\Ran A^n$. An operator is \emph{Kato} if its range is closed and its kernel lies in its hyper-range. It is \emph{Saphar} if it admits a generalized inverse and its kernel lies in its hyper-range \cite[Definition~13.3 and pp.~130--131]{Muller}. The \emph{Saphar resolvent set} of $T$ consists of the $\lambda$ for which $\lambda-T$ is Saphar. Every left-invertible operator is Saphar. On a Hilbert space the Kato and Saphar conditions coincide, since a closed range gives a Moore--Penrose inverse and a generalized inverse $G$ makes $AG$ a projection onto the range.

The third result concerns the left-invertible case of M\"uller's question about generalized resolvents near compact subsets of the Saphar resolvent set \cite[Remark C.13.2, p.~147]{Muller}. M\"uller requires the identity for every pair of parameters. On a connected neighborhood this agrees with our convention after changing the signs of the pencil and its inverse. The centered-disc question in C.8.5 is distinguished from that broader problem in Section~\ref{sec:P4}. For a nonzero Banach space $X$ we let $\rho_\ell(T)$ be the set of $\lambda$ for which $\lambda-T$ is injective with closed complemented range, and set $\sigma_\ell(T)=\C\setminus\rho_\ell(T)$. Two closed subspaces $M,N$ of $X$ form a \emph{Fredholm pair} if $M\cap N$ is finite-dimensional and $M+N$ is closed of finite codimension. For $U\subseteq\rho_\ell(T)$, a closed subspace $N_0$ is a \emph{Fredholm complement of $T$ on $U$} if $(N_0,\Ran(\lambda-T))$ is a Fredholm pair for every $\lambda\in U$. It is exact at $\lambda$ when $X=\Ran(\lambda-T)\dsum N_0$.

A closed subspace $N$ is a \emph{finite-dimensional modification} of a closed subspace $N_0$ if $N\cap N_0$ has finite codimension in both $N$ and $N_0$. A one-dimensional removal passes to a closed hyperplane, and a one-dimensional addition adjoins a line as a direct summand. A \emph{rank-one replacement} retains a common closed hyperplane of the old and new subspaces.

Finite-dimensional removals and additions first make the given Fredholm complement exact at one point and normalize its index to zero. A local Schur reduction detects the remaining failures of exactness by isolated zeros of finite multiplicity. Each prescribed rank-one division lowers the total multiplicity on the compact set by one. When it reaches zero, we have one exact common complement near that set.

\Needspace{8\baselineskip}
\begin{theorem}[Summary of the Banach-space results]\label{thm:C}
Let $X$ be a nonzero Banach space, $T\in B(X)$, $U\subseteq\rho_\ell(T)$ open and connected, and $K\subset U$ compact.
\begin{enumerate}
\item If $T$ has a Fredholm complement $N_0$ on $U$, then $T$ has a left resolvent on a connected open neighborhood of $K$ in $U$. Its kernel is a \emph{finite-dimensional modification} of $N_0$, obtained from $N_0$ by finitely many one-dimensional removals, additions, and replacements.
\item Suppose $T$ has a left resolvent on $U$ with kernel $N_0$, $C\in B(X)$ is compact and $\lambda-(T+C)$ is injective for every $\lambda\in K$. If $K\ne\varnothing$, then $T+C$ has a left resolvent on a connected open neighborhood of $K$ in $U$ with kernel a finite-dimensional modification of $N_0$.
\item Suppose $A\in B(X)$ has a left resolvent on every disc $\{|\lambda|<s\}$ with $0<s<\rho$, where $\rho>0$. If $C$ is compact, $B=A+C$, and $\lambda-B$ is injective for $|\lambda|<\rho$, then $\sup\{1/r(S):SB=I\}\ge\rho$. If also $\dist(0,\sigma_\ell(B))=\rho$, equality with that spectral distance follows. Banach-space shifts as defined in Section~\ref{sec:compact} satisfy the hypothesis on $A$.
\item $T$ has a left resolvent on a connected open neighborhood of $K$ contained in $U$ if and only if $T$ has a Fredholm complement on such a neighborhood.
\end{enumerate}
\end{theorem}

For nonempty $K$, part~(2) still holds if $N_0$ is only a Fredholm complement of $T$ on $U$. We give the argument after Corollary~\ref{cor:compact}. In part~(3) we can also control the kernel on each smaller disc, as stated in Corollary~\ref{cor:zemanek}.

Part (4) concerns the left-invertible instance of the Banach-space problem in \cite[C.13.2]{Muller}. The initial complement and the range codimension may be infinite; the Fredholm-pair hypothesis makes the intersection and the quotient by the sum finite-dimensional. Existence of the finite-dimensional modification also follows from the Fredholm-pencil theorem of Badea and Mbekhta \cite{BM01}, as we explain after Theorem~\ref{thm:fredholm}. Our proof in $X$ counts the divisions. For antecedents of the division step see \cite[Lemma~5]{Saphar65}, \cite[Lemma~3.3]{Mbekhta95} and \cite[proof of Theorem~4.2]{BM01}. Section~\ref{sec:open} applies the annular example of \cite[Theorem~1.1]{GolCompact} to show that even on a neighborhood of a compact set an initial Fredholm complement need not exist.

The following distinctions organize the Hilbert-space part. Here $T$ is left invertible, $d=d(T)$, and $\Omega$ is the component of $\rho_\ell(T)$ containing zero.
\begin{center}
\small
\begin{tabular}{@{}p{.29\textwidth}p{.66\textwidth}@{}}
\textbf{Assertion} & \textbf{Choice of resolvent} \\
Equality in (F1) & A left resolvent can be chosen separately on each smaller centered disc. \\[3pt]
Attainment in (F1) & One left resolvent on the whole disc $|\lambda|<d$; equivalently, one common complement there. \\[3pt]
Compact-set existence & For each compact $K\subset\Omega$, a left resolvent near $K$, which may depend on $K$. \\[3pt]
Whole-component existence & One left resolvent on all of $\Omega$.
\end{tabular}
\end{center}
The centered-disc equivalences are proved in Section~\ref{sec:P4}. The Hilbert compact-set assertion is \cite[Lemma 2.1]{BM99}.

Section~\ref{sec:P4} develops the common-complement criterion. Section~\ref{sec:codim1} proves the weighted counterexample, the exact weight criterion, geometric singular-value bounds and the full spectra of its left inverses. Appendix~\ref{app:metrics} proves the comparison of the three models. Sections~\ref{sec:equiv}--\ref{sec:counter} treat the Moore--Penrose questions and separate the converse implications among P4--P7. Section~\ref{sec:examples} gives classes with attainment.

The Banach-space argument in Sections~\ref{sec:fredholm}--\ref{sec:open} constructs the modified complement, derives the perturbation consequences and examines when an initial Fredholm complement exists. Readers interested in the division theorem can start at Section~\ref{sec:fredholm}. Sections~\ref{sec:jouk}--\ref{sec:fin} explain the special role of pencil ranges and give a finite-dimensional version of the argument.

We use the following facts about Hilbert-space operators.
\begin{enumerate}
\item[(F2)] (\cite[Theorems 3.2 and 2.7]{Apostol85}, \cite[Th\'eor\`eme 3.1 and Proposition 3.7]{Mbekhta89}) If $0\in\reg(T)$ then $d(T)=\lim_{n\to\infty}\gamma(T^n)^{1/n}$; moreover $0\in\reg(T^n)$ for all $n\ge1$.
\item[(F3)] $\reg(XTX^{-1})=\reg(T)$ for every invertible $X\in\B$. Hence, if $0\in\reg(T)$, then $d(XTX^{-1})=d(T)$.
\item[(F4)] (Rota \cite[Theorem 2]{Rota}, applied to $S/(r(S)+\varepsilon)$) For every $S\in\B$, $\inf\{\|XSX^{-1}\|: X \text{ invertible}\}=r(S)$, and the infimum may be taken over positive invertible $X=e^{A}$, $A=A^*$: if $X=U|X|$ is the polar decomposition then $\|XSX^{-1}\|=\||X|S|X|^{-1}\|$ (see also the proof of \cite[Th\'eor\`eme 2.1]{Mbekhta02}).
\item[(F5)] \cite[Th\'eor\`eme 2.1]{Mbekhta02} If $0\in\reg(T)$ then $d(T)=\sup\{\gamma(e^{A}Te^{-A}): A=A^*\in\B\}$.
\item[(F6)] (\cite[Corollary 12.4]{Muller}) $\dim\Ker(\lambda-T)$ and $\codim\Ran(\lambda-T)$ are constant on each connected component of $\reg(T)$. In particular, if $T$ is left invertible then the component of $\reg(T)$ containing $0$ lies in $\rho_\ell(T)$, so that $d(T)=\dist(0,\sigma_\ell(T))$; and if $T$ is invertible then $d(T)=\dist(0,\sigma(T))$.
\end{enumerate}

\smallskip
\noindent\emph{Related work on Problems 1--3.}
The companion paper \cite[Theorem~1.1 and \S\S1--2]{GolP1} answers Mbekhta's Problem~1 \cite[p.~245]{Mbekhta02} and Apostol's Questions~3 and~4 \cite[p.~293]{Apostol85} in the negative. Let $\pi$ be the quotient map from $\B$ onto the Calkin algebra, the quotient by the ideal of compact operators. A point $\lambda$ belongs to the essential regular set of $S$ if left multiplication by $\pi(\lambda-S)$ on this algebra is Kato. The operator $S$ constructed in \cite{GolP1} has zero in its essential regular set, yet no compact perturbation of $S$ is Kato.

Consequently zero lies outside $\reg(S+K)$ for every compact $K$. Indeed, if $0\in\reg(A)$ and $G(z)$ is an analytic generalized inverse of $z-A$ near zero, then $-AG(0)$ is a projection onto $\Ran A$. For $x\in\Ker A$, the expansion
\[
 [I-G(z)(z-A)]x=\sum_{n\ge0}z^n x_n
\]
has $x_0=x$ and takes values in $\Ker(z-A)$. Comparing coefficients gives $Ax_{n+1}=x_n$, hence $x=A^n x_n$ for every $n\ge1$. Thus $A$ is Kato.

A second companion paper \cite{GolP23} treats Problems~2--3, including hyper-range formulas and results obtained by adjoining finite-dimensional nilpotent summands. Our proofs of the answers to P4--P7 are independent of both papers.

\section{Attainment as a common-complement problem}\label{sec:P4}

We consider P4 for left-invertible operators; taking adjoints gives the right-invertible case. A left resolvent on the maximal centered disc requires one kernel complementing every pencil range there. By (F6) and \cite[Corollary 2.6]{BM99},
\begin{equation}\label{eq:left}
d:=\dist(0,\sigma_\ell(T))=\sup\{1/r(S):ST=I\}.
\end{equation}
If $ST=I$ and $|\lambda|<r(S)^{-1}$, then
\[
L(\lambda)=(\lambda S-I)^{-1}S
=-\sum_{n\ge0}\lambda^nS^{n+1}
\]
is a left inverse of $\lambda-T$. The series converges in norm on the displayed spectral-radius disc. Thus $r(S)^{-1}\le d$ independently of the existence part of \eqref{eq:left}.

The right resolvent set consists of the $\lambda$ for which $\lambda-T$ has a bounded right inverse. On an open subset of this set, a \emph{right resolvent} is an analytic family $R(\lambda)$ satisfying $(\lambda-T)R(\lambda)=I$ and the same resolvent identity for parameters in the same connected component.

On a connected component, the constant-range and common-complement characterizations of right resolvents are established in \cite[Lemmas 9.4--9.7, pp.~9--11]{AFHV}. Their left-sided Hilbert-space counterparts follow by adjoints. In particular, a family of bounded left inverses is a left resolvent if and only if its kernel is constant on each connected component; see also \cite[Corollary 2.6]{Mbekhta95} on a connected domain and \cite[p.~2959]{BM99}. We recall the algebraic proof, which also applies in Banach spaces under the stated complemented-range hypotheses. The resolvent identity implies $\Ker L(\mu)\subseteq\Ker L(\lambda)$, and interchange of the parameters gives equality. Conversely, if the kernel is a fixed complement $N$, then
\[
L(\lambda)[(\mu-T)-(\lambda-T)]L(\mu)
=L(\lambda)-L(\mu),
\]
since $I-(\mu-T)L(\mu)$ maps into $N$. Such a family is automatically analytic: near $\lambda_0$ the left inverse with kernel $N$ is uniquely
\[
[I+(\lambda-\lambda_0)L(\lambda_0)]^{-1}L(\lambda_0).
\]
Indeed, if $H=\Ran(\lambda-T)\dsum N$, the map $(\lambda-T)y+n\mapsto y$ is bounded by the bounded projection onto the range and the bounded inverse there. Conversely, a left inverse gives this decomposition by projection. The same proof applies in Banach spaces.

\begin{proposition}[Attainment as a common-complement problem]\label{prop:equiv}
Let $T$ be left invertible and let $d$ be as in \eqref{eq:left}. Write $D=\{|\lambda|<d\}$. The following are equivalent.
\begin{enumerate}
\item The supremum in \eqref{eq:left} is attained.
\item There is a left inverse $S_0$ of $T$ with $r(S_0)=1/d$.
\item There is a closed subspace $N\subseteq H$ with $H=\Ran(\lambda-T)\dsum N$ for every $\lambda\in D$.
\item $T$ has a left resolvent on $D$.
\item There is a Hilbert space $H'$ and an extension $\tilde T\in B(H\oplus H')$ of $T$, independent of $\lambda$, such that $\lambda-\tilde T$ is invertible for all $\lambda\in D$ and $(\lambda-\tilde T)^{-1}$ has the block form $\left(\begin{smallmatrix}L(\lambda)&0\\ *&*\end{smallmatrix}\right)$ with respect to $H\oplus H'$.
\end{enumerate}
\end{proposition}

The centered-disc attainment equivalence is recorded in \cite[Remark~2.4]{BM99}. The extension interpretation in \cite[Theorem~3.3]{BM99} assumes that the domain lies in $\rho_\ell(T)\cap\sigma(T)$. This holds when the common kernel is nonzero. We also include the invertible case and verify the endpoint with our sign convention $L(\lambda)(\lambda-T)=I$. Appendix~\ref{app:extension} gives the extension.

\begin{proof}
(1)$\Leftrightarrow$(2) is the definition. For (2)$\Rightarrow$(4), the formula $L(\lambda)=(\lambda S_0-I)^{-1}S_0$ defines a left inverse throughout the disc by the calculation at the start of the section. Its kernel is $\Ker S_0$, so the constant-kernel argument gives the resolvent identity.

For (4)$\Rightarrow$(3), the constant kernel $N$ is a complement because $(\lambda-T)L(\lambda)$ is the projection onto $\Ran(\lambda-T)$ along $N$.

For (3)$\Rightarrow$(2), let $L(\lambda)$ be the unique left inverse with kernel $N$. It is analytic by the local formula above. Put $S_0=-L(0)$. For each $0<s<d$, Cauchy's estimate applied to $L$ on $|\lambda|=s$ gives
\[
\|S_0^{n+1}\|\le M_s s^{-n},\qquad
M_s=\max_{|\lambda|=s}\|L(\lambda)\|.
\]
Indeed the local Taylor expansion is $-\sum_{n\ge0}\lambda^nS_0^{n+1}$. Thus $r(S_0)\le1/s$ for every $s<d$, and $r(S_0)\le1/d$. The reverse inequality was proved at the start of this section.

The construction proving (4)$\Rightarrow$(5) is given in Appendix~\ref{app:extension}. Finally, (5)$\Rightarrow$(4) follows by taking the upper-left block of the ordinary resolvent identity and using that $\tilde T$ extends $T$. The zero upper-right block removes the cross term.
\end{proof}

\begin{remark}[Left inverses of prescribed radius]\label{rem:rho}
The proof shows more: for any $0<\rho\le d$, a left inverse $S_0$ of $T$ satisfies $r(S_0)\le1/\rho$ if and only if $\Ker S_0$ is a common complement of $\{\Ran(\lambda-T)\}_{|\lambda|<\rho}$ if and only if $-S_0$ is the value at zero of a left resolvent on $\{|\lambda|<\rho\}$ (namely $\lambda\mapsto(\lambda S_0-I)^{-1}S_0$). We use this in Section~\ref{sec:codim1}. When we say that $T$ is left invertible on a set $U$, we mean that $\lambda-T$ has a bounded left inverse for every $\lambda\in U$, equivalently $U\subseteq\rho_\ell(T)$.
\end{remark}

\subsection*{Equality on smaller discs}

The preceding proposition requires one complement on the whole centered disc. We next separate that attainment requirement from the weaker equality of radii in a Banach algebra.

The following is the centered-disc part of Zem\'anek's equivalence \cite[Theorem 3, pp.~103--104]{Zemanek94}, written without his normalization of the left-invertibility radius. For an element $a$ of a unital Banach algebra, $\sigma_\ell(a)$ denotes the set of $z\in\C$ for which $a-z1$ has no left inverse. We include a proof.

\begin{proposition}[The centered-disc distance formula]\label{prop:disc}
Let $a$ be left invertible in a nonzero complex unital Banach algebra. Put
\[
d_a=\dist(0,\sigma_\ell(a)),\qquad R_a=\sup_{ba=1}r(b)^{-1},
\qquad D_t=\{z:|z|<t\}.
\]
Then $R_a\le d_a$, and the following are equivalent:
\begin{enumerate}
\item $R_a=d_a$;
\item for every compact $K\subset D_{d_a}$ there is a neighborhood of $K$ with an analytic $g$ satisfying $g(z)(a-z)=1$ and $g(z)-g(w)=(z-w)g(z)g(w)$ on each component.
\end{enumerate}
Moreover, existence near every compact subset of $D_{R_a}$ is automatic, independently of whether $R_a=d_a$.
\end{proposition}
\begin{proof}
If $ba=1$, then $b^na^n=1$ for every $n$, so $r(b)\ge1/\|a\|>0$. On $|z|<r(b)^{-1}$ put $g_b(z)=(1-zb)^{-1}b$. Since $b(a-z)=1-zb$, this is a left inverse. Subtraction of the two inverses of $1-zb$ and $1-wb$ gives $g_b(z)-g_b(w)=(z-w)g_b(z)g_b(w)$. This proves $R_a\le d_a$ and the last assertion: for a nonempty compact $K\subset D_{R_a}$ choose $b$ with $r(b)^{-1}>\max_K|z|$. The empty compact set is harmless. This also proves (1)$\Rightarrow$(2).

For (2)$\Rightarrow$(1), fix $0<s<d_a$ and apply (2) to $\overline{D_s}$. The component of the resulting neighborhood containing this disc carries $g$, and $b=g(0)$ satisfies $ba=1$. The resolvent identity, with either parameter zero, gives
\[
g(z)-b=z\,g(z)b=z\,bg(z),\qquad
(1-zb)(1+zg(z))=(1+zg(z))(1-zb)=1.
\]
Consequently $1-zb$ is invertible for $|z|\le s$. If $|\nu|>1/s$, then $z=1/\nu$ is in that disc and $b-\nu$ is invertible. Hence $r(b)\le1/s$ and $R_a\ge s$. Let $s\uparrow d_a$.
\end{proof}

\subsection*{Centered discs and larger domains}

\begin{remark}[Radius, attainment, and larger domains]\label{rem:muller}
Zem\'anek's original formulation normalizes the spectral-distance radius $d_a$ before introducing the unit disc \cite[p.~102 and Theorem 3]{Zemanek94}. His Conjecture 3 asks for a function analytic near each compact set, with the inverse and resolvent identities on that set. The neighborhood formulation in Proposition~\ref{prop:disc} is equivalent: the original condition may be applied to closed subdiscs, and the forward construction supplies both identities on a neighborhood. The disc printed in \cite[C.8.5, p.~83]{Muller} instead has radius $R_a$, for which the existence assertion is automatic by Proposition~\ref{prop:disc}. The coefficient criterion is \cite[Theorem 2, p.~103]{Zemanek94}, where the equivalence of the power-series and two-parameter conditions is attributed to Hille--Phillips. Under our operator convention, $L=-g$ and $L(\lambda)=-\sum_{n\ge0}\lambda^nS^{n+1}$ for $S=-L(0)$.

Equality of the two radii allows the inverse to depend on the smaller disc. Attainment requires one left resolvent on the whole centered disc, as in Proposition~\ref{prop:equiv}. Existence near arbitrary compact subsets of a component, as in \cite[C.13.2]{Muller}, can fail even for left-invertible pencils on an annulus \cite[Theorem~1.1]{GolCompact}.

The sentence after \cite[Problem 3.5]{BM97} concerns the whole set $\{\lambda\in\reg(T):\lambda-T\text{ is Fredholm}\}$, whereas \cite[Remark 2.4]{BM99} concerns the centered disc. To distinguish these domains, let $T_{\rm A}$ be the operator of Theorem~\ref{thm:A} and put $B=T_{\rm A}+2I$. Then $B$ is invertible and its inverse attains (F1) at zero, with $d(B)=1$. A generalized resolvent on the whole set $\{\lambda\in\reg(B):\lambda-B\text{ is Fredholm}\}$ would restrict to $2+\mathbb D$ and, after translation, give one for $T_{\rm A}$ on $\mathbb D$, contradicting Theorem~\ref{thm:A}.
\end{remark}

\begin{remark}[The common-complement reading]
Condition~(3) of Proposition~\ref{prop:equiv} identifies attainment with a single common complement on the whole maximal disc. On every smaller closed disc such a complement exists by \cite[Lemma 2.1]{BM99}. Uniform boundedness of the projections $Q(\lambda)$ onto $N$ along $\Ran(\lambda-T)$ up to the boundary is unnecessary. For the shift with $N=\C e_1$ and $e_1=1$ in $H^2$, we have $Q(\lambda)f=f(\lambda)1$. Thus $\|Q(\lambda)\|=(1-|\lambda|^2)^{-1/2}\to\infty$ as $|\lambda|\to1$. Theorem~\ref{thm:A} instead excludes any common complement on the whole disc.
\end{remark}

\begin{remark}[Compatibility on overlaps]\label{rem:compatibility}
The overlap argument in \cite[Lemma~2.4(1)]{FLF23} applies to a single generalized-inverse family satisfying the resolvent identity on two overlapping sets: its proof uses the same value at an overlap point. Local existence in \cite[Definition~1.2]{FLF23} does not ensure agreement of independently chosen families, so it does not by itself justify the finite-cover step in Lemma~2.4(2). For a prescribed family that is locally a resolvent on a connected domain, the kernel and range are locally constant, hence constant. Writing $G_\lambda=G(\lambda)$, we have
\[
 G_\lambda(\mu-T)G_\mu=G_\lambda,\qquad
 G_\lambda(\lambda-T)G_\mu=G_\mu .
\]
Indeed, $I-(\mu-T)G_\mu$ maps into the common kernel and $G_\lambda(\lambda-T)$ fixes the common range. Subtracting gives the identity globally. Theorem~\ref{thm:A} excludes an unconditional global-existence interpretation, even on the convex domain $\mathbb D$.
\end{remark}

\section{Codimension one: zero-free functions, and the proof of Theorem~\ref{thm:A}}\label{sec:codim1}

\subsection*{Common complements and zero-free functions}

Let $T\in\B$ be left invertible. Put $d=\dist(0,\sigma_\ell(T))>0$ and $D=\{|\lambda|<d\}$. Suppose $\codim\Ran(\lambda-T)=1$ for $\lambda\in D$.

A complement of a codimension-one range is a line. We therefore seek a single vector lying outside every range in the disc. Every functional that annihilates one of the ranges also vanishes on their common intersection. Passing to the quotient by that intersection makes the analytic representation below injective and preserves the existence of a common complement on this fixed disc.

For the weighted space of Theorem~\ref{thm:A}, the proof below establishes the range identity directly from point evaluation and division. That identity, Proposition~\ref{prop:equiv} and Remark~\ref{rem:rho} give the common-complement and spectral-radius conclusions without the general Cowen--Douglas representation. The representation explains why the same zero-free criterion applies to arbitrary codimension-one pencils after the quotient reduction.

\begin{lemma}[Reduction to zero intersection]\label{lem:H0}
Put $H_0:=\bigcap_{\lambda\in D}\Ran(\lambda-T)$. Then $H_0$ is closed and $T$-invariant, and the operator $\hat T$ induced by $T$ on $H/H_0$ is left invertible on $D$ with $\Ran(\lambda-\hat T)=\Ran(\lambda-T)/H_0$ of codimension one and $\bigcap_{\lambda\in D}\Ran(\lambda-\hat T)=0$. A closed subspace $N$ is a common complement of $\{\Ran(\lambda-T)\}_{\lambda\in D}$ if and only if $N\cap H_0=0$ and $(N+H_0)/H_0$ is a common complement of $\{\Ran(\lambda-\hat T)\}_{\lambda\in D}$.
\end{lemma}

\begin{proof}
For $\lambda\ne\mu$ in $D$ one has $\Ran(\lambda-T)+\Ran(\mu-T)=H$, since $x=\big((\lambda-T)x-(\mu-T)x\big)/(\lambda-\mu)$, and $\Ran(\lambda-T)\cap\Ran(\mu-T)=\Ran((\lambda-T)(\mu-T))$: if $(\lambda-T)a=(\mu-T)b$ then $(\lambda-T)(a-b)=(\mu-\lambda)b$, so $b\in\Ran(\lambda-T)$.

The subspace $H_0$ is closed, and $TH_0\subseteq H_0$ since $x=(\lambda-T)y$ gives $Tx=(\lambda-T)Ty$. To prove injectivity of the induced pencil, suppose $(\lambda-T)y\in H_0$. For every $\mu\ne\lambda$, $(\lambda-T)y\in\Ran(\lambda-T)\cap\Ran(\mu-T)=(\lambda-T)\Ran(\mu-T)$, so $y\in\Ran(\mu-T)$ by injectivity. To see that also $y\in\Ran(\lambda-T)$, let $P_\mu$ be the orthogonal projection onto $\Ran(\mu-T)$. Since $P_\mu=(\mu-T)[(\mu-T)^*(\mu-T)]^{-1}(\mu-T)^*$ and $(\mu-T)^*(\mu-T)$ is invertible and continuous in $\mu$, the map $\mu\mapsto P_\mu$ is norm continuous on $D$, and $y=P_\mu y$ for $\mu\ne\lambda$ gives $y=P_\lambda y$. Thus $y\in H_0$ and $\lambda-\hat T$ is injective. Its range is $\Ran(\lambda-T)/H_0$, closed of codimension one because $H_0\subseteq\Ran(\lambda-T)$.

For the last assertion, a complement of a codimension-one range is one-dimensional, so $N+H_0$ is closed and its image in the quotient is a complement there. Conversely, if $N\cap H_0=0$ and $(N+H_0)/H_0$ is a quotient complement, the quotient map identifies $N$ algebraically with a one-dimensional space. Thus $N$ is a line. For each $\lambda$, the quotient decompositions give $H=\Ran(\lambda-T)+N$, while $N\cap\Ran(\lambda-T)=0$ follows by first passing to the quotient and then using $N\cap H_0=0$.
\end{proof}

A representative of a generator of any complementary line in $H/H_0$ therefore spans a complementary line in $H$. We keep the original disc $D$ throughout this reduction. For instance, $T=2U_+\oplus I$ on $\ell^2\oplus\C$ has $d=1$. On the first summand the ranges correspond to functions vanishing at $\lambda/2$, so their intersection for $|\lambda|<1$ is zero by the identity theorem. Thus $H_0=0\oplus\C$ and the quotient has left-invertibility radius $2$.

We write $\Hol(U,E)$ for the $E$-valued analytic functions on $U$, $\Hol(U)=\Hol(U,\C)$, and $\GL(E)$ for the bounded invertible operators on a Banach space $E$.

Assume now that $H_0=0$. Since $\lambda-T$ is bounded below, $T^*-\bar\lambda$ is onto. Its kernel is the line $\Ran(\lambda-T)^\perp$. These lines span a dense subspace because the orthogonal complement of their span is $H_0$. As $D$ is invariant under conjugation, $T^*$ belongs to the Cowen--Douglas class $B_1(D)$ \cite[Definition~1.2]{CD}.

We need a nonzero vector $k_\lambda$ on each line, depending anti-holomorphically on $\lambda$ as in the Cowen--Douglas model \cite[\S\S1.10--1.15]{CD}. Here is a direct construction on the disc. We seek functionals $\ell(\lambda)$ annihilating $\Ran(\lambda-T)$. Differentiating $\ell(\lambda)(\lambda-T)=0$ suggests taking $\ell'=-\ell L$, where $L$ is Allan's analytic left inverse. Start with any nonzero $\ell_0$ annihilating $\Ran T$ and put
\[
 u_0=\ell_0,\qquad u_{n+1}(\lambda)=-\int_0^\lambda u_n(z)L(z)\,dz .
\]
For $|\lambda|\le s<d$, integration along the segment gives $\|u_n(\lambda)\|\le\|\ell_0\|(M_s|\lambda|)^n/n!$ with $M_s=\max_{|z|\le s}\|L(z)\|$. Hence $\ell=\sum_{n\ge0}u_n$ solves the equation. A zero would force all derivatives there to vanish, contrary to $\ell(0)=\ell_0$. The derivative of $\ell(\lambda)(\lambda-T)$ is zero and its value at zero is zero. Riesz representation now gives $\ell(\lambda)x=\langle x,k_\lambda\rangle$ with the required dependence.

Define
\[
\Gamma:H\to\Hol(D),\qquad(\Gamma x)(\lambda)=\langle x,k_\lambda\rangle,\qquad \mathcal H_T:=\Gamma(H)
\]
with the norm transported from $H$. The map $\Gamma$ is injective since the kernel vectors span a dense subspace. The bound $|(\Gamma x)(\lambda)|\le\|x\|\|k_\lambda\|$ gives bounded evaluation. Since $T^*k_\lambda=\bar\lambda k_\lambda$, we have $(\Gamma Tx)(\lambda)=\lambda(\Gamma x)(\lambda)$. Thus $\Gamma$ identifies $T$ unitarily with multiplication by $z$ on the reproducing kernel Hilbert space $\mathcal H_T$.

Moreover $\Gamma(\Ran(\lambda-T))=\{f\in\mathcal H_T: f(\lambda)=0\}$, i.e.\ $\mathcal H_T$ has the \emph{division property}: $f\in\mathcal H_T$, $f(a)=0$, $a\in D$ imply $f/(z-a)\in\mathcal H_T$ (indeed, the range identity yields $\Gamma^{-1}f=(a-T)y$ and hence $f=(a-z)\Gamma y$). The quotient at $z=a$ means its analytic extension, with value $f'(a)$.

In formulas on $\mathcal H_T$, we identify $H$ with $\mathcal H_T$ through $\Gamma$ and use the same symbol for an operator and its conjugate under $\Gamma$.

In the model, a complementary line is spanned by a function whose value is nonzero at the parameter in question. A single line works throughout the disc exactly when its spanning function is zero-free there. For a line complementing the range at the origin, a zero of its spanning function marks a parameter where the line lies in the range. The nearest zero therefore limits the centered open discs on which that line remains a complement. The following formula also accounts for the boundary of the original disc and for the case of no zeros.

\Needspace{6\baselineskip}
\begin{proposition}[Zero-free functions and attainment]\label{prop:zerofree}
Let $T\in\B$ be left invertible, $d=\dist(0,\sigma_\ell(T))$ and $D=\{|\lambda|<d\}$. Suppose that $\codim\Ran(\lambda-T)=1$ for every $\lambda\in D$ and that $\bigcap_{\lambda\in D}\Ran(\lambda-T)=0$. The following are equivalent:
\begin{enumerate}
\item there is a left inverse $S$ of $T$ with $r(S)=1/d$;
\item $T$ has a left resolvent on $D$;
\item $\mathcal H_T$ contains a function without zeros in $D$.
\end{enumerate}
More precisely, for $f\in\mathcal H_T$ with $f(0)\ne0$ let $S_f$ be the left inverse of $T$ whose kernel is $\Gamma^{-1}(\C f)$. Then every left inverse of $T$ is of this form and
\[
\frac1{r(S_f)}=\min\big\{d,\ \dist(0,Z(f))\big\},\qquad Z(f)=\{\lambda\in D: f(\lambda)=0\}.
\]
Here $\dist(0,\varnothing)=+\infty$.
\end{proposition}

\begin{proof}
A left inverse $S$ of $T$ is determined by its kernel, which is a complement of $\Ran(T)=\{f:f(0)=0\}$, i.e.\ a line $\C f$ with $f(0)\ne0$. Hence every left inverse is some $S_f$. By Remark~\ref{rem:rho}, for $0<\rho\le d$ one has $r(S_f)\le1/\rho$ if and only if $\C f$ complements $\Ran(\lambda-T)=\{g:g(\lambda)=0\}$ for all $|\lambda|<\rho$, if and only if $f$ has no zeros in $\{|\lambda|<\rho\}$. This gives the formula, and (1)$\Leftrightarrow$(2)$\Leftrightarrow$(3) follows.
\end{proof}

If $H_0\ne0$, use the representation $\widehat\Gamma$ of $\hat T$ on the original $D$. For $\Ker S=\C x$, the function $f=\widehat\Gamma(x+H_0)$ vanishes at $\lambda$ precisely when $x\in\Ran(\lambda-T)$. Remark~\ref{rem:rho} gives the same minimum formula for $1/r(S)$ with this $f$ and the original $d$.

We write $\delta_a f=f(a)$ for point evaluation.

\Needspace{6\baselineskip}
\begin{remark}[The spectrum of a left inverse]\label{rem:eigen}
The representation used in Proposition~\ref{prop:zerofree} also determines the spectrum of $S_f$ outside the closed disc of radius $1/d$. In $\mathcal H_T$ one has $S_fg=(g-(g(0)/f(0))f)/z$, so a nonzero $g$ satisfies $S_fg=\lambda g$ if and only if $(1-\lambda z)g(z)=(g(0)/f(0))f(z)$. In this case $g(0)\ne0$ and $g$ is a scalar multiple of $f/(1-\lambda z)$. Hence $\lambda$ is an eigenvalue if and only if $f/(1-\lambda z)\in\mathcal H_T$, which by the division property happens (for $1/\lambda\in D$) if and only if $f(1/\lambda)=0$.

Conversely, if $|\mu|<d$ and $f(\mu)\ne0$ then $\mu S_f-I$ is bijective. For injectivity, an element satisfying $x=\mu S_fx$ has a decomposition $x=\alpha f+zh$. The equation gives $(\mu-z)h(z)=\alpha f(z)$; evaluation at $\mu$ forces $\alpha=0$, hence $h=0$, so the kernel is zero.

For surjectivity, given $y$, the scalar $\alpha:=-y(\mu)/f(\mu)$ makes $y+\alpha f$ vanish at $\mu$. The division property therefore gives $h:=(y+\alpha f)/(\mu-z)\in\mathcal H_T$, and $x:=\alpha f+zh$ solves $\mu S_fx-x=y$. Hence $\sigma(S_f)\cap\{|\lambda|>1/d\}=\{1/a: a\in Z(f)\}$, and each point of this set is an eigenvalue: for $a\in Z(f)\setminus\{0\}$ the function $f/(z-a)$ is an eigenvector of $S_f$ for the eigenvalue $1/a$.

In this model every left inverse differs from a fixed one by an operator of rank at most one: after normalizing $f(0)=f_0(0)=1$, $S_f-S_{f_0}=((f_0-f)/z)\otimes\delta_0$, and P4 in codimension one asks whether a perturbation of this form can remove all eigenvalues outside the closed disc of radius $1/d$. The answer depends on the space.
\end{remark}

\subsection*{The weighted counterexample}

The weights must exclude zero-free functions without destroying the division property or the boundary spectrum. These requirements are compatible because the samples have no interior accumulation and form a Blaschke sequence. Division at a fixed interior zero changes the weighted sum by a bounded factor, apart from at most one finite term. Functions vanishing at every sample retain their $H^2$ norm and supply the boundary approximate eigenvectors. After these facts are established, the Poisson estimate gives the obstruction. Blaschke products formed from the samples beyond a finite index give complements on smaller discs.

\begin{proof}[Proof of Theorem~\ref{thm:A}]
\emph{(1)} Write $\ell^2(w)=\{(a_k):\sum_k w_k|a_k|^2<\infty\}$, with squared norm $\sum_k w_k|a_k|^2$. The map $f\mapsto(f,(f(\varrho_k))_k)$ is an isometry of $\mathcal H$ onto a subspace of $H^2\oplus\ell^2(w)$ which is closed (if $(f_n,(f_n(\varrho_k))_k)\to(f,(a_k)_k)$ then $f_n(\varrho_k)\to f(\varrho_k)$ for each $k$ by continuity of point evaluations on $H^2$, so $a_k=f(\varrho_k)$). Hence $\mathcal H$ is a separable Hilbert space with bounded point evaluations, continuously embedded in $H^2$. It is infinite-dimensional: multiplication by the inner function $B$ below embeds $H^2$ isometrically into $\mathcal H$.

\Needspace{5\baselineskip}
Since $1/2\le\varrho_k<1$,
\begin{equation}\label{eq:weighted-bounds}
\tfrac14\|f\|^2\le\|Tf\|^2
=\|f\|_{H^2}^2+\sum_k w_k\varrho_k^2|f(\varrho_k)|^2
\le\|f\|^2.
\end{equation}
Thus $T$ is a contraction and is bounded below. Let $B$ be the Blaschke product with zeros $\{\varrho_k\}$ (note $\sum(1-\varrho_k)<\infty$) and $B_{\ne j}$, $B_{>N}$ the Blaschke products with zeros $\{\varrho_k\}_{k\ne j}$, $\{\varrho_k\}_{k>N}$. All lie in $\mathcal H$ since only finitely many terms $w_k|f(\varrho_k)|^2$ are nonzero. The restriction of $T$ to $BH^2$ is isometric, so $\|T\|=1$. As $B_{\ne j}(\varrho_j)\ne0$ and $B(a)\ne0$ for $a\notin\{\varrho_k\}$, evaluation at every point of $\mathbb D$ is a nonzero functional on $\mathcal H$.

\emph{Division property.} Let $f\in\mathcal H$, $f(a)=0$, $a\in\mathbb D$, and $g=f/(z-a)$. Removing the inner factor $(z-a)/(1-\bar a z)$ and multiplying by $(1-\bar a z)^{-1}$ gives $g\in H^2$. Since $\varrho_k\to1\ne a$, we have $\delta:=\inf\{|\varrho_k-a|: \varrho_k\ne a\}>0$. Hence $\sum_kw_k|g(\varrho_k)|^2\le\delta^{-2}\sum_kw_k|f(\varrho_k)|^2+w_j|f'(\varrho_j)|^2$ (the last term only if $a=\varrho_j$) is finite, and $g\in\mathcal H$. Consequently $\Ran(\lambda-T)=\Ker\delta_\lambda$ is closed of codimension one for $\lambda\in\mathbb D$, and $\lambda-T$ is injective. Thus $\mathbb D\subseteq\rho_\ell(T)$, with $\lambda-T$ Fredholm of index $-1$.

For $|\lambda|>1$, the Neumann series makes $\lambda-T$ invertible because $\|T\|\le1$. For every $\lambda\in\mathbb T$ and $0<r<1$, set
\[
h_{r,\lambda}(z)=\frac{\sqrt{1-r^2}}{1-r\bar\lambda z},\qquad f_{r,\lambda}=B h_{r,\lambda}.
\]
The sample values of $f_{r,\lambda}$ vanish, and the inner-function isometry gives
\[
\|f_{r,\lambda}\|_{\mathcal H}=\|h_{r,\lambda}\|_{H^2}=1,\qquad
\|(\lambda-T)f_{r,\lambda}\|_{\mathcal H}^2
=\|(\lambda-z)h_{r,\lambda}\|_{H^2}^2=2(1-r).
\]
The last identity follows by expanding the geometric series (equivalently, $\langle zh_{r,\lambda},h_{r,\lambda}\rangle=r\lambda$). Thus every unit-circle point is an approximate eigenvalue, including $1$ and $-1$. Multiplication by $\lambda-z$ is injective on analytic functions, so the corresponding range is not closed. This proves (1). Also $\bigcap_{\lambda\in\mathbb D}\Ran(\lambda-T)=0$.

\emph{No zero-free function.} We first obtain an estimate for any zero-free $f\in H^2$. Since $f$ is holomorphic and zero-free on the simply connected domain $\mathbb D$, we may write $f=e^{g}$ with $g$ holomorphic, so $u:=\log|f|=\operatorname{Re}g$ is harmonic on $\mathbb D$. The $H^2$ bound controls the mean of the positive part of $u$ on concentric circles. Since the mean of the harmonic function $u$ is fixed, this also controls its negative part. The Poisson formula will turn that mean bound into a pointwise lower bound. Write $u^+=\max\{u,0\}$, $u^-=\max\{-u,0\}$ and $\log^+t=\max\{\log t,0\}$ for $t>0$. For $0<r<1$ the mean value property gives $\int_0^{2\pi}u(re^{i\theta})\,\tfrac{d\theta}{2\pi}=u(0)=\log|f(0)|$, while $u^{+}\le\log^{+}|f|\le\tfrac12\log(1+|f|^2)$ pointwise and, by the concavity of $\log$,
\[
\int_0^{2\pi}u^{+}(re^{i\theta})\,\tfrac{d\theta}{2\pi}\ \le\ \tfrac12\log\Big(1+\int_0^{2\pi}|f(re^{i\theta})|^2\,\tfrac{d\theta}{2\pi}\Big)\ \le\ \tfrac12\log\big(1+\|f\|_{H^2}^2\big).
\]
Hence $\int_0^{2\pi}u^{-}(re^{i\theta})\,\tfrac{d\theta}{2\pi}=\int_0^{2\pi}u^{+}(re^{i\theta})\,\tfrac{d\theta}{2\pi}-\log|f(0)|\le C_f:=\tfrac12\log\big(1+\|f\|_{H^2}^2\big)-\log|f(0)|$, uniformly in $r$. The Poisson kernel of the disc of radius $r$ satisfies $\frac{r-|z|}{r+|z|}\le\frac{r^2-|z|^2}{|re^{i\theta}-z|^2}\le\frac{r+|z|}{r-|z|}$, so the Poisson representation of the harmonic function $u$ on that disc gives, for $|z|<r$,
\[
u(z)\ \ge\ -\frac{r+|z|}{r-|z|}\int_0^{2\pi}u^{-}(re^{i\theta})\,\tfrac{d\theta}{2\pi}\ \ge\ -\frac{r+|z|}{r-|z|}\,C_f;
\]
letting $r\to1$ yields $\log|f(z)|\ge-2C_f/(1-|z|)$ on $\mathbb D$. For the weights of the theorem this implies $w_k|f(\varrho_k)|^2\ge\exp\big(2\cdot4^k-4C_f\,2^k\big)\to\infty$, which excludes $f$ from $\mathcal H$. Thus $\mathcal H$ contains no zero-free function.

\emph{(2), (3).} Every complement of $\Ran T=\Ker\delta_0$ is a line $\C f$ with $f(0)\ne0$. The range identity shows that this line complements $\Ran(\lambda-T)$ exactly when $f(\lambda)\ne0$. Proposition~\ref{prop:equiv} and Remark~\ref{rem:rho} therefore give the conclusions of Proposition~\ref{prop:zerofree} directly for this space. In particular, $r(S)>1$ for every left inverse $S$ (every $S$ with $TST=T$ is a left inverse since $T$ is injective), and $T$ has no left resolvent on $\mathbb D$. On the other hand $B_{>N}\in\mathcal H$ has nearest zero $\varrho_{N+1}$, so Proposition~\ref{prop:zerofree} gives
\[
r(S_{B_{>N}})=\frac1{\varrho_{N+1}}
=\frac1{1-2^{-(N+1)}}\downarrow1.
\] Thus $\sup\{1/r(S):ST=I\}=1$ (see also \cite[Corollary~2.6]{BM99}). Finally, a generalized resolvent $G$ on $\mathbb D$ would satisfy $(\lambda-T)[G(\lambda)(\lambda-T)-I]=0$, hence $G(\lambda)(\lambda-T)=I$ by injectivity, and would be a left resolvent. Hence none exists. Since $\mathbb D$ is a component of $\rho_\ell(T)=\reg(T)$, no left or generalized resolvent exists on $\rho_\ell(T)$ or $\reg(T)$. The full radius assertion in (2) follows from Corollary~\ref{cor:all-radii} below, and (4) follows from Proposition~\ref{prop:subnormal-schatten}.
\end{proof}

\begin{remark}[Zeros and compact subsets]\label{rem:robust}
Every nonzero function of the space in Theorem~\ref{thm:A} has infinitely many distinct zeros in $\mathbb D$: otherwise division by its finitely many zero factors, with their multiplicities, would yield a zero-free element of the same space. A function spanning the kernel of a left inverse is nonzero at zero. Remark~\ref{rem:eigen} therefore gives infinitely many eigenvalues of that inverse outside $\overline{\mathbb D}$; their accumulation points lie on $\mathbb T$.

Each compact subset of $\mathbb D$ is contained in a smaller disc and has a common complement, for example $\C B_{>N}$ for sufficiently large $N$. There is no common complement on the whole disc. The extension $\tilde T$ with $\sigma(\tilde T)=\sigma_\ell(T)$ supplied by Read's theorem, as recalled in \cite[Lemma 3.1 and \S3.2]{BM99}, gives an analytic left-inverse family by compressing its resolvent to the original Hilbert space, but that family cannot satisfy the resolvent identity here. Likewise the global analytic generalized inverse in \cite[Theorem 13.10]{Muller} does not settle existence with the resolvent identity. The nonexistence proof above uses only the inverse equations, the constant-kernel implication, division, and the Poisson estimate.
\end{remark}

\subsection*{The weight threshold and the radii of left inverses}

We keep the dyadic sample points fixed and now allow arbitrary individually finite positive weights. The range and spectral arguments above still apply. What can change is whether the space contains a zero-free function, and hence whether the reciprocal-radius supremum is attained. The criterion below compares the logarithmic growth of the weights with the reciprocal distance of the samples from the boundary. No monotonicity or uniform upper bound on the weights is assumed.

\begin{proposition}[The exact weight criterion]\label{prop:weight-threshold}
Let $\varrho_k=1-2^{-k}$, let $0<w_k<\infty$, and equip
\[
\mathcal H_w=\left\{f\in H^2:\sum_{k\ge1}w_k|f(\varrho_k)|^2<\infty\right\}
\]
with the graph norm $\|f\|_w^2=\|f\|_{H^2}^2+\sum_k w_k|f(\varrho_k)|^2$. For $T_w=M_z$ on $\mathcal H_w$ one has
\[
d(T_w)=1,\qquad \sup\{1/r(S):ST_w=I\}=1.
\]
The supremum is attained if and only if
\begin{equation}\label{eq:weight-threshold}
A_w:=\sup_{k\ge1}2^{-k}\log w_k<\infty.
\end{equation}
Equivalently, $\mathcal H_w$ contains a zero-free function if and only if \eqref{eq:weight-threshold} holds.
\end{proposition}

\begin{proof}
The graph, Blaschke-product, division, and boundary arguments in the proof of Theorem~\ref{thm:A} use only positivity and finiteness of each weight. Thus they give the same spectral sets and closed hyperplane ranges for $T_w$, and the tail products give the displayed supremum. Proposition~\ref{prop:zerofree} identifies attainment with the existence of a zero-free member.

If $f\in\mathcal H_w$ is zero-free, the Poisson estimate above gives $\log|f(\varrho_k)|\ge-2C_f2^k$ for a constant $C_f<\infty$. Since $w_k|f(\varrho_k)|^2\le\|f\|_w^2$, it follows that
\[
\log w_k\le4C_f2^k+\log\|f\|_w^2.
\]
After multiplication by $2^{-k}$, the right-hand side is uniformly bounded above. Hence $A_w<\infty$.

Conversely, suppose $A_w<\infty$. To offset the bound $\log w_k\le A_w2^k$, we seek zero-free decay on the same scale. The analytic function $(1+z)/(1-z)$ has positive real part on $\mathbb D$ and takes the value $2^{k+1}-1$ at $\varrho_k$. For a positive parameter $t$ we therefore put
\[
f_t(z)=\exp\left(-t\frac{1+z}{1-z}\right).
\]
Then $f_t$ is bounded by one and has no zeros. Moreover
\[
\log\bigl(w_k|f_t(\varrho_k)|^2\bigr)
\le (A_w-4t)2^k+2t,
\]
by the preceding value of the analytic function at the samples. We choose $t>\max\{A_w,0\}/4$, so the coefficient of $2^k$ is negative. Since $2^k\ge k$, the weighted series is bounded by a convergent geometric series. Thus $f_t\in\mathcal H_w$.
\end{proof}

For the weights in Theorem~\ref{thm:A}, $2^{-k}\log w_k=2^{k+1}\to\infty$. More generally, unboundedness above of $2^{-k}\log w_k$ is exactly the nonattaining regime; a limit of $+\infty$ is unnecessary.

The weight criterion decides whether a left inverse of spectral radius $1$ exists. To obtain any larger finite radius, the next argument first fixes the corresponding zero inside the unit disc, then chooses a Blaschke tail whose zeros lie farther from the origin. Multiplying that tail by the chosen linear factor makes this zero the nearest one.

\begin{corollary}[All spectral radii of left inverses]\label{cor:all-radii}
For the operators in Proposition~\ref{prop:weight-threshold},
\[
\{r(S):ST_w=I\}=
\begin{cases}
[1,\infty),&A_w<\infty,\\
(1,\infty),&A_w=+\infty.
\end{cases}
\]
In particular, the operator in Theorem~\ref{thm:A} satisfies $\{r(S):ST=I\}=(1,\infty)$.
\end{corollary}

\begin{proof}
The spectral-distance bound excludes radii below one, and Proposition~\ref{prop:weight-threshold} decides the endpoint. Given $R>1$, put $a=1/R$ and choose $N$ with $\varrho_{N+1}>a$. Then
\[
f(z)=(z-a)B_{>N}(z)\in\mathcal H_w,\qquad
f(0)=-aB_{>N}(0)\ne0,
\]
because $M_z$ is bounded. The nearest zero of $f$ to zero is $a$, so Proposition~\ref{prop:zerofree} gives $r(S_f)=R$.
\end{proof}

\subsection*{Perturbations of the unilateral shift}

Recording boundary and weighted sample values gives a normal extension. The distances $1-\varrho_k=2^{-k}$ control $I-T^*T$. Identifying the polar isometry with the unilateral shift also requires purity, proved below using hyponormality, $I-T^*T\in\mathcal S_1$ and the zero hyper-range.

\begin{proposition}[Subnormality and Schatten perturbations]\label{prop:subnormal-schatten}
The operator $T$ in Theorem~\ref{thm:A} is a subnormal contraction. Its polar isometry $V=T|T|^{-1}$ is pure, has range of codimension one, and satisfies
\[
T-V\in\mathcal S_p\qquad(p>0).
\]
Consequently there is a unitary $W:\mathcal H\to\ell^2(\N)$ such that
\[
WTW^*=U_++K,\qquad K\in\bigcap_{p>0}\mathcal S_p.
\]
Both $T$ and $V$ have left spectrum $\mathbb T$ and maximal centered regularity radius one. The reciprocal-radius supremum is attained for $V$ and not for $T$.
\end{proposition}

\begin{proof}
For $f\in\mathcal H\subset H^2$ let $f^*$ denote its boundary function in $L^2(\mathbb T,d\theta/(2\pi))$. Define $E:\mathcal H\to\ell^2$ and $J$ by
\[
Ef=(\sqrt{w_k}f(\varrho_k))_k,\qquad Jf=(f^*,Ef).
\]
Then $J$ is an isometry of $\mathcal H$ onto a closed subspace of $L^2(\mathbb T)\oplus\ell^2$. The normal contraction
\[
\mathcal N=M_\zeta\oplus\operatorname{diag}(\varrho_k)
\]
where $M_\zeta$ is multiplication by $\zeta$ on $L^2(\mathbb T)$, satisfies $\mathcal NJf=J(Tf)$, so it is a normal extension of $T$ under this identification. In particular $T$ is hyponormal: the compression formula for $T^*$ gives $\|T^*f\|\le\|\mathcal N^*Jf\|=\|Tf\|$.

The map $E$ is a contraction. Subtracting squared norms and polarizing gives
\begin{equation}\label{eq:weighted-defect}
D:=I-T^*T=E^*\Delta E,\qquad
\Delta=\operatorname{diag}(1-\varrho_k^2)
=\operatorname{diag}(2^{1-k}-4^{-k}).
\end{equation}
The geometric decay of the diagonal entries puts $\Delta$, and hence $D$, in $\mathcal S_p$ for every $p>0$. Here the ideal property follows directly from the singular-value bound for multiplication by bounded operators, also when $0<p<1$.

Put $A=|T|$. By \eqref{eq:weighted-bounds}, $A\ge I/2$, so $V=TA^{-1}$ is an isometry and $\Ran V=\Ran T$ has codimension one. Since $D=I-A^2$,
\[
A-I=-(I+A)^{-1}D,\qquad T-V=V(A-I),
\]
which proves the Schatten assertions for $T-V$.

Purity amounts to excluding the unitary summand in the Wold decomposition $V=U\oplus V_s$ on $\mathcal H_u\oplus\mathcal H_s$, where $U$ is unitary and $V_s$ is pure. The operators $D_{ij}:\mathcal H_j\to\mathcal H_i$, $i,j\in\{u,s\}$, are the blocks of $D$ in this decomposition. With $P=I-VV^*$, hyponormality gives
\[
Q:=T^*T-TT^*=P-D+VDV^*\ge0.
\]
Since $P$ vanishes on $\mathcal H_u$, the compression of $Q$ to that subspace is $UD_{uu}U^*-D_{uu}$. Here $D$ is trace class, and unitary conjugation preserves the trace of $D_{uu}$, so this positive compression has trace zero and must vanish. For $h\in\mathcal H_u$ we thus have $\|Q^{1/2}h\|^2=\langle Qh,h\rangle=0$. It follows that $Q\mathcal H_u=0$, so its off-diagonal block gives
\[
D_{us}=UD_{us}V_s^*=U^nD_{us}(V_s^*)^n\qquad(n\ge1).
\]
The unitary powers do not change norms, so $(V_s^*)^n\to0$ strongly implies $D_{us}=0$ by applying the displayed identity to each fixed vector. Since $D=D^*$ and $A=\sqrt{I-D}$, the space $\mathcal H_u$ reduces $D$, $A$, and $T$, and $T|_{\mathcal H_u}=U(A|_{\mathcal H_u})$ is invertible. Every vector in $\mathcal H_u$ therefore belongs to $\Ran T^n$ for every $n\ge1$. On the other hand,
\[
\bigcap_{n\ge1}\Ran T^n=\{0\},
\]
since a function in all these ranges vanishes to every order at zero. Therefore $\mathcal H_u=0$. The pure isometry $V$ has defect one, so it is unitarily equivalent to $U_+$; conjugating $T-V$ gives the asserted operator $K$.

The shift has left and generalized spectra $\mathbb T$, and its adjoint is a left inverse with spectral radius one. The final assertions now follow from the spectral and nonattainment conclusions proved above.
\end{proof}

Thus the existence of a left resolvent on the whole unit disc need not survive a perturbation in every Schatten class, even among bounded-below contractions with the same distance from zero to their left spectra. The compact-subset perturbation result below permits a different resolvent for each compact subset and is consistent with this failure on the whole disc.

The geometric estimates depend on the sample points, while attainment depends on the weights. The next corollary makes this distinction explicit for the entire weighted family.

\Needspace{11\baselineskip}
\begin{corollary}[Geometric singular-value bounds for all weights]\label{cor:weighted-geometric}
Let $\mathcal H_w$ and $T_w$ be as in Proposition~\ref{prop:weight-threshold}, with $0<w_k<\infty$ for every $k$. Then $T_w$ is a subnormal contraction, and its polar isometry $V_w=T_w|T_w|^{-1}$ is pure with range of codimension one. There is a unitary $W_w:\mathcal H_w\to\ell^2(\N)$ such that
\[
W_wV_wW_w^*=U_+,
\qquad W_wT_wW_w^*=U_++K_w,
\qquad s_n(K_w)\le2^{-n}\quad(n\ge1).
\]
In particular,
\[
\|K_w\|\le\tfrac12,
\qquad
\|K_w\|_p^p:=\sum_{n\ge1}s_n(K_w)^p
\le\frac1{2^p-1}\qquad(p>0).
\]
Here $\|\cdot\|_p$ is the Schatten norm for $p\ge1$ and the Schatten quasi-norm for $0<p<1$. For every bounded left inverse $S$ of $T_w$,
\[
W_wSW_w^*-U_+^*\in\bigcap_{p>0}\mathcal S_p.
\]
\end{corollary}

\begin{proof}
Put $E_wf=(\sqrt{w_k}f(\varrho_k))_k$. The graph norm gives $\|E_w\|\le1$, and $J_wf=(f^*,E_wf)$ is an isometric embedding with closed range. The normal contraction $M_\zeta\oplus\operatorname{diag}(\varrho_k)$ intertwines $J_w$ with $T_w$, exactly as in Proposition~\ref{prop:subnormal-schatten}. Hence $T_w$ is subnormal and hyponormal. Since $1/2\le\varrho_k<1$, the graph norm also gives
\[
\tfrac12 I\le |T_w|\le I,
\qquad D_w:=I-T_w^*T_w=E_w^*\Delta E_w,
\qquad \Delta=\operatorname{diag}(1-\varrho_k^2).
\]
Thus $D_w$ is positive and trace class. The range of $T_w$ has codimension one by Proposition~\ref{prop:weight-threshold}, and $\bigcap_{n\ge1}\Ran T_w^n=\{0\}$ because a function in this intersection vanishes to every order at zero. These are precisely the hypotheses used in the purity argument of Proposition~\ref{prop:subnormal-schatten}: hyponormality and $I-T_w^*T_w\in\mathcal S_1$ make the unitary Wold summand reduce $T_w$, the lower bound makes the restriction invertible, and the zero hyper-range excludes that summand. Consequently $V_w$ is pure with defect one. Choose $W_w$ with $W_wV_wW_w^*=U_+$ and put $K_w=W_w(T_w-V_w)W_w^*$.

The singular-value inequality for multiplication by bounded operators gives
\[
s_n(D_w)\le s_n(\Delta)=1-\varrho_n^2.
\]
Since $V_w$ is an isometry and $T_w$ is a contraction,
\[
|T_w-V_w|=I-|T_w|=I-\sqrt{I-D_w}.
\]
The function $F(x)=1-\sqrt{1-x}$ is increasing on $[0,3/4]$ and satisfies $F(0)=0$. The spectral theorem for positive compact operators and unitary invariance therefore give
\[
s_n(K_w)=F(s_n(D_w))
\le F(1-\varrho_n^2)=1-\varrho_n=2^{-n}.
\]
The norm bound and the Schatten bounds follow by summing the geometric series.

Finally, set $\widehat S=W_wSW_w^*$ and $P_0=I-U_+U_+^*$. Since $\widehat S(U_++K_w)=I$,
\[
\widehat S-U_+^*
=-\widehat S K_wU_+^*+(\widehat S-U_+^*)P_0.
\]
The first term belongs to every $\mathcal S_p$ by the ideal property, and the second has rank at most one. These classes are linear ideals also for $0<p<1$, so the assertion follows for every $p>0$.
\end{proof}

\begin{corollary}[Full spectra of left inverses in the weighted family]\label{cor:weighted-full-spectrum}
Let $\mathcal H_w$ and $T_w$ be as in Proposition~\ref{prop:weight-threshold}. For $f\in\mathcal H_w$ with $f(0)\ne0$, let $S_f$ be the left inverse of $T_w$ with kernel $\C f$. Then
\[
\sigma(S_f)=\overline{\mathbb D}\cup
\{1/a:a\in\mathbb D,\ f(a)=0\}.
\]
Every point of $\mathbb D$ is an eigenvalue of $S_f$, and each spectral point outside $\overline{\mathbb D}$ is an eigenvalue corresponding to a zero of $f$.
\end{corollary}

\begin{proof}
Every $\psi\in H^\infty(\mathbb D)$ multiplies $\mathcal H_w$ boundedly, since
\[
\|\psi g\|_w^2
=\|\psi g\|_{H^2}^2+\sum_k w_k|\psi(\varrho_k)g(\varrho_k)|^2
\le\|\psi\|_\infty^2\|g\|_w^2.
\]
For $|\nu|<1$, the nonzero function $g_\nu=f/(1-\nu z)$ therefore belongs to $\mathcal H_w$. Since $g_\nu(0)=f(0)$, the inverse formula in Remark~\ref{rem:eigen} gives
\[
S_fg_\nu=\frac{g_\nu-f}{z}=\nu g_\nu.
\]
Thus $\mathbb D$ lies in the point spectrum and $\overline{\mathbb D}$ lies in the spectrum. Proposition~\ref{prop:weight-threshold} gives $d(T_w)=1$, so the exterior-spectrum formula of Remark~\ref{rem:eigen} supplies all remaining spectral points and their eigenvectors $f/(z-a)$.
\end{proof}

\subsection*{The same obstruction in three Hilbert space norms}

A similarity carries every pencil range and each of its complements to the corresponding subspaces, simultaneously for all parameters. It also conjugates the left inverses and preserves their spectra. How much can the distance to a shift change under the same similarity?

Two earlier constructions help answer this question. We first explain how the continuous graph in Agler and McCarthy \cite[Example~2.6, p.~395]{AM98} gives the obstruction directly. Let $I_1,I_2$ be the Blaschke products with respective simple zeros $\alpha_j$ and $\beta_j$ satisfying $0<\alpha_j<\beta_j=\alpha_j+\varepsilon_j<\alpha_{j+1}<1$. As in that example assume $\varepsilon_j\le(1-\alpha_{j+1}^2)^2\exp(-j/(1-\alpha_{j+1}))$. Put
\[
 w(x)=\frac{1}{\max(|I_1(x)|,|I_2(x)|)},\qquad
 \mathcal G=\left\{f\in H^2:\|f\|_{\mathcal G}^2
 =\|f\|_2^2+\int_0^1 |f(x)|^2 w(x)^2\,dx<\infty\right\},
\]
where $\|\cdot\|_2$ denotes the Hardy norm. The graph is closed since Hardy convergence implies pointwise convergence in the disc and convergence in $L^2(0,1)$ gives an almost everywhere convergent subsequence. Multiplication by $z$ is contractive in this norm. Since $w|I_i|\le1$ for $i=1,2$, both products belong to $\mathcal G$. They have no common zero, so every point evaluation is nonzero. Division by $z-a$ at a zero $a$ preserves membership. Indeed, the quotient belongs to $H^2$, the weight is locally bounded on $[0,1)$, and the denominator stays away from zero outside a neighborhood of $a$. Thus the range hyperplanes are again the kernels of evaluation.

Agler and McCarthy exclude outer functions in proving noncyclicity. A zero-free function may also have a singular inner factor. To include this possibility we combine their estimate (2.4) with the interior Poisson bound above. On $[\alpha_j,\beta_j]$ the corresponding Blaschke factor bounds each $|I_i|$ by $\varepsilon_j/(1-\beta_j^2)$. Integrating the resulting lower bound for $w^2|f|^2$ over this interval of length $\varepsilon_j$ gives, for $f\in\mathcal G$,
\[
 \min_{[\alpha_j,\beta_j]} |f|^2
 \le \frac{\varepsilon_j}{(1-\beta_j^2)^2}\|wf\|_{L^2(0,1)}^2
 \le e^{-j/(1-\alpha_{j+1})}\|wf\|_{L^2(0,1)}^2 .
\]
For zero-free $f$, the interior Poisson estimate in the proof of Theorem~\ref{thm:A} bounds the same minimum below by $\exp(-4C_f/(1-\alpha_{j+1}))$. Combining the bounds would give $j\le4C_f+(1-\alpha_{j+1})\log\|wf\|_{L^2(0,1)}^2$, impossible for large $j$. The adjoint of the graph multiplier therefore also answers the question of Apostol and Clancey.

Our second model is a compression associated with a pair of Blaschke products in Vasyunin and Makarov \cite[pp.~25--26 and \S3.6(2)]{VM86}. How should we choose the two gaps to reproduce the same discrete norm? For the dyadic spacing below, Appendix~\ref{app:metrics} shows that $w^2$ has mass comparable to $t^2/\varepsilon$ on the interval associated with a pair at boundary distance $t$ and gap $\varepsilon$.

For the compression the relevant quantity is the least squared $H^2$ norm of a function taking the values $1,0$ at distinct points $a,b$. This equals
\[
 \frac{1-|a|^2}{\rho(a,b)^2},\qquad
 \rho(a,b)=\frac{|a-b|}{|1-\bar a b|}.
\]
Indeed, removing the Blaschke factor at $b$ preserves the norm and leaves a value of modulus $1/\rho(a,b)$ at $a$. The reproducing kernel at $a$ attains the least norm for this value. For $a=1-t$ and $b=a+\eta$ with $0<\eta<t/2$ and $0<t<1$, the cost is comparable to $t^3/\eta^2$. Equating the two costs separately to the desired weight suggests the following choices. Write
\[
 t_j=2^{-j},\quad a_j=\varrho_j=1-t_j,\quad W_j=w_j=e^{2/t_j^2}.
\]
In $\mathcal G$ take $\alpha_j=a_j$ and $\varepsilon_j=t_j^2/W_j$. For the compression take Blaschke products $A,B$, positive at zero, with respective zeros
\[
 a_j,\qquad b_j=a_j+t_j^{3/2}/\sqrt{W_j}.
\]
Put $\Theta=(A,B)^{\mathsf t}/\sqrt2$. Multiplication by this column is isometric from $H^2$ to $H^2(\C^2)$, since both entries before normalization are inner. Let $\mathcal K=H^2(\C^2)\ominus\Theta H^2$ and let $P_{\mathcal K}$ be the orthogonal projection onto $\mathcal K$. Define $T_\Theta=P_{\mathcal K}M_z|_{\mathcal K}$. Write $T_d=T$ for the discrete multiplier on $\mathcal H$ and $T_c$ for multiplication by $z$ on $\mathcal G$ with its graph norm. Their polar isometries and that of $T_\Theta$ are denoted by $V_d,V_c,V_\Theta$, respectively. For a bounded operator $L$ its $n$th approximation number is
\[
 \mathfrak a_n(L)=\inf\{\|L-F\|:\operatorname{rank} F<n\}\quad(n\ge1).
\]
For compact $L$ between Hilbert spaces these numbers are the singular values. We write $u_n\sim v_n$ if $u_n/v_n\to1$. For positive quantities $u,v$ the notation $u\asymp v$ means that their ratio stays between two positive constants independent of the indicated variables, for all sufficiently large indices in an asymptotic statement.

\Needspace{14\baselineskip}
\begin{theorem}[Similarity and approximation by shifts]\label{thm:three-norms}
The operators $T_d,T_c,T_\Theta$ are similar. All three polar isometries are unilateral shifts of multiplicity one. For each of the three operators $R$ with polar isometry $V$,
\[
 \mathfrak a_n(R-U)\ge s_n(R-V)\qquad(n\ge1)
\]
for every isometry $U$ on the same space. In their respective norms,
\[
 s_n(T_d-V_d)\sim 2^{-n},\qquad
 -\log s_n(T_c-V_c)\asymp\sqrt n .
\]
For the compression, $T_\Theta-V_\Theta$ has rank one and norm $1-\|\Theta(0)\|$. Restricting both zero sequences of $A,B$ to $j\ge N$ gives compressions in the same similarity class with these norms tending to zero.
\end{theorem}

Why does the polar isometry minimize all these errors at once? For a bounded-below contraction $R$ with polar isometry $V$ and compact $D=I-R^*R$, Appendix~\ref{app:metrics} proves that
\[
 \min_{U\ \mathrm{isometric}}\mathfrak a_n(R-U)
 =s_n(R-V)=1-\sqrt{1-s_n(D)}\qquad(n\ge1).
\]
If $s_n(D)>0$ and $F$ has rank less than $n$, the span of the first $n$ eigenvectors of $D$ contains a unit vector $f\in\Ker F$. Then $\|Rf\|\le\sqrt{1-s_n(D)}$ and $\|Uf\|=1$, giving the lower bound for $\|R-U-F\|$. Once the similarities are established, it remains to estimate the eigenvalues of $I-R^*R$ and prove that each polar isometry is a shift of multiplicity one.

The discrete and continuous subnormal contractions are unitarily inequivalent. In either of their given norms the difference from every isometry has infinite rank. In the compression norm a rank-one perturbation suffices, although the obstruction to a common complement is unchanged.

\section{Problems 5 and 7 are equivalent}\label{sec:equiv}

The reduced minimum modulus determines $\lim_n\|(T^n)^+\|^{1/n}$, while the spectral-radius formula determines $\lim_n\|(T^+)^n\|^{1/n}$. The positive-similarity optimization in P7 gives the reciprocal of the same spectral radius. Thus P5 and P7 both ask whether the Moore--Penrose inverse is extremal in (F1).

\begin{lemma}[Equivalence of P5 and P7]\label{lem:equiv}
Let $0\in\reg(T)$. Then
\begin{enumerate}
\item P5 holds for $T$ if and only if $d(T)=1/r(T^{+})$.
\item P7 holds for $T$ if and only if $d(T)=1/r(T^{+})$.
\end{enumerate}
In particular, P5 and P7 are equivalent for each fixed $T$.
\end{lemma}

\begin{proof}
(1) By (F2) each $T^n$ has closed range. Hence $\|(T^n)^+\|=1/\gamma(T^n)$, and another application of (F2) gives
\[
\lim_{n\to\infty}\|(T^n)^+\|^{1/n}
=\frac{1}{\lim_{n\to\infty}\gamma(T^n)^{1/n}}
=\frac{1}{d(T)}.
\]
The other limit in P5 equals $r(T^+)$ by the spectral-radius formula.

(2) By (F4) applied to $S=T^{+}$,
\[
\sup_{A=A^*}\frac{1}{\|e^{A}T^{+}e^{-A}\|}=\frac{1}{\inf_{A=A^*}\|e^{A}T^{+}e^{-A}\|}=\frac1{r(T^{+})}.\qedhere
\]
\end{proof}

Since $TT^+T=T$, (F1) gives $1/r(T^+)\le d(T)$. In particular $r(T^+)>0$ under the hypothesis of the lemma.

\section{The Moore--Penrose counterexample}\label{sec:counter}

To separate the Moore--Penrose choice from an extremal left inverse, we start with a left inverse of the shift having an eigenvalue outside the unit disc. We then choose an equivalent inner product in which its kernel is orthogonal to the shift's range. The associated positive similarity will transport this inverse to a Moore--Penrose inverse, while transporting the ordinary backward shift to an extremal left inverse.

Let $U_+$ be the unilateral shift on $\ell^2=\ell^2(\N)$, $U_+e_n=e_{n+1}$, and fix a real number $c>1$. Here $(u\otimes v)x=\langle x,v\rangle u$. The difference between any two left inverses of $U_+$ vanishes on $\Ran(U_+)=e_1^\perp$. Its left inverses are therefore exactly $U_+^*+w\otimes e_1$, with $w\in\ell^2$. The choice
\[
L_c:=U_+^*+c(e_1\otimes e_1)
\]
satisfies $L_cU_+=I$, $L_ce_1=ce_1$, and $\Ker L_c=\C(e_1-ce_2)$.

\Needspace{8\baselineskip}
The required orthogonality in the inner product $\langle x,y\rangle_P=\langle Px,y\rangle$ holds if $P(e_1-ce_2)=e_1$. It is useful to retain the original inner product on $e_1^\perp$, since this one subspace contains the ranges of all positive powers of $U_+$. For this purpose, take $P$ to be the identity on $\{e_1,e_2\}^{\perp}$ and seek a real symmetric block $\left(\begin{smallmatrix}a&b\\ b&1\end{smallmatrix}\right)$ on $\spann\{e_1,e_2\}$. The chosen normalization gives $a-cb=1$ and $b-c=0$, hence $b=c$ and $a=1+c^2$. We obtain the positive invertible operator
\begin{equation}\label{eq:P}
P:=I+c^2\,(e_1\otimes e_1)+c\,(e_1\otimes e_2+e_2\otimes e_1),
\end{equation}
whose nontrivial block $\left(\begin{smallmatrix}1+c^2&c\\ c&1\end{smallmatrix}\right)$ has determinant $1$ and positive trace. Put
\[
X:=P^{1/2},\qquad T:=XU_+X^{-1}.
\]
The equality $\langle Xx,Xy\rangle=\langle x,y\rangle_P$ shows that $X$ carries $\Ker L_c$ onto $\Ran(T)^\perp$. Thus $XL_cX^{-1}$ is the left inverse of $T$ vanishing on $\Ran(T)^\perp$, namely $T^+$.
\begin{theorem}[Exact Moore--Penrose discrepancy]\label{thm:main}
For the operator $T$ just defined, $0\in\reg(T)$, $d(T)=1$, and
\[
\sigma(T^{+})=\overline{\mathbb D}\cup\{c\},\qquad r(T^{+})=c.
\]
Put $\alpha_c=(\sqrt{c^2+4}+c)/2$. For every $n\ge1$,
\begin{align*}
(T^n)^+&=X(U_+^*)^nX,\\
\|(T^n)^+\|=\|T^n\|&=\alpha_c,\qquad
\gamma(T^n)=\alpha_c^{-1}.
\end{align*}
The two limits in \emph{P5} are respectively $1$ and $c$, and the supremum in \emph{P7} is $1/c$. Thus \emph{P5} and \emph{P7} fail, and \emph{P6} fails for $A_0=-\log X$. The supremum in \emph{(F1)} is attained by $S_0=XU_+^*X^{-1}$, so \emph{P4} holds for this $T$.
\end{theorem}

To compute the norms in the theorem, we use the fact that all the compressions $(U_+^*)^nPU_+^n$ are equal. To compute the spectrum of $T^+$, we return to the original coordinates, where the eigenvalue $c$ was prescribed.

\begin{proof}
We first show that $\sigma_g(U_+)=\mathbb T$.
For $|\lambda|<1$,
\[
\|(\lambda-U_+)x\|\ge(1-|\lambda|)\|x\|,
\]
so $\lambda\in\rho_\ell(U_+)\subseteq\reg(U_+)$. For $|\lambda|>1$, $\lambda-U_+$ is invertible. To see what happens at $\zeta\in\mathbb T$, identify $U_+$ with $M_z$ on $H^2$ and put $k_w(z)=(1-\bar w z)^{-1}$ for $w\in\mathbb D$. The reproducing identity gives $\langle M_zk_w,k_w\rangle=w\|k_w\|^2$. Since $M_z$ is an isometry,
\[
\frac{\|(\zeta-M_z)k_w\|^2}{\|k_w\|^2}
=2-2\operatorname{Re}(\bar\zeta w)\longrightarrow0
\qquad(w\to\zeta).
\]
Multiplication by $\zeta-z$ is injective, so its range cannot be closed. Thus $\sigma_g(U_+)=\mathbb T$, and similarity invariance gives $0\in\reg(T)$ and $d(T)=1$.

\emph{Powers and Moore--Penrose inverses.}
The compression of $P-I$ to $e_1^\perp$ is zero, so $U_+^*PU_+=I$ and, by iteration, $(U_+^*)^nPU_+^n=I$ for every $n\ge1$. Since $T^n=XU_+^nX^{-1}$ is injective with closed range,
\[
(T^n)^*T^n=P^{-1},\qquad
(T^n)^+=\bigl((T^n)^*T^n\bigr)^{-1}(T^n)^*
=X(U_+^*)^nX.
\]
It follows that
\[
(T^n)^+\bigl((T^n)^+\bigr)^*
=X(U_+^*)^nPU_+^nX=P.
\]
Since $\alpha_c-\alpha_c^{-1}=c$, the numbers $\alpha_c^2$ and $\alpha_c^{-2}$ have sum $2+c^2$ and product $1$. Thus the two eigenvalues of the nontrivial block of $P$ are $\alpha_c^2$ and $\alpha_c^{-2}$, and $P$ is the identity on its orthogonal complement. Hence
\[
\|(T^n)^+\|=\|P\|^{1/2}=\alpha_c,
\qquad
\|T^n\|=\|P^{-1}\|^{1/2}=\alpha_c.
\]
The formula for $\gamma(T^n)$ follows from $\gamma(T^n)=1/\|(T^n)^+\|$.

\emph{The spectrum of $T^+$.}
Taking $n=1$ above gives $T^+=XU_+^*X$, and therefore
\[
X^{-1}T^+X=U_+^*P
=U_+^*+c(e_1\otimes e_1)=L_c.
\]
Relative to $\C e_1\oplus e_1^\perp$, $L_c$ is upper triangular with diagonal blocks $c$ and a backward shift. Thus $\lambda-L_c$ is invertible when $|\lambda|>1$ and $\lambda\ne c$. For every $|\lambda|<1$, the vector
\[
\bigl(1,\lambda-c,\lambda(\lambda-c),\lambda^2(\lambda-c),\ldots\bigr)
\]
is a nonzero square-summable eigenvector with eigenvalue $\lambda$. The spectrum is closed, so it contains $\mathbb T$ as well. Finally $L_ce_1=ce_1$. This proves
$\sigma(T^+)=\sigma(L_c)=\overline{\mathbb D}\cup\{c\}$ and $r(T^+)=c$. The norm formulas, the spectral-radius formula, and (F4) now give
\begin{align*}
\lim_{n\to\infty}\|(T^n)^+\|^{1/n}&=1,
&\lim_{n\to\infty}\|(T^+)^n\|^{1/n}&=c,\\
\sup_{A=A^*}\frac1{\|e^AT^+e^{-A}\|}&=\frac1c.
\end{align*}
Since $d(T)=1<c$, \emph{P5} and \emph{P7} fail.

\emph{The P6 witness and attainment.}
The bounded operator $A_0=-\log X$ is selfadjoint and satisfies
\[
e^{A_0}Te^{-A_0}=U_+,\qquad
e^{A_0}T^+e^{-A_0}=L_c.
\]
Since $L_c(x_1,x_2,x_3,\ldots)=(cx_1+x_2,x_3,x_4,\ldots)$,
\[
\|e^{A_0}T^+e^{-A_0}\|=\sqrt{1+c^2},\qquad
\|(e^{A_0}Te^{-A_0})^+\|=\|U_+^*\|=1.
\]
This proves the failure of \emph{P6}. Finally,
$S_0=XU_+^*X^{-1}$ satisfies $S_0T=I$ and $1/r(S_0)=1/r(U_+^*)=1=d(T)$, so it attains the supremum in (F1). Together with Lemma~\ref{lem:equiv}, this proves Theorem~\ref{thm:B}.
\end{proof}

\begin{remark}[Attainment holds for these operators]\label{rem:attained}
The operator $S_0=XU_+^*X^{-1}$ is an extremal generalized inverse, whereas $T^+=XU_+^*X$ has spectral radius $c$. Since $T$ is injective, $TST=T$ implies $ST=I$ and then $STS=S$. The distinction persists even among reflexive generalized inverses. Thus \emph{P4} does not imply \emph{P5} or \emph{P7}. The Moore--Penrose inverse is selected by the Hilbert inner product, while the optimization in (F1) is similarity invariant.
\end{remark}

\begin{remark}[Left inverses as rank-one perturbations]
For a left-invertible $T$ the inner inverses $S$ satisfying $TST=T$ are exactly the left inverses, and a left inverse is determined by its kernel, which is a closed complement of $\Ran(T)$. $T^{+}$ is the left inverse with kernel $\Ran(T)^{\perp}$.

To prescribe the eigenvalues of a finite-dimensional invariant restriction, we choose a finitely supported $w$ before constructing the inner product as in \eqref{eq:P}. Let $m\ge1$, $c=(c_1,\ldots,c_m)^{\mathsf T}\in\C^m$, and $w=\sum_{k=1}^{m}c_ke_k$. The restriction of $U_+^*+w\otimes e_1$ to its invariant subspace $\spann\{e_1,\dots,e_m\}$ has first column $c$ and remaining columns $e_1,\ldots,e_{m-1}$ in the indicated basis. Expanding the characteristic determinant along the first column gives
\[
\lambda^m-c_1\lambda^{m-1}-\cdots-c_m.
\]
Thus the eigenvalues of this finite-dimensional restriction, counted with algebraic multiplicity, can be prescribed arbitrarily. The positive operator defining the corresponding inner product is
\[
P:=I+\|c\|^2e_1\otimes e_1+
\sum_{k=1}^{m}(\bar c_k\,e_1\otimes e_{k+1}+c_k\,e_{k+1}\otimes e_1).
\]
Let $E=\spann\{e_1,\dots,e_{m+1}\}$. The operator $P$ is the identity on $E^\perp$ and has matrix
\[
\begin{pmatrix}1+\|c\|^2&c^*\\ c&I_m\end{pmatrix}
\]
on $E$. The Schur complement of $I_m$ is $1+\|c\|^2-\|c\|^2=1$, so $P$ is positive and invertible. Again $U_+^*PU_+=I$, since $P-I$ is supported on the first row and column. For $X=P^{1/2}$, the calculation of Theorem~\ref{thm:main} gives
\[
X^{-1}(XU_+X^{-1})^+X=U_+^*P=U_+^*+w\otimes e_1.
\]
The subspace $X\spann\{e_1,\ldots,e_m\}$ is therefore invariant for $(XU_+X^{-1})^+$, and the restriction has the prescribed eigenvalues.
\end{remark}

\Needspace{12\baselineskip}
\begin{corollary}[Strictness of the implications between P4--P7]\label{cor:strict-mp-implications}
For $c>0$, define
\[
P_c=I+c^2(e_1\otimes e_1)+c(e_1\otimes e_2+e_2\otimes e_1),
\qquad X_c=P_c^{1/2},\qquad T(c)=X_cU_+X_c^{-1}.
\]
Then $0\in\reg(T(c))$ and
\[
d(T(c))=1,\qquad
\sigma(T(c)^+)=\overline{\mathbb D}\cup\{c\},\qquad
r(T(c)^+)=\max\{1,c\}.
\]
For this family, P4 holds and P6 fails for every $c>0$, while P5 and P7 hold exactly when $0<c\le1$. Consequently neither reverse implication in
\[
\mathrm{P6}\ \Longrightarrow\
(\mathrm{P5}\Longleftrightarrow\mathrm{P7})
\ \Longrightarrow\ \mathrm{P4}
\]
holds in general.
\end{corollary}

\begin{proof}
The role of the restriction $c>1$ in Theorem~\ref{thm:main} was to place the eigenvalue $c$ outside the closed unit disc. For every $c>0$ the two-dimensional block of $P_c$ has determinant one and positive trace, and $BP_cU_+=I$ for $B=U_+^*$. Similarity gives $0\in\reg(T(c))$ and $d(T(c))=1$. The compression identity again gives
\[
T(c)^*T(c)=P_c^{-1},\qquad
T(c)^+=X_cBX_c,\qquad
X_c^{-1}T(c)^+X_c=B+c(e_1\otimes e_1)=:L_c.
\]
For each $|\lambda|<1$ the eigenvector in the proof of Theorem~\ref{thm:main} still has first coordinate one, even when $\lambda=c$. Hence the spectrum contains $\overline{\mathbb D}$, and it contains $c$ because $L_ce_1=ce_1$. The same triangular decomposition excludes all other points.

The left inverse $X_cBX_c^{-1}$ has spectral radius one, proving P4. By (F4),
\[
\sup_{A=A^*}\frac1{\|e^AT(c)^+e^{-A}\|}
=\frac1{\max\{1,c\}}.
\]
The right-hand side is $d(T(c))=1$ exactly when $0<c\le1$. Lemma~\ref{lem:equiv} therefore gives P5 and P7 precisely on that parameter interval, including its endpoint $c=1$. On this interval $T(c)^+$ itself attains the supremum in (F1).

The same P6 witness $A_c=-\log X_c$ is bounded and selfadjoint for every $c>0$, with
\[
e^{A_c}T(c)e^{-A_c}=U_+,\qquad
e^{A_c}T(c)^+e^{-A_c}=L_c.
\]
Since $L_cL_c^*=I+c^2(e_1\otimes e_1)$,
\[
\|e^{A_c}T(c)^+e^{-A_c}\|=\sqrt{1+c^2}>1
=\|(e^{A_c}T(c)e^{-A_c})^+\|.
\]
Thus P6 fails for every $c>0$. The branch $0<c\le1$ disproves the reverse implication from P5 and P7 to P6, while $c>1$ disproves the reverse implication from P4 to P5 and P7.
\end{proof}

\section{Classes of operators for which the supremum is attained}\label{sec:examples}

Attainment is invariant under similarity. Indeed, for $T'=XTX^{-1}$ the map $S\mapsto XSX^{-1}$ is a bijection from the inner inverses of $T$ to those of $T'$, and it preserves spectral radii. A common complement $N$ for the pencil ranges of $T$ is transported to $XN$ for $T'$ on the same parameter set.

The unitary case is handled by the ordinary inverse. Otherwise the Wold decomposition separates a unitary part, whose pencil is invertible on the open centered disc, from a pure shift part. In the Hardy-space model, subtracting the value at the rescaled parameter leaves a function in the pencil range. The constant functions therefore give the same complement at every parameter, and similarity transports that complement.

\begin{proposition}[Multiples of isometries]\label{prop:isom}
Let $W$ be an isometry on $H$, $c>0$, $X$ invertible, and $T:=X(cW)X^{-1}$. Then P4 holds for $T$.
\end{proposition}

\begin{proof}
By (F3) and the similarity invariance of P4 we may take $X=I$. If $W$ is unitary, $T$ is invertible, $d(T)=\dist(0,\sigma(T))$ by (F6), and $r(T^{-1})=1/\dist(0,\sigma(T))$, so the supremum is attained at $T^{-1}$.

Otherwise the Wold decomposition gives $W=U\oplus V$ on the orthogonal sum $H=H_U\oplus H_V$, with $U$ unitary (possibly on $\{0\}$) and $V$ a nonzero pure isometry. Write $E=\Ker V^*$ and use the model $V=M_z$ on $H^2(E)$. The bound
\[
\|(\lambda-cW)x\|\ge\bigl||\lambda|-c\bigr|\,\|x\|
\]
excludes every point off the circle $|\lambda|=c$ from $\sigma_\ell(cW)$. For $\lambda=c\zeta$ with $\zeta\in\mathbb T$, fix a unit vector $e\in E$. The unit vectors $0\oplus k_we/\|k_w\|$ are approximate null vectors as $w\to\zeta$, by the calculation in Theorem~\ref{thm:main}. Thus $d(cW)=c$ by (F6).

For $|\lambda|<c$ the operator $\lambda-cU$ is invertible. On the shift summand, put $a=\lambda/c$. Subtracting the value at $a$ gives the decomposition we need. Indeed, if $Bf=(f-f(0))/z$ on $H^2(E)$, then
\[
\frac{f(z)-f(a)}{z-a}=\big[(I-aB)^{-1}Bf\big](z).
\]
The identity follows first for polynomials by summing the powers of $aB$ and then for all $f$ by density, bounded point evaluations and $\|aB\|<1$. At $z=a$ we take the analytic extension. Consequently $\Ran(\lambda-cV)=\{f:f(a)=0\}$, and the constant functions complement this range for every $a\in\mathbb D$. Hence $N=\Ker W^*=0\oplus E$ complements $\Ran(\lambda-cW)$ throughout $|\lambda|<c$. Proposition~\ref{prop:equiv} gives P4.
\end{proof}

\begin{example}[The Ransford operator at a fixed parameter]\label{ex:ransford}
Badea and Mbekhta \cite[Remark~3.2, p.~2955]{BM99}, crediting Ransford, use the analytic family
\[
R_\mu(a_1,a_2,\ldots)=(a_1,\mu a_1,a_2,\mu a_2,\ldots),\qquad\mu\in\C,
\]
to distinguish the existence of individual extensions $\widetilde R_\mu$ satisfying $\sigma(\widetilde R_\mu)=\sigma_\ell(R_\mu)$ from the existence of an analytic choice of such extensions on one fixed enlarged Hilbert space. For a fixed parameter the attainment question is elementary. Put $V_1e_n=e_{2n-1}$ and $V_2e_n=e_{2n}$. These isometries have orthogonal ranges, so
\[
R_\mu^*R_\mu=(V_1+\mu V_2)^*(V_1+\mu V_2)=(1+|\mu|^2)I.
\]
Moreover, the range is proper, since in each coordinate pair it spans only the line $\C(1,\mu)$. Thus $R_\mu$ is a positive multiple of a nonunitary isometry, and Proposition~\ref{prop:isom} gives attainment with $d(R_\mu)=\sqrt{1+|\mu|^2}$. The family obstruction discussed in the cited remark does not give nonattainment for a fixed member.

\end{example}

Attainment also occurs beyond operators similar to multiples of isometries. In the next example, the off-diagonal identity operator produces linear growth of the powers but leaves a common complement consisting of constant functions. We obtain the decomposition by solving the second component first. Subtracting its value at the pencil parameter leaves a remainder that can be divided by the pencil factor. The resulting solution determines the constant to subtract from the first component before the second division.

\begin{example}[A non-power-bounded example]\label{ex:jordan}
If $T$ is similar to $cW$ with $W$ an isometry and $c\ne0$, its spectral radius is $|c|$ and its powers satisfy $\|T^n\|\le C|c|^n$ for some $C$. The following example has spectral radius one and unbounded powers, while \emph{P4} holds. On $H^2(\C^2)$ let
\[
T=\begin{pmatrix}M_z&I\\0&M_z\end{pmatrix},\qquad
T(f_1,f_2)=(zf_1+f_2,zf_2).
\]
Then
\[
T^n=\begin{pmatrix}M_z^n&nM_z^{n-1}\\0&M_z^n\end{pmatrix},
\qquad n\le\|T^n\|\le n+1.
\]
The lower estimate follows by testing on $(0,1)$, the upper one by separating the diagonal and off-diagonal blocks. Consequently $r(T)=1$, and $T$ cannot be similar to a multiple of an isometry.

For $|\lambda|<1$, write
\[
(\lambda-T)(f_1,f_2)=((\lambda-z)f_1-f_2,(\lambda-z)f_2).
\]
Put $\delta=1-|\lambda|>0$ and $g=(g_1,g_2)=(\lambda-T)(f_1,f_2)$. The scalar inequality $\|(\lambda-z)f\|\ge\delta\|f\|$ gives
\[
\|f_2\|\le\delta^{-1}\|g_2\|,\qquad
\|f_1\|\le\delta^{-1}\|g_1\|+\delta^{-2}\|g_2\|.
\]
For each fixed $\lambda\in\mathbb D$, these estimates bound $\|(f_1,f_2)\|$ by a finite multiple of $\|g\|$, so $\lambda-T$ is bounded below. For $\lambda\in\mathbb T$, the vectors $(k_w/\|k_w\|,0)$ are approximate null vectors as $w\to\lambda$, by the calculation in Theorem~\ref{thm:main}. For $|\lambda|>1$, the triangular block inverse exists. Hence $\sigma_\ell(T)=\mathbb T$ and $d(T)=1$.

The constants $N=\C^2\subset H^2(\C^2)$ form a common complement on $\mathbb D$. Indeed, if $(a,b)=(\lambda-T)(f_1,f_2)$ is constant, evaluation at $\lambda$ first gives $b=0$, then $f_2=0$, and finally $a=f_1=0$. Given $g=(g_1,g_2)$, put
\[
b=g_2(\lambda),\qquad
f_2=\frac{g_2-b}{\lambda-z},\qquad
a=g_1(\lambda)+f_2(\lambda),\qquad
f_1=\frac{g_1-a+f_2}{\lambda-z}.
\]
The divided differences belong to $H^2$ by the argument in Proposition~\ref{prop:isom}, and $(\lambda-T)(f_1,f_2)=g-(a,b)$. Thus $H^2(\C^2)=\Ran(\lambda-T)\dsum N$ for $\lambda\in\mathbb D$, proving \emph{P4}. The formulas give the left resolvent $L(\lambda)g=(f_1,f_2)$ with kernel $N$. At $\lambda=0$ they give $f_2=-B_0g_2$ and $f_1=-B_0g_1+B_0^2g_2$, where $B_0$ is the scalar backward shift. By Proposition~\ref{prop:equiv} the corresponding extremal left inverse is
\[
S_0=-L(0)=\begin{pmatrix}B_0&-B_0^2\\0&B_0\end{pmatrix},\qquad r(S_0)=1.
\]
\end{example}

\begin{remark}[Triangular perturbations inherit attainment]\label{rem:triangular}
Interchanging the summands in Example~\ref{ex:jordan} puts its off-diagonal entry below the diagonal. More generally, suppose $T=\left(\begin{smallmatrix}T_1&0\\ C&T_2\end{smallmatrix}\right)$ on $H_1\oplus H_2$, where $C\in B(H_1,H_2)$, $T_1,T_2$ are left invertible, $d(T_1)=d(T_2)=d$, and $N_i$ is a common complement for $\Ran(\lambda-T_i)$ on $\{|\lambda|<d\}$ ($i=1,2$). Let $L_i(\lambda)$ be the corresponding left inverses with kernels $N_i$. The block operators
\[
\lambda-T=\begin{pmatrix}\lambda-T_1&0\\-C&\lambda-T_2\end{pmatrix},\qquad
L(\lambda)=\begin{pmatrix}L_1(\lambda)&0\\L_2(\lambda)CL_1(\lambda)&L_2(\lambda)\end{pmatrix}
\]
satisfy $L(\lambda)(\lambda-T)=I$ and $\Ker L(\lambda)=N_1\oplus N_2$. Thus $N_1\oplus N_2$ is a common complement on the same disc. The family $L$ is analytic there.

The constructed left inverse gives $\dist(0,\sigma_\ell(T))\ge d$. For the reverse bound, compactness of the left spectrum gives a point $\lambda_*\in\sigma_\ell(T_2)$ of minimum modulus $d$. On a Hilbert space, failure of left invertibility means failure to be bounded below, so there are unit vectors $y_n$ with $(\lambda_*-T_2)y_n\to0$. Then $(0,y_n)$ are unit vectors satisfying $(\lambda_*-T)(0,y_n)\to0$. By (F6), these bounds give $d(T)=d$.

Together with Proposition~\ref{prop:isom} and (F3), this excludes the operator of Theorem~\ref{thm:A} from the class obtained from positive scalar multiples of isometries by finitely many similarities and applications of the triangular block construction above, with its common-radius hypotheses at each application. No assertion about arbitrary infinite sums without uniform estimates is made. In particular, it is not similar to the unilateral shift, although $\lambda-T$ is Fredholm of index $-1$ on the disc and the left spectrum is the unit circle.
\end{remark}

\begin{remark}[Pairs versus families]
Any two closed hyperplanes have a common complement, the span of any vector outside their union. For the hyperplanes $\{\Ker\delta_\lambda\}_{\lambda\in\mathbb D}$ of Theorem~\ref{thm:A} much more is true. Every compact subset of $\mathbb D$ lies in a smaller centered disc on which a tail Blaschke product spans a common complement, as in Remark~\ref{rem:robust}. The Hilbert-space compact-set theorem \cite[Lemma~2.1]{BM99} also gives this conclusion for these pencil ranges. Yet no line complements the whole family.
\end{remark}

\section{Analytic families without common complements}\label{sec:jouk}

Must an analytic family of complemented subspaces have a common complement near each compact set of parameters? The example below gives a negative answer already in $\C^2$. The compact-set theorem for Hilbert-space operator pencils therefore uses more than analyticity of their ranges. We examine this distinction before constructing complements in Banach spaces.

From now on $X$ is a nonzero complex Banach space and $T\in B(X)$. We let $\rho_\ell(T)$ consist of the $\lambda$ for which $\lambda-T$ is injective with closed \emph{complemented} range. Equivalently, $\lambda-T$ is left invertible in $B(X)$, so that $\rho_\ell(T)$ is open. We continue to write $\sigma_\ell(T)=\C\setminus\rho_\ell(T)$.

Let $\Omega$ be open and connected with compact closure in $\rho_\ell(T)$. Choose a connected open neighborhood $U$ of $\overline\Omega$ whose closure is compact in $\rho_\ell(T)$. A sufficiently small $\varepsilon$-neighborhood of $\overline\Omega$ has these properties.

An analytic family of closed complemented subspaces $M(\lambda)$ means a family locally of the form $M(\lambda)=\Ran P(\lambda)$, where $P(\lambda)$ is an operator-norm analytic family of bounded projections.

Allan's theorem \cite[Cor.~11.14]{Muller}, \cite[Thm.~6.10.4(ii)]{GL} gives an analytic left inverse on $\rho_\ell(T)$. For a separable Hilbert space, \cite[Lemma~2.1]{BM99} gives a left resolvent on $U$ (in finite dimension use the ordinary resolvent).

M\"uller asks for generalized resolvents near arbitrary compact subsets of the Saphar resolvent set \cite[Remark~C.13.2, p.~147]{Muller}. His identity is for all pairs of parameters. On a connected neighborhood the two conventions agree after changing the signs of the pencil and its inverse. Even for left-invertible pencils this question goes beyond the centered discs in Proposition~\ref{prop:disc}. The example in \cite[Theorem~1.1]{GolCompact} excludes a left resolvent near a circle in an annulus of left invertibility. Section~\ref{sec:open} explains the consequence for Fredholm complements.

For the connected compact set $\overline\Omega$ we can formulate the question entirely in terms of the pencil ranges. A left resolvent near $\overline\Omega$ has a fixed kernel on the component containing $\overline\Omega$. Conversely, a common closed complement of $\Ran(\lambda-T)$ for all $\lambda\in\overline\Omega$ persists near each such $\lambda$ by the local formula in Section~\ref{sec:P4}. The resulting left inverses agree on overlaps by uniqueness for the prescribed kernel. This is the Banach-space version of Proposition~\ref{prop:equiv}(3)$\Leftrightarrow$(4).

Theorem~\ref{thm:fredholm} produces such a complement by modifying a given Fredholm complement in finitely many dimensions. What can go wrong if all we assume about the range family is analyticity? For an early example of Douady involving analytic lines, see \cite[pp.~213--214]{Saphar65}.

\begin{example}[The Joukowski family]\label{ex:jouk}
A family of lines in $\C^2$ has no common complement precisely when every line occurs in the family. To make a given nonzero vector $(a,b)$ lie on one of the lines, we want a scalar equation in $\lambda$ that always has a root in $\overline{\mathbb D}$. For a quadratic it suffices to have the same nonzero leading and constant coefficients, since then the roots have product one. This suggests the row and its kernel
\[
\Lambda(\lambda)=(\lambda^2+1,\lambda),\qquad M(\lambda)=\Ker\Lambda(\lambda).
\]
For $u(\lambda)=(1,-\lambda)^{\mathsf T}$ we have $\Lambda(\lambda)u(\lambda)=1$. Thus $I-u(\lambda)\Lambda(\lambda)$ is an entire projection onto the line $M(\lambda)$.

A common complement would be spanned by a vector $(a,b)\ne0$ for which $a\lambda^2+b\lambda+a$ never vanishes on $\overline{\mathbb D}$. If $a\ne0$ the product of the roots rules this out. If $a=0$ the polynomial vanishes at zero. Hence the family on the closed disc has no common complement.

Over the \emph{open} disc the family does have a common complement, namely $\C(1,0)$, since $\lambda^2+1$ has no zeros there. This line ceases to be a complement at the boundary points $\lambda=\pm i$. The failure established above is on the compact parameter set $\overline{\mathbb D}$.

In the dual projective line the map $\lambda\mapsto[\lambda^2+1:\lambda]$ is the Joukowski map $\lambda+1/\lambda$, taking the value $\infty$ at zero. Its image of $\overline{\mathbb D}$ is the whole Riemann sphere.
\end{example}

In the separable Hilbert-space setting, the range families $\Ran(\lambda-T)$ cannot exhibit this compact-set obstruction, by \cite[Lemma 2.1]{BM99}. The next section records additional structure specific to an operator pencil.

\section{The model space and the division property}\label{sec:model}

The next construction represents vectors of $X$ by analytic functions whose value at $a\in U$ is zero precisely when the vector lies in $\Ran(a-T)$. Taking a preimage under $a-T$ will then divide the function by $a-\lambda$. This is the operation that removes determinant zeros in Section~\ref{sec:fin}.

For this construction, suppose that there is an analytic family of surjections $\Lambda(\lambda):X\to Z$, $\lambda\in U$, onto a fixed Banach space $Z$, with $\Ker\Lambda(\lambda)=\Ran(\lambda-T)$. Such a family identifies the quotients $X/\Ran(\lambda-T)$ with $Z$. The resulting function representation is called a quotient model. Conditions ensuring its existence are given below. We fix $\Lambda$ and put
\[
\Gamma:X\to\Hol(U,Z),\qquad (\Gamma x)(\lambda)=\Lambda(\lambda)x,\qquad F:=\Gamma(X).
\]
The map $\Gamma$ need not be injective. Its kernel $\bigcap_{\lambda\in U}\Ran(\lambda-T)$ is closed and $T$-invariant, since $T$ commutes with each $\lambda-T$. The map $x+\Ker\Gamma\mapsto\Gamma x$ identifies the vector space $X/\Ker\Gamma$ with $F$.

For $a\in U$ and $f\in\Hol(U,Z)$ with $f(a)=0$, the quotient $f/(\lambda-a)$ is understood as its analytic extension at $a$, with value $f'(a)$. The division property for $F$ means that this extended function belongs to $F$ whenever $f\in F$ and $f(a)=0$, as in the scalar model of Section~\ref{sec:codim1}.

\begin{lemma}[Multiplication and division on the model space]\label{lem:div}
\begin{enumerate}
\item $\Gamma(Ty)=\lambda\,\Gamma(y)$ for all $y\in X$. The operator induced by $T$ on $X/\Ker\Gamma$ acts on $F$ as multiplication by the variable.
\item (Division) If $f=\Gamma x\in F$ and $f(a)=0$ for some $a\in U$, then $x=(a-T)y$ for some $y\in X$ and $f=(a-\lambda)\Gamma y$. In particular, $f/(\lambda-a)\in F$.
\end{enumerate}
\end{lemma}

\begin{proof}
(1) $\Lambda(\lambda)(\lambda-T)y=0$ since $(\lambda-T)y\in\Ran(\lambda-T)=\Ker\Lambda(\lambda)$. Hence $\Lambda(\lambda)Ty=\lambda\Lambda(\lambda)y$.
(2) $f(a)=\Lambda(a)x=0$ means $x\in\Ran(a-T)$, so $x=(a-T)y$, and by (1), $\Gamma x=(a-\lambda)\Gamma y$.
\end{proof}

Example~\ref{ex:jouk} has neither property. For its displayed family $\Lambda$, the space $F$ is spanned by $\lambda^2+1$ and $\lambda$. It contains $\lambda$, but contains neither $\lambda^2$ nor $1$, since in any member of $F$ the constant coefficient equals the coefficient of $\lambda^2$. Both multiplication by the variable and division at the zero $0$ therefore take $\lambda$ outside $F$.

For a closed subspace $N$ and a fixed $\lambda$, the restriction $\Lambda(\lambda)|_N:N\to Z$ is injective precisely when $N\cap\Ran(\lambda-T)=\{0\}$. It is surjective precisely when $N+\Ran(\lambda-T)=X$. Indeed, for any $x\in X$, finding $n\in N$ with $x-n\in\Ran(\lambda-T)$ amounts to solving $\Lambda(\lambda)n=\Lambda(\lambda)x$. If $N$ is a common complement on $\overline\Omega$, the inverse of the restriction at one parameter gives a bounded isomorphism $Y:Z\to N$. Conversely, for a bounded injection $Y:Z\to X$ with closed range, $Y(Z)$ is such a common complement exactly when
\begin{equation}\label{eq:inv}
\Lambda(\lambda)Y\in\GL(Z)\qquad\text{for all }\lambda\in\overline\Omega .
\end{equation}

When do these quotient maps exist on all of $U$? The spaces $M(\lambda)=\Ran(\lambda-T)$ form a holomorphic family of complemented subspaces \cite[Prop.~6.10.1]{GL}. Indeed, for an analytic left inverse $L(\lambda)$ the projections $(\lambda-T)L(\lambda)$ have these ranges. Fix $\lambda_0\in U$. If $U$ is simply connected, Gohberg and Leiterer \cite[Thm.~6.8.6(i)]{GL} give a holomorphic $A:U\to\GL(X)$ with $A(\lambda)M(\lambda_0)=M(\lambda)$. Taking $Z=X/M(\lambda_0)$ and writing $q$ for the quotient map, we can then put $\Lambda(\lambda)=qA(\lambda)^{-1}$.

For general $U$ it suffices that $\GL(M(\lambda_0))$ and $\GL(X/M(\lambda_0))$ be connected \cite[Thm.~6.8.6(ii)]{GL}. For the underlying holomorphic bundle theory see Bungart \cite{Bungart} and \cite[Chs.~5--6]{GL}. The connectedness condition holds for Hilbert spaces. Indeed, the polar decomposition $S=W|S|$ of an invertible operator gives the path $W((1-t)|S|+tI)$ from $S$ to the unitary $W$. The bounded Borel functional calculus gives $W=e^{iA}$ for some bounded selfadjoint $A$, so $t\mapsto e^{itA}$ joins the identity to $W$. The arguments below work in general Banach spaces without assuming a global quotient model.

\section{Division in finite codimension}\label{sec:fin}

The compact-set theorem for finite range codimension is classical. Mbekhta proves existence of generalized resolvents near compact subsets of connected components of the set of regular Fredholm parameters \cite[Theorem~3.1, p.~374]{Mbekhta95}. He constructs common finite-dimensional range complements \cite[Lemma~3.3 and Theorem~3.2, pp.~374--376]{Mbekhta95}. For infinite range codimension his Theorem~3.2 also gives finite-dimensional subspaces meeting each range over the prescribed compact set only in $\{0\}$.

Our first proof deduces the finite-codimension result from Theorem~\ref{thm:fredholm} with initial Fredholm complement $\{0\}$. The second proof gives the division argument that the later theorem extends. We first carry it out in fixed quotient coordinates and then show why local coordinates suffice.

\begin{theorem}[Finite codimension]\label{thm:fin}
Let $X$ be a Banach space, $T\in B(X)$, and $\Omega$ open with $\overline\Omega\subset\rho_\ell(T)$ compact. Suppose $\codim\Ran(\lambda-T)<\infty$ for $\lambda\in\Omega$ (equivalently, $\lambda-T$ is an injective Fredholm operator for $\lambda\in\Omega$). Then $T$ has a left resolvent on each component of $\Omega$.
\end{theorem}

\begin{proof}[First proof, via Theorem~\ref{thm:fredholm}]
Let $\Omega_0$ be a component of $\Omega$. Its closure is compact and connected in $\rho_\ell(T)$, so it has a connected open neighborhood $U\subseteq\rho_\ell(T)$. The codimension of $\Ran(\lambda-T)$ is locally constant there. In fact a local analytic left inverse $L$ gives norm-continuous projections $I-(\lambda-T)L(\lambda)$ onto complements of the ranges. Two nearby projections $P,Q$ have isomorphic ranges, since
\[
QP+(I-Q)(I-P)=I+(Q-P)(2P-I)
\]
intertwines $P$ and $Q$ and is invertible for $Q$ sufficiently close to $P$. Thus the finite codimension on $\Omega_0$ persists throughout $U$. Now $N_0=\{0\}$ is a Fredholm complement on $U$. Theorem~\ref{thm:fredholm}, whose proof is independent of this section, gives an exact common complement near $\overline{\Omega_0}$ and hence a left resolvent on $\Omega_0$.
\end{proof}

What should we change when a tentative complement fails at one parameter $a$? In quotient coordinates its spanning vectors give the columns of a square matrix. A zero of the determinant supplies a linear combination of columns vanishing at $a$. If we can divide that combination by $\lambda-a$ and still obtain a column coming from a fixed vector of $X$, we can lower the order of the zero by one. Lemma~\ref{lem:div} supplies precisely this division.

The compact set will be $\overline\Omega$. Its boundary points are interior points of the larger domain on which we divide.

\begin{proof}[Second proof, by division]
Working one component at a time, we may assume $\Omega$ connected. Choose a connected open neighborhood $U$ of $\overline\Omega$ in $\rho_\ell(T)$. By local constancy, as proved above, the range codimension is a fixed finite number $n$ throughout $U$. If $n=0$ the ordinary resolvent suffices. Suppose $n\ge1$.

\emph{Fixed quotient coordinates.} First assume we have maps $\Lambda(\lambda):X\to\C^n$ on $U$ as in Section~\ref{sec:model}. By \eqref{eq:inv} we seek $x_1,\ldots,x_n\in X$ such that
\[
D(\lambda):=\det\big(\Lambda(\lambda)x_1,\dots,\Lambda(\lambda)x_n\big)\ne0\qquad(\lambda\in\overline\Omega).
\]
At a fixed $\lambda_0\in\Omega$ choose $x_j$ with $\Lambda(\lambda_0)x_j=e_j$, using surjectivity. Then $D(\lambda_0)=1$. The analytic function $D$ therefore has only finitely many zeros in $\overline\Omega$. Denote their total multiplicity by $m$.

Suppose $D(a)=0$ at $a\in\overline\Omega$. Choose $c=(c_1,\ldots,c_n)\ne0$ with $\sum_i c_i\Lambda(a)x_i=0$ and fix $j$ with $c_j\ne0$. The vector $\sum_i c_ix_i$ belongs to $\Ran(a-T)$, so for some $y\in X$ we have
\[
\sum_i c_ix_i=(a-T)y,\qquad
\sum_i c_i\Lambda(\lambda)x_i=(a-\lambda)\Lambda(\lambda)y
\]
by Lemma~\ref{lem:div}. Replace $x_j$ by $-y$ and keep the other vectors. Replacing column $j$ by the displayed sum of columns multiplies the determinant by $c_j$, since every other term has a repeated column. Dividing that column by $\lambda-a$ gives the determinant of the new tuple,
\[
\widetilde D(\lambda)=\frac{c_jD(\lambda)}{\lambda-a},
\qquad \widetilde D(a)=c_j D'(a).
\]
Thus the order at $a$ drops by one, and all other orders are unchanged. After $m$ steps the final determinant is nonzero on $\overline\Omega$. For the resulting tuple the map $Ye_i=x_i$ is injective by invertibility at $\lambda_0$ and has closed range by finite dimensionality. Equation~\eqref{eq:inv} gives the desired common complement $Y(\C^n)$.

\emph{Local quotient coordinates.} The determinant itself depends on the coordinates. We need only its zeros and their orders. Near each $b\in U$ fix an $n$-dimensional complement $N_b$ of $\Ran(b-T)$ and an isomorphism $J_b:\C^n\to N_b$. By Section~\ref{sec:P4}, on a small disc $V_b\subset U$ about $b$ there is an analytic left inverse $L_b(\lambda)$ with kernel $N_b$. Then
\[
\Lambda_b(\lambda)=J_b^{-1}\bigl[I-(\lambda-T)L_b(\lambda)\bigr]
\]
has kernel $\Ran(\lambda-T)$ and satisfies $\Lambda_b(\lambda)J_b=I$. On $V_b\cap V_d$,
\[
\Lambda_d(\lambda)=\bigl(\Lambda_d(\lambda)J_b\bigr)\Lambda_b(\lambda).
\]
Indeed, $x-J_b\Lambda_b(\lambda)x$ belongs to the common kernel. The factor $\Lambda_d(\lambda)J_b$ is holomorphic and invertible, with inverse $\Lambda_b(\lambda)J_d$.

For any fixed tuple, the determinants in two such discs therefore differ on their overlap by a nowhere vanishing analytic factor. They have the same zeros with the same orders there. Choose the initial tuple in coordinates at $\lambda_0$ as above. No local determinant can vanish identically, since the identity theorem would propagate that vanishing along overlapping discs in the connected domain $U$ back to $\lambda_0$. The common zero set so defined is closed and discrete in $U$, and the total multiplicity in $\overline\Omega$ is finite.

At a zero $a$ the column relation in any disc containing $a$ gives $\sum_i c_ix_i=(a-T)y$ in $X$. Applying $\Lambda_b(\lambda)$ to this vector identity gives the same division formula on \emph{every} $V_b$, even when $a\notin V_b$. Thus the single replacement $x_j\mapsto-y$ lowers the order at $a$ by one without creating a zero elsewhere. When the total multiplicity reaches zero, the span of the final tuple complements every range on $\overline\Omega$ by the pointwise criterion preceding \eqref{eq:inv}. The constant-kernel argument of Section~\ref{sec:P4} gives the left resolvent on $\Omega$.
\end{proof}

The following equality allows a different left inverse for each smaller radius. It leaves attainment at the endpoint undecided.

\begin{corollary}[Zem\'anek's equality in the Fredholm case]\label{cor:fin}
In every Banach space $X$, if $T$ is left invertible and Fredholm, then
\[
\operatorname{dist}(0,\sigma_\ell(T))=\sup\{1/r(S): ST=I\}.
\]
\end{corollary}

\begin{proof}
The codimension of $\Ran(\lambda-T)$ is locally constant on $\rho_\ell(T)$, as in the first proof of Theorem~\ref{thm:fin}. It is therefore finite throughout the centered disc $|\lambda|<d:=\dist(0,\sigma_\ell(T))$. The inequality $\ge$ follows from the Neumann-series bound for each left inverse proved at the beginning of Section~\ref{sec:P4}.

For $\le$, given $0<\rho<d$, Theorem~\ref{thm:fin} gives a left resolvent $L$ on $\{|\lambda|<\rho'\}$ for some $\rho<\rho'<d$. Its Taylor expansion at $0$ is $L(\lambda)=-\sum_{k\ge0}\lambda^kS_0^{k+1}$ with $S_0=-L(0)$ a left inverse of $T$. This is the expansion supplied by the resolvent identity, as in the proof of Proposition~\ref{prop:equiv}. Cauchy's estimates on smaller concentric circles and the spectral-radius formula show that convergence on $|\lambda|<\rho'$ gives $r(S_0)\le1/\rho'<1/\rho$. Since $\rho$ can be chosen arbitrarily below $d$, the supremum of the reciprocal spectral radii is at least $d$.
\end{proof}

Theorem~\ref{thm:fredholm} carries the division principle to a prescribed, possibly infinite-dimensional Fredholm complement. Its augmented range map is Fredholm, and each prescribed division replacement lowers a local multiplicity by one. The resulting exact complement is a finite-dimensional modification of the initial subspace. After exactness has been arranged at one parameter, both constructions have a closed discrete singular set with finite local multiplicities. Compactness then leaves finitely many singularities to treat, so the division process terminates. On a whole component a discrete singular set need not be finite. The constructions therefore give complements near each prescribed compact subset, without asserting one common complement on the whole component.

For the Fredholm distance formula, see also Badea and Mbekhta \cite[Corollary~3.4]{BM97}. The example in Theorem~\ref{thm:A} concerns their question about attainment \cite[Problem~3.5]{BM97}.

\section{Division for Fredholm complements in arbitrary codimension}\label{sec:fredholm}

Let $X$ be a nonzero complex Banach space, $T\in B(X)$, $U\subseteq\rho_\ell(T)$ open and connected, and $K\subset U$ compact. Suppose a fixed closed subspace $N_0$ meets each $\Ran(\lambda-T)$, $\lambda\in U$, in a finite-dimensional subspace and their sum is closed of finite codimension. Can we eliminate both the overlap and the missing directions near $K$ by changing $N_0$ in only finitely many dimensions?

At one parameter the two corrections are immediate. We shall see why making them there confines all remaining failures of exactness to a discrete set. Division will then allow us to treat each of the finitely many failures on $K$ without undoing our work at the other points.

\subsection{Fredholm pairs and Fredholm complements}

Recall that a bounded operator $A$ between Banach spaces is Fredholm if its range is closed and its kernel and cokernel are finite-dimensional. Its index is the dimension of its kernel minus that of its cokernel. We use the local constancy of the index on the Fredholm operators and the invariance of Fredholmness and index under compact perturbations.

Two closed subspaces $M,N\subseteq X$ form a \emph{Fredholm pair} if $\dim(M\cap N)<\infty$ and $M+N$ is closed of finite codimension. Put
\[
\ind(M,N)=\dim(M\cap N)-\codim(M+N),\qquad
\sigma_{M,N}(m,n)=m+n\quad((m,n)\in M\times N).
\]

\begin{lemma}[Fredholm pairs]\label{lem:pairs}
Let $M,N$ be closed subspaces of $X$.
\begin{enumerate}
\item[(a)] The pair $(M,N)$ is Fredholm if and only if $\sigma_{M,N}:M\times N\to X$ is Fredholm. In that case $\ind(M,N)=\ind\sigma_{M,N}$.
\item[(b)] If $(M,N)$ is Fredholm, enlarging $M$ by $e<\infty$ dimensions or passing to a closed subspace of $M$ of codimension $e$ preserves Fredholmness of the pair. The index increases by $e$ in the first case and decreases by $e$ in the second.
\item[(c)] If $(M,N)$ is Fredholm, one obtains a closed complement $M''$ of $N$ in $X$ by removing $M\cap N$ from $M$ along a closed complement and adjoining a finite-dimensional subspace.
\end{enumerate}
\end{lemma}

\begin{proof}
(a) The map $\sigma_{M,N}$ has range $M+N$ and kernel $\{(m,-m):m\in M\cap N\}$. This gives both assertions.

(b) If $M'=M\oplus E$ with $\dim E=e$, the sum map for $(M',N)$ has the form $[\sigma_{M,N},B]$ on $(M\times N)\oplus E$, where $B$ is the inclusion of $E$ into $X$. Replacing $B$ by zero changes the operator by finite rank. The resulting map has the same range as $\sigma_{M,N}$ and its kernel is $\Ker\sigma_{M,N}\oplus E$. Thus both this map and $\sigma_{M',N}$ are Fredholm with index $\ind(M,N)+e$.

If $M'$ is closed of codimension $e$ in $M$, write $M=M'\oplus E$ with $\dim E=e$. This time $\sigma_{M,N}=[\sigma_{M',N},B]$. Deleting $B$ leaves a Fredholm operator of index $\ind(M,N)$ with range $\Ran\sigma_{M',N}$ and kernel $\Ker\sigma_{M',N}\oplus E$. Thus $\sigma_{M',N}$ is Fredholm of index $\ind(M,N)-e$.

(c) The finite-dimensional space $F=M\cap N$ admits a closed complement $M'$ in $M$ by Hahn--Banach. Then $M'\cap N=\{0\}$ and $M'+N=M+N$. Choose a finite-dimensional complement $E$ of this closed sum in $X$. Now $M''=M'\oplus E$ is closed and $M''+N=X$. If $m'+e\in N$ for $m'\in M'$ and $e\in E$, then $e\in E\cap(M'+N)=\{0\}$, whence $m'=0$ as well.
\end{proof}

\begin{definition}[Fredholm complements]\label{def:fredcomp}
A closed subspace $N_0\subseteq X$ is a \emph{Fredholm complement of $T$ on $U$} if $(N_0,\Ran(\lambda-T))$ is a Fredholm pair for every $\lambda\in U$, and an \emph{exact complement at $\lambda$} if $X=\Ran(\lambda-T)\dsum N_0$. The \emph{singular set} of $N_0$ is $\Sigma(N_0):=\{\lambda\in U: N_0 \text{ is not an exact complement at }\lambda\}$.
\end{definition}

For the pair $(N_0,\Ran(\lambda-T))$ the domain of the sum map varies with $\lambda$. We can keep the domain fixed by writing each range vector uniquely as $(\lambda-T)x$. This gives the \emph{augmented range map}
\[
\Phi_\lambda=\Phi^{N_0}_\lambda: X\oplus N_0\to X,\qquad \Phi_\lambda(x,n):=(\lambda-T)x+n.
\]
The second-coordinate projection identifies $\Ker\Phi_\lambda$ with $N_0\cap\Ran(\lambda-T)$ by injectivity of $\lambda-T$. The range of $\Phi_\lambda$ is $N_0+\Ran(\lambda-T)$. Thus $N_0$ is a Fredholm complement on $U$ precisely when every $\Phi_\lambda$ is Fredholm. In that case the index of the pair equals $\ind\Phi_\lambda$ and is constant on $U$, since $\Phi_\lambda$ depends continuously on $\lambda$. Exactness at $\lambda$ is equivalent to invertibility of $\Phi_\lambda$.

A Fredholm complement is \emph{normalized} on $U$ if its augmented range map has index zero throughout $U$ and is invertible at some point of $U$. A \emph{normalization} of a given Fredholm complement is a finite-dimensional modification with this property.

\subsection{Exact complements near compact sets}

\Needspace{16\baselineskip}
\begin{theorem}[The Fredholm-complement theorem]\label{thm:fredholm}
Let $U\subseteq\rho_\ell(T)$ be open and connected, $K\subset U$ compact and $N_0$ a Fredholm complement of $T$ on $U$. There are a connected open set $W$ with $K\subset W\subseteq U$ and a closed subspace $N\subseteq X$ such that
\[
X=\Ran(\lambda-T)\dsum N\qquad(\lambda\in W).
\]
The intersection $N\cap N_0$ has finite codimension in both $N$ and $N_0$. Thus $T$ has a left resolvent on $W$ whose kernel is a finite-dimensional modification of $N_0$.

More precisely, let $\widetilde N_0$ be a normalization of $N_0$ supplied by Lemma~\ref{lem:normalize}. After this initial finite-dimensional modification, the division procedure takes exactly
\[
\delta_K(\widetilde N_0):=\sum_{a\in\Sigma(\widetilde N_0)\cap K}m(\widetilde N_0,a)
\]
rank-one replacement steps, where $m$ is defined in Definition~\ref{def:mult}. This count is relative to the chosen normalization and excludes the initial removals and additions.
\end{theorem}

The existence assertion follows also from Badea and Mbekhta \cite[Theorems~3.5 and~4.1]{BM01}. Choose a bounded connected open $W$ with $K\subset W$ and $\overline W\subset U$ as in Appendix~\ref{app:hilbert}, using a small disc if $K$ is empty. At each $a\in\overline W$ choose a closed complement $M_a$ of $N_0\cap\Ran(a-T)$ in $N_0$. Then $\Phi^{M_a}_a$ is injective by construction and Fredholm by Lemma~\ref{lem:pairs}(b). Both properties persist on a disc about $a$. Intersect the $M_a$ from a finite subcover to obtain $M$ of finite codimension in $N_0$. Restriction to $X\oplus M$ preserves injectivity and Fredholmness on each such disc. Thus the linear pencil $\Phi^M_\lambda$ is injective and Fredholm on a connected neighborhood of $\overline W$. The cited theorems give a fixed finite-dimensional complement $F$ of its ranges on $W$. Hence $X=\Ran(\lambda-T)\dsum M\dsum F$ there, and $M\dsum F$ is the required modification. We now give the division proof with the stated count.

\subsection{Normalization}

An analytic family of Fredholm operators of index zero can be singular everywhere. We therefore arrange exactness at one point.

\begin{lemma}[Normalization to index zero]\label{lem:normalize}
Under the hypothesis of Theorem~\ref{thm:fredholm}, for any $\lambda_0\in U$ there is a finite-dimensional modification $N_0'$ of $N_0$ which is a Fredholm complement on $U$, of index $0$, and an exact complement at $\lambda_0$.
\end{lemma}

\begin{proof}
Apply Lemma~\ref{lem:pairs}(c) to $(N_0,\Ran(\lambda_0-T))$. In $N_0$ retain a closed complement of $N_0\cap\Ran(\lambda_0-T)$ and adjoin a finite-dimensional complement of $N_0+\Ran(\lambda_0-T)$ in $X$. The resulting $N_0'$ is exact at $\lambda_0$. Each removal and addition can be made one dimension at a time. By Lemma~\ref{lem:pairs}(b), the same changes preserve Fredholmness of the pair at every other parameter. The index of $\Phi^{N_0'}_\lambda$ is zero at $\lambda_0$ and hence throughout $U$.
\end{proof}

In studying the remaining singularities we use $N_0$ to denote a normalized complement.

\subsection{Local structure and discreteness}

For $a\in\C$, two analytic functions define the same germ at $a$ if they agree on a neighborhood of $a$. We write $\mathcal O_a$ for the ring of scalar analytic germs and, for a Banach space $E$, $\germs aE$ for the space of $E$-valued analytic germs, with multiplication by scalar germs. Vectors of $E$ are identified with constant germs.

We denote any infinite dimension by $\infty$. A scalar germ $u$ is a unit in $\mathcal O_a$ precisely when $u(a)\ne0$. Every nonzero scalar germ is $(\lambda-a)^k u$ for a unit $u$ and $k\in\N_0$. For a nonzero scalar germ $h$, we write $\ord_a h$ for this exponent, its order of vanishing at $a$. We put $\ord_a0=+\infty$ for the zero germ and take the determinant of a $0\times0$ matrix to be $1$. An analytic operator family acts on germs by pointwise application.

The domain and target of an augmented range map can both be infinite-dimensional. At a Fredholm point of index zero, its kernel and cokernel have the same finite dimension $p$. Can we eliminate the invertible part of the map and measure its singularity by a determinant of size $p$?

\Needspace{21\baselineskip}
\begin{lemma}[Schur reduction]\label{lem:schur}
Let $\mathcal X,X$ be Banach spaces, $V$ an open neighborhood of $a\in\C$, and $\Phi:V\to B(\mathcal X,X)$ analytic with $\Phi(a)$ Fredholm of index zero. Put $p=\dim\Ker\Phi(a)$ and write
\[
\mathcal X=\mathcal X'\oplus\Ker\Phi(a),\quad
X=\Ran\Phi(a)\oplus X',\qquad
\Phi(\lambda)=\begin{pmatrix}\Phi_{11}&\Phi_{12}\\ \Phi_{21}&\Phi_{22}\end{pmatrix}(\lambda)
\]
using closed complements. Then $\Phi_{11}(a)$ is invertible, the other three blocks vanish at $a$, and on a smaller disc about $a$ the Schur complement
\[
\Xi=\Phi_{22}-\Phi_{21}\Phi_{11}^{-1}\Phi_{12}:\Ker\Phi(a)\to X'
\]
is analytic. With bases fixed in the two $p$-dimensional spaces, the following hold.
\begin{enumerate}
\item[(i)] $\Phi(\lambda)$ is invertible if and only if $\det\Xi(\lambda)\ne0$.
\item[(ii)] Either $\det\Xi\equiv0$ on the disc or the singular points of $\Phi$ there are isolated.
\item[(iii)] The dimension $\dim_\C\big(\germs aX/\Phi(\germs a{\mathcal X})\big)$ equals $\ord_a\det\Xi$. It is finite exactly when $\det\Xi\not\equiv0$.
\end{enumerate}
\end{lemma}

\begin{proof}
The restriction of $\Phi(a)$ to $\mathcal X'$ is a bounded bijection onto $\Ran\Phi(a)$, so $\Phi_{11}(a)$ has a bounded inverse. The other blocks vanish by the choice of decompositions. On a smaller disc $\Phi_{11}$ remains invertible with analytic inverse. In the equation $\Phi(\lambda)(u,v)=(f,g)$ the first row gives $u=\Phi_{11}^{-1}(f-\Phi_{12}v)$. Substitution in the second row leaves the coefficient $\Xi$ on $v$. In block form this elimination gives
\[
\Phi=
\begin{pmatrix}I&0\\ \Phi_{21}\Phi_{11}^{-1}&I\end{pmatrix}
\begin{pmatrix}\Phi_{11}&0\\0&\Xi\end{pmatrix}
\begin{pmatrix}I&\Phi_{11}^{-1}\Phi_{12}\\0&I\end{pmatrix}.
\]
Both triangular factors have analytic inverses, obtained by changing the signs of their off-diagonal blocks. This proves (i), and the isolated-zero theorem applied to $\det\Xi$ gives (ii).

For (iii), the triangular factors act invertibly on the corresponding spaces of germs. Since $\Phi_{11}$ maps $\germs a{\mathcal X'}$ isomorphically onto $\germs a{\Ran\Phi(a)}$, the factorization gives
\[
\germs aX/\Phi(\germs a{\mathcal X})\cong\mathcal O_a^p/\Xi\,\mathcal O_a^p.
\]
We now need only a finite matrix of scalar germs. Put $t=\lambda-a$. In a nonzero matrix choose a nonzero entry of least order $k$, move it to the upper left and multiply its row by a unit to make the entry $t^k$. It divides all entries, so invertible row and column operations clear its column and row. Repeating on the remaining block gives a diagonal matrix with entries powers of $t$ followed by any zeros. These operations preserve the quotient up to isomorphism and multiply the determinant by a unit.

A zero diagonal entry contributes a copy of $\mathcal O_a$ to the quotient, which is then infinite-dimensional over $\C$. Otherwise, for diagonal entries $t^{k_1},\ldots,t^{k_p}$ the quotient is $\bigoplus_j\mathcal O_a/(t^{k_j})$. Truncating Taylor series shows that its dimension is $\sum_j k_j=\ord_a\det\Xi$. For $p=0$ the quotient is zero and the determinant is $1$.
\end{proof}

\begin{lemma}[Discreteness]\label{lem:discrete}
Let $\Phi:U\to B(\mathcal X,X)$ be analytic on the connected open set $U$, Fredholm of index $0$ at every point, and invertible at one point. Then $\Sigma:=\{\lambda\in U:\Phi(\lambda)\text{ is not invertible}\}$ is a discrete closed subset of $U$.
\end{lemma}

\begin{proof}
Let $A$ consist of the points having a neighborhood on which $\Phi$ is nowhere invertible. The set $A$ is open. For $\lambda\notin A$, Lemma~\ref{lem:schur}(ii) gives a punctured neighborhood of $\lambda$ where $\Phi$ is invertible. Thus $U\setminus A$ is open too. Since $\Phi$ is invertible somewhere, connectedness gives $A=\varnothing$. The singular points are therefore isolated, and they form a relatively closed set because invertibility is open.
\end{proof}

For normalized $N_0$, Lemma~\ref{lem:discrete} applied to $\Phi^{N_0}$ shows that $\Sigma(N_0)$ is closed and discrete in $U$. Hence $\Sigma(N_0)\cap K$ is finite.

\subsection{The multiplicity of a singular point}

How many divisions does one singular point require? For the $1\times 1$ matrix $\Xi(\lambda)=(\lambda-a)^q$, the kernel at $a$ has dimension one for every integer $q\ge1$. Put $t=\lambda-a$. The classes of $1,t,\ldots,t^{q-1}$ form a basis of $\mathcal O_a/(t^q)$. Replacing $t^q$ by $t^{q-1}$ lowers this dimension by one, even when $q>1$ and the kernel at $a$ remains one-dimensional.

Lemma~\ref{lem:schur}(iii) suggests measuring multiplicity directly by the quotient of germs for the augmented range map. This definition is independent of the complements used in the Schur reduction.

\begin{definition}[The multiplicity $m(N_0,a)$]\label{def:mult}
For a closed subspace $N_0\subseteq X$ and $a\in U$ put $\mathcal R_a:=\{(\lambda-T)y(\lambda): y\in\germs aX\}\subseteq\germs aX$ and
\[
m(N_0,a):=\dim_\C\Big(\germs aX\,\big/\,\big(\mathcal R_a+\germs a{N_0}\big)\Big)\ \in\ \N_0\cup\{\infty\}.
\]
\end{definition}

\begin{lemma}[Finiteness of the multiplicity]\label{lem:multfinite}
Suppose $\Phi_a^{N_0}$ is Fredholm and $N_0$ is exact on a punctured neighborhood of $a$. Then $m(N_0,a)=\ord_a\det\Xi<\infty$, where $\Xi$ is the Schur complement of $\Phi^{N_0}$ at $a$. Moreover, $m(N_0,a)=0$ if and only if $N_0$ is exact at $a$.
\end{lemma}
\begin{proof}
The augmented map is invertible for all nearby $\lambda\ne a$, so its index at $a$ is zero by local constancy. Since $\mathcal R_a+\germs a{N_0}=\Phi^{N_0}(\germs a{X\oplus N_0})$, Lemma~\ref{lem:schur}(iii) gives the formula, and part~(i) shows that $\det\Xi$ is nonzero off $a$ near $a$. If the map is invertible at $a$, then $p=0$ and $m(N_0,a)=0$. Otherwise $p\ge1$ and every entry of $\Xi$ vanishes at $a$, so $\ord_a\det\Xi\ge p$.
\end{proof}

For the product law and the Schur determinant formula for algebraic multiplicity of Fredholm families, see L\'opez-G\'omez and Sampedro \cite[Theorems~2.2 and~3.3]{LS}.

Under the hypotheses of this lemma, suppose the ranges have finite codimension $n$. Exactness at nearby points gives $\dim N_0=n$. Choose analytic quotient maps $\Lambda(\lambda):X\to\C^n$ locally near $a$ as in Section~\ref{sec:model}, and an isomorphism $Y_0:\C^n\to N_0$. Take a bounded right inverse $J_0$ of $\Lambda(a)$. Since $\Lambda(a)J_0=I$, the maps
\[
J(\lambda)=J_0[\Lambda(\lambda)J_0]^{-1}
\]
are analytic right inverses near $a$. Hence $\Lambda$ maps $\germs aX$ onto $\mathcal O_a^n$ and annihilates $\mathcal R_a$. Conversely, if $\Lambda f=0$ as a germ, then $f(\lambda)\in\Ran(\lambda-T)$ near $a$. With a local analytic left inverse $L(\lambda)$ we have $f(\lambda)=(\lambda-T)L(\lambda)f(\lambda)$, so $f\in\mathcal R_a$. It follows that
\[
\germs aX\,\big/\,\big(\mathcal R_a+\germs a{N_0}\big)
\cong \mathcal O_a^n/(\Lambda Y_0)\mathcal O_a^n.
\]
The diagonal reduction in Lemma~\ref{lem:schur} identifies this dimension with the order of $\det(\Lambda Y_0)$, the determinant used in Theorem~\ref{thm:fin}.

For example, on $H^2$ take $T=M_z$, $U=\mathbb D$, $K=\{0\}$ and $N_0=\C z^q$ with $q\ge2$. This line is exact at $1/2$. With $\Lambda(\lambda)$ equal to evaluation and $Y_0(1)=z^q$, we get $\det(\Lambda(\lambda)Y_0)=\lambda^q$ and $m(N_0,0)=q$. Division at zero passes from $\C z^j$ to $\C z^{j-1}$, whereas an unrestricted rank-one replacement can pass directly from $\C z^q$ to the constants. Thus the division count need not be minimal among arbitrary rank-one replacements.

\subsection{The division step}

At a singular parameter $a$ of a normalized Fredholm complement, choose $0\ne n\in N_0\cap\Ran(a-T)$ and write $n=(a-T)x$. Then
\begin{equation}\label{eq:basic}
n=(a-T)x=(a-\lambda)x+(\lambda-T)x,\qquad\text{i.e.}\qquad n\equiv(a-\lambda)x\ \ \mathrm{mod}\ \Ran(\lambda-T).
\end{equation}
Away from $a$, the classes of $n$ and $x$ generate the same subspace of $X/\Ran(\lambda-T)$. This suggests replacing $\C n$ by $\C x$ while retaining a complementary hyperplane of $N_0$. The following lemma proves that the replacement is closed, preserves exactness at every other parameter where it already holds, and lowers the multiplicity at $a$ by one. It also preserves the Fredholm-complement property on $U$.

\Needspace{16\baselineskip}
\begin{lemma}[Rank-one division]\label{lem:division}
Let $a\in U$ and $N_0\subseteq X$ be closed with $\Phi_a^{N_0}$ Fredholm. Assume $N_0$ is exact on a punctured neighborhood of $a$ and fails to be exact at $a$. Then $\Phi_a^{N_0}$ is singular of index zero by local constancy. Its nonzero kernel gives a vector $0\ne n\in N_0\cap\Ran(a-T)$. Let $x$ be the unique vector with $(a-T)x=n$ and choose $\varphi\in N_0^*$ with $\varphi(n)=1$ by Hahn--Banach. Put
\[
N_1:=\Ker\varphi\oplus\C x.
\]
Then the following hold.
\begin{enumerate}
\item[(i)] At every $\lambda\in U\setminus\{a\}$ where $N_0$ is exact, $N_1$ is also exact.
\item[(ii)] We have $x\notin N_0$, $N_1$ is closed, and $N_0\cap N_1=\Ker\varphi$ has codimension one in each.
\item[(iii)] $m(N_1,a)=m(N_0,a)-1$.
\item[(iv)] $m(N_1,b)=m(N_0,b)$ for every $b\in U\setminus\{a\}$.
\item[(v)] If $N_0$ is a Fredholm complement on $U$, so is $N_1$.
\end{enumerate}
\end{lemma}

\begin{proof}
We first prove (ii). Choose $\mu\ne a$ in the punctured neighborhood where $N_0$ is exact. If $x\in N_0$, then
\[
(\mu-T)x=n+(\mu-a)x\in N_0\cap\Ran(\mu-T)=\{0\}.
\]
Injectivity of $\mu-T$ would give $x=0$, contrary to $(a-T)x=n\ne0$. Thus $x\notin N_0$. Since $\Ker\varphi$ is closed in $X$, $N_1=\Ker\varphi\oplus\C x$ is a closed direct sum, and $N_0\cap N_1=\Ker\varphi$. This common subspace has codimension one in each of $N_0$ and $N_1$.

(i) Fix $\lambda\ne a$ with $X=R\dsum N_0$, $R:=\Ran(\lambda-T)$. By \eqref{eq:basic}, $\C n+R=\C x+R$, hence $R+N_1=R+\Ker\varphi+\C x=R+\Ker\varphi+\C n=R+N_0=X$. If $k+tx\in R$ with $k\in\Ker\varphi$, $t\in\C$, then by \eqref{eq:basic} $k+\frac{t}{a-\lambda}n\in R\cap N_0=0$, so $k=0$ and $t=0$ (as $\varphi(k+sn)=s$). Thus $R\cap N_1=0$.

(iii) Write $\mathcal O=\mathcal O_a$, $t=\lambda-a$, and $\mathcal M_i=\mathcal R_a+\germs a{N_i}$ for $i=0,1$. The decompositions $N_0=\Ker\varphi\oplus\C n$ and $N_1=\Ker\varphi\oplus\C x$, together with \eqref{eq:basic}, give
\[
\mathcal M_0=\mathcal R_a+\germs a{\Ker\varphi}+\mathcal O\,tx,
\qquad
\mathcal M_1=\mathcal R_a+\germs a{\Ker\varphi}+\mathcal O\,x.
\]
Thus $\mathcal M_0\subseteq\mathcal M_1$. The class $[x]$ generates $\mathcal M_1/\mathcal M_0$ and satisfies $t[x]=0$. Every scalar germ $h$ satisfies $h[x]=h(a)[x]$, so the complex dimension is at most one.

Could $[x]$ vanish? Then $x=r+k+thx$ for $r\in\mathcal R_a$, $k\in\germs a{\Ker\varphi}$ and $h\in\mathcal O$. The germ $u=1-th$ is a unit, so $x-u^{-1}k\in\mathcal R_a$. For $\lambda\ne a$ near $a$, the value $x-u(\lambda)^{-1}k(\lambda)$ belongs to both $N_1$ and $\Ran(\lambda-T)$, hence vanishes by (i). This forces $x\in\Ker\varphi$, contradicting (ii). Therefore $\mathcal M_1/\mathcal M_0\cong\mathcal O/(t)$. The natural short exact sequence
\[
0\longrightarrow\mathcal M_1/\mathcal M_0
\longrightarrow\germs aX/\mathcal M_0
\longrightarrow\germs aX/\mathcal M_1\longrightarrow0
\]
has a finite-dimensional middle term by Lemma~\ref{lem:multfinite}. Hence
\[
m(N_0,a)=1+m(N_1,a),
\]
which proves (iii).

(iv) For $b\ne a$, $\lambda-a$ is a unit of $\mathcal O_b$, so by \eqref{eq:basic} $\mathcal O_b\,n+\mathcal R_b=\mathcal O_b\,x+\mathcal R_b$, and the modules $\mathcal R_b+\germs b{N_0}$ and $\mathcal R_b+\germs b{N_1}$ coincide.

(v) By (ii), $N_0$ and $N_1$ contain $\Ker\varphi$ with codimension one. Lemma~\ref{lem:pairs}(b) preserves Fredholmness first on passing from $N_0$ to $\Ker\varphi$ and then on passing from $\Ker\varphi$ to $N_1$. Thus $N_1$ is a Fredholm complement on $U$.
\end{proof}

\begin{remark}[Comparison with the determinant]\label{rem:lambda}
Suppose the analytic quotient maps $\Lambda$ of Section~\ref{sec:model} are available. Let $Y_0:Z\to N_0\subset X$ be a bounded isomorphism onto $N_0$, put $D(\lambda)=\Lambda(\lambda)Y_0$, and write $n=Y_0c$ with $c\ne0$. Set $\psi=\varphi Y_0\in Z^*$, so $\psi(c)=1$. With $x$ as in Lemma~\ref{lem:division}, define
\[
Y_1z=Y_0(z-\psi(z)c)+\psi(z)x.
\]
Under $Y_1$ the summands of $Z=\Ker\psi\oplus\C c$ map isomorphically onto $\Ker\varphi$ and $\C x$, respectively. Thus $Y_1$ is an isomorphism onto $N_1$. Since $\Lambda(\lambda)n=(a-\lambda)\Lambda(\lambda)x$, for $\lambda\ne a$ we have
\[
\Lambda(\lambda)Y_1
=D(\lambda)\left[I+\big((a-\lambda)^{-1}-1\big)c\otimes\psi\right].
\]
The bracket acts as the identity on $\Ker\psi$ and multiplies $c$ by $(a-\lambda)^{-1}$. In finite dimensions its determinant is therefore $(a-\lambda)^{-1}$. Choosing $-x$ gives the column-division sign $(\lambda-a)^{-1}$ without changing $N_1$. The proof of Lemma~\ref{lem:division} constructs the subspaces directly in $X$ without a global family $\Lambda$.

\end{remark}

\subsection{Proof of Theorem~\ref{thm:fredholm}}

Starting with the given $N_0$, let $\widetilde N_0$ be its normalization from Lemma~\ref{lem:normalize}. By Lemmas~\ref{lem:discrete} and~\ref{lem:multfinite}, the set $\Sigma(\widetilde N_0)\cap K$ is finite and each of its points has positive finite multiplicity.

At every stage the current subspace is a Fredholm complement on $U$ and is exact throughout $U\setminus\Sigma(\widetilde N_0)$. Indeed, these properties hold initially and parts~(i) and~(v) of Lemma~\ref{lem:division} preserve them. Each point of $\Sigma(\widetilde N_0)$ thus retains a punctured neighborhood of exactness. By Lemma~\ref{lem:multfinite}, a listed point still needs attention exactly when its current multiplicity is positive. Division there decreases that multiplicity by one while leaving every other multiplicity unchanged, by Lemma~\ref{lem:division}(iii),(iv). We may therefore treat the listed points in any order. After precisely $\delta_K(\widetilde N_0)$ divisions the resulting closed subspace $N$ is exact throughout $K$. If the list was empty, including when $K=\varnothing$, we have $N=\widetilde N_0$.

Each division retains a common closed hyperplane. Finite-dimensional modification is transitive. Indeed, if $M_0\cap M_1$ and $M_1\cap M_2$ each have finite codimension in the two spaces involved, their intersection has finite codimension in $M_1$, hence in both $M_0\cap M_1$ and $M_1\cap M_2$. It therefore has finite codimension in $M_0$ and $M_2$. This proves that $N$ is a finite-dimensional modification of the original $N_0$.

The singular set $\Sigma(N)$ is closed in $U$ by openness of invertibility and is contained in $\Sigma(\widetilde N_0)\setminus K$. Thus $W=U\setminus\Sigma(N)$ is an open neighborhood of $K$. It is connected. Indeed, a polygonal path in $U$ joining two points of $W$ meets only finitely many points of the closed discrete set $\Sigma(N)$. Small disjoint discs in $U$ about these points, missing the endpoints and all other singularities, allow detours along their boundaries.

To obtain the left resolvent, let $P_X:X\oplus N\to X$ be the first-coordinate projection. The augmented map $\Phi^N_\lambda$ is invertible on $W$, so
\[
L(\lambda):=P_X(\Phi^N_\lambda)^{-1},\qquad \lambda\in W,
\]
is holomorphic. If $(\Phi^N_\lambda)^{-1}z=(y,n)$, then $z=(\lambda-T)y+n$ and $L(\lambda)z=y$. In particular,
\[
L(\lambda)(\lambda-T)=I,\qquad \Ker L(\lambda)=N.
\]
Moreover, $\Phi^N_\mu-\Phi^N_\lambda=(\mu-\lambda)P_X$, so the difference-of-inverses formula gives
\[
\begin{aligned}
L(\lambda)-L(\mu)
&=P_X(\Phi^N_\lambda)^{-1}(\Phi^N_\mu-\Phi^N_\lambda)(\Phi^N_\mu)^{-1}\\
&=(\mu-\lambda)L(\lambda)L(\mu).
\end{aligned}
\]
Thus $L$ is a left resolvent on the connected neighborhood $W$ of $K$, with fixed kernel $N$. \qed

\begin{corollary}[Finite codimension and a quotient-model criterion]\label{cor:finrecover}
If $\Ran(\lambda-T)$ has finite codimension on $U$, then every closed complement $N_0$ of one such range is a Fredholm complement on $U$. This recovers Theorem~\ref{thm:fin} as explained in its first proof.

More generally, suppose a quotient model $\Lambda$ as in Section~\ref{sec:model} is available on $U$. Let $Y_0:Z\to X$ be a bounded injection with closed range $N_0$. If $D(\lambda)=\Lambda(\lambda)Y_0$ is Fredholm for every $\lambda\in U$, then $N_0$ is a Fredholm complement on $U$. In particular, this holds if $D(\lambda)-I$ is compact for every $\lambda\in U$.
\end{corollary}
\begin{proof}
For the finite-codimension assertion, $N_0$ is finite-dimensional and each $\Ran(\lambda-T)$ is closed of finite codimension, so the pair is Fredholm.

For the model criterion, fix $\lambda\in U$ and put $M_\lambda=\Ran(\lambda-T)$. The map $Y_0$ identifies $\Ker D(\lambda)$ with $N_0\cap M_\lambda$. Since $\Lambda(\lambda)$ is surjective with kernel $M_\lambda$,
\[
N_0+M_\lambda=\Lambda(\lambda)^{-1}(\Ran D(\lambda)).
\]
The sum is closed because $\Ran D(\lambda)$ is closed. Moreover, $\Lambda(\lambda)$ induces an isomorphism
\[
X/(N_0+M_\lambda)\cong Z/\Ran D(\lambda).
\]
Thus the intersection and the quotient by the sum are finite-dimensional for every $\lambda\in U$. The final assertion follows since a compact perturbation of the identity is Fredholm.
\end{proof}

\section{Compact perturbations and the inverse-radius formula}\label{sec:compact}

Let $X$ be a nonzero complex Banach space and $U\subseteq\rho_\ell(T)$ open and connected. A compact perturbation can destroy injectivity. What happens to a prescribed Fredholm complement at the remaining points?

\begin{proposition}[Compact perturbations preserve Fredholm complements]\label{prop:compact}
Let $N_0$ be a Fredholm complement of $T$ on $U$, let $C\in B(X)$ be compact and put
\[
B=T+C,\qquad U_B=\{\lambda\in U:\lambda-B\text{ is injective}\}.
\]
For every $\lambda\in U_B$ the following hold.
\begin{enumerate}
\item[(a)] $\lambda-B$ has closed complemented range.
\item[(b)] $(N_0,\Ran(\lambda-B))$ is a Fredholm pair.
\end{enumerate}
Consequently $U_B=U\cap\rho_\ell(B)$ is open. If $U_B$ is nonempty, then $U\setminus U_B$ is closed and discrete in $U$, and $U_B$ is connected.
\end{proposition}

The range assertion and the discreteness alternative are classical even without $N_0$. Indeed, if $R(\lambda-T)=I$, then $R(\lambda-B)=I-RC$. Thus $\lambda-B$ has finite nullity and closed complemented range by \cite[Theorem~16.14]{Muller}. On $U$, failure of injectivity therefore coincides with failure to be bounded below. In infinite dimension the alternative follows from \cite[Theorem~18.7 and Remark~19.5]{Muller}, since $U$ lies in one component of the semi-Fredholm set of $B$. In finite dimension use the characteristic polynomial. For the earlier analysis of nullity jumps see Atkinson \cite[\S\S16--17]{Atk}. We give a direct proof that also tracks $N_0$.

\begin{proof}
For every $\lambda\in U$ the operator
\[
\Psi_\lambda:X\oplus N_0\to X,\qquad
\Psi_\lambda(x,n)=(\lambda-B)x+n=\Phi^{N_0}_\lambda(x,n)-Cx
\]
is Fredholm, since $(x,n)\mapsto Cx$ is compact. Here $\Phi^{N_0}_\lambda$ is the augmented map for $T$.

First we need closedness of $\Ran(\lambda-B)$. This is the image of the closed subspace $M=X\oplus\{0\}$ under $\Psi_\lambda$. Put $F=\Ker\Psi_\lambda$ and let $q$ be the quotient map onto $(X\oplus N_0)/F$. Since $F$ is finite-dimensional, $M+F=q^{-1}(q(M))$ is closed, so $q(M)$ is closed. The isomorphism induced by $\Psi_\lambda$ from the quotient onto its closed range sends $q(M)$ onto $\Ran(\lambda-B)$, proving closedness in $X$.

For $\lambda\in U_B$ the second-coordinate projection identifies $\Ker\Psi_\lambda$ with $N_0\cap\Ran(\lambda-B)$. Indeed, for each $n$ in this intersection, $(\lambda-B)x=-n$ has a unique solution. The sum $N_0+\Ran(\lambda-B)$ is the range of $\Psi_\lambda$ and has finite codimension. This proves (b), and Lemma~\ref{lem:pairs}(c) supplies the closed complement in (a). Thus $U_B=U\cap\rho_\ell(B)$ is open.

Suppose $\lambda_0\in U_B$. We want to detect the failures of injectivity on all of $U$ by a Fredholm family invertible at $\lambda_0$. Apply Lemma~\ref{lem:pairs}(c) to $(N_0,\Ran(\lambda_0-B))$ to obtain a finite-dimensional modification $N'$ exact for $B$ at $\lambda_0$. The same removals and additions preserve the Fredholm-pair property for the \emph{original} ranges $\Ran(\lambda-T)$ at every $\lambda\in U$ by Lemma~\ref{lem:pairs}(b). Thus our first paragraph with $N'$ in place of $N_0$ gives an analytic Fredholm family
\[
X\oplus N'\longrightarrow X,\qquad (x,n')\longmapsto(\lambda-B)x+n'
\]
on all of $U$. It is invertible at $\lambda_0$ and hence has index zero throughout $U$. Lemma~\ref{lem:discrete} makes its singular set closed and discrete in $U$. At each $\lambda\in U\setminus U_B$ a nonzero vector $(x,0)$ lies in the kernel. Thus $U\setminus U_B$ is discrete, and we already know it is relatively closed. Removing these points leaves $U_B$ connected by the path argument in the proof of Theorem~\ref{thm:fredholm}.
\end{proof}

\begin{corollary}[Compact perturbations of left resolvents]\label{cor:compact}
Let $U\subseteq\rho_\ell(T)$ be open and connected. Suppose $T$ has a left resolvent on $U$ with kernel $N_0$, $C\in B(X)$ is compact and $K\subset U$ is compact. Assume that $\lambda-(T+C)$ is injective for every $\lambda\in K$. Then $T+C$ has a left resolvent near $K$. If $K$ is nonempty, there is a connected open neighborhood $W$ of $K$ in $U\cap\rho_\ell(T+C)$ on which the resolvent has a constant kernel that is a finite-dimensional modification of $N_0$. Given any connected open $V$ with $K\subset V\subseteq U\cap\rho_\ell(T+C)$, we can choose such a $W$ inside $V$.
\end{corollary}

\begin{proof}
For nonempty $K$, Proposition~\ref{prop:compact} shows that $U\cap\rho_\ell(T+C)$ contains $K$, is connected and admits $N_0$ as a Fredholm complement of $T+C$. Theorem~\ref{thm:fredholm} applies on that set, or directly on $V$ if one is prescribed. The application on $V$ works also for $K=\varnothing$. Without a prescribed $V$, existence near the empty set is vacuous.
\end{proof}

For nonempty $K$, the same conclusion follows if we start with a Fredholm complement $N_0$ of $T$ on $U$. Indeed, for $B=T+C$ the injectivity hypothesis gives $K\subset U_B$. Proposition~\ref{prop:compact} makes $U_B$ open and connected and preserves $N_0$ as a Fredholm complement of $B$ there. Theorem~\ref{thm:fredholm} now supplies the required modification on a connected neighborhood of $K$ in $U_B$, or in the prescribed $V$.

Once $K\subset\rho_\ell(T+C)$ is known, existence near $K$ on a separable Hilbert space follows from \cite[Lemma~2.1]{BM99}. For the connected neighborhood when $K\ne\varnothing$ see Appendix~\ref{app:hilbert} and Proposition~\ref{prop:compact}. The finite-dimensional modification on a Banach space can also be obtained by the reduction following Theorem~\ref{thm:fredholm}. Proposition~\ref{prop:open} treats an initially disconnected neighborhood.

Write $D_s=\{\lambda:|\lambda|<s\}$ for $s>0$.

\Needspace{13\baselineskip}
\begin{corollary}[Kernel control and a lower bound for the inverse radius]\label{cor:zemanek}
Let $\rho>0$ and suppose $A\in B(X)$ has a left resolvent on $D_s$ for every $0<s<\rho$. Let $C\in B(X)$ be compact and $B=A+C$. Assume that $\lambda-B$ is injective for every $|\lambda|<\rho$. Then $D_\rho\subseteq\rho_\ell(B)$ and $B$ has a left resolvent on every $D_s$ with $0<s<\rho$.

More precisely, for $0<s<t<\rho$ let $N_t$ be the kernel of any left resolvent of $A$ on $D_t$. There is a connected open set $W$ with $\overline{D_s}\subset W\subseteq D_t$ on which $B$ has a left resolvent whose kernel is a finite-dimensional modification of $N_t$. Moreover,
\[
\rho\le\sup\{1/r(S):SB=I\}\le\dist(0,\sigma_\ell(B)).
\]
In particular, both inequalities are equalities if $\dist(0,\sigma_\ell(B))=\rho$.
\end{corollary}

\begin{proof}
Fix $0<s<t<\rho$ and choose a left resolvent of $A$ on $D_t$ with kernel $N_t$. This subspace complements every $\Ran(\lambda-A)$ on $D_t$. Proposition~\ref{prop:compact}(a) therefore gives $D_t\subseteq\rho_\ell(B)$, and these discs exhaust $D_\rho$. Corollary~\ref{cor:compact} with $U=D_t$ and $K=\overline{D_s}$ gives a left resolvent $L$ of $B$ on a connected open neighborhood $W$ of $\overline{D_s}$ in $D_t$. Its kernel is a finite-dimensional modification of $N_t$.

Put $S=-L(0)$. Then $SB=I$, and the resolvent identity in both orders gives
\[
L(\lambda)+S=\lambda L(\lambda)S=\lambda SL(\lambda).
\]
Hence $(I-\lambda S)^{-1}=I-\lambda L(\lambda)$ for $|\lambda|\le s$. Substituting $\lambda=1/\nu$ excludes every $|\nu|\ge1/s$ from $\sigma(S)$. Compactness of $\sigma(S)$ gives $r(S)<1/s$. Letting $s\uparrow\rho$ proves the lower bound. The upper bound is the Neumann-series estimate of Section~\ref{sec:P4}. The inverse $S$ may depend on $s$, so no attainment conclusion follows from this bound.
\end{proof}

A finite-rank perturbation can increase the distance to the left spectrum. For example, changing $U_+\oplus\tfrac12 I$ on $\ell^2\oplus\C$ to $U_+\oplus I$ increases it from $1/2$ to $1$. The general inverse-radius equality \cite[Theorem~1.1]{GolRadius} applies independently of the extra distance hypothesis in Corollary~\ref{cor:zemanek}. The argument here gives the additional control of the kernel on smaller discs.

\begin{remark}[Banach-space shifts]\label{rem:shifts}
Here a \emph{Banach-space shift} is multiplication $Af(z)=zf(z)$ on a Banach space $X$ of analytic functions from $D_\rho$ into a nonzero complex Banach space $Z$. We require $X$ to contain every constant function, each point evaluation and multiplication by the variable to be bounded, and $f/(z-\lambda)$ to belong to $X$ whenever $f\in X$ and $f(\lambda)=0$ for $|\lambda|<\rho$.

Such an $A$ satisfies the hypothesis of Corollary~\ref{cor:zemanek}. For every $|\lambda|<\rho$, the pencil $\lambda-A$ is injective by analytic continuation, and division gives $\Ran(\lambda-A)=\{f\in X:f(\lambda)=0\}$. The constant functions form a closed subspace $N_0$, since convergence in $X$ implies pointwise convergence. The decomposition $f=(f-f(\lambda))+f(\lambda)$ makes $N_0$ an exact common complement on the disc.

Similarity transports a left resolvent by conjugation. On a common disc the same existence conclusion holds for finite direct sums and finite lower-triangular constructions by the block left-inverse calculation of Remark~\ref{rem:triangular}. That calculation and the constant-kernel argument work on Banach spaces.
\end{remark}

For the forward shift on $\ell^p(\N_0,Z)$, even $p=2$ allows an arbitrary Banach space $Z$. If $\dim Z=\infty$, the range has infinite codimension, so neither the shift nor any compact perturbation of it is Fredholm. We shall determine the full spectral distance under the injectivity hypothesis by finding approximate eigenvectors on the boundary.

\begin{proposition}[Compact perturbations of standard shifts]\label{prop:standardshift}
Let $Z$ be a nonzero complex Banach space, let $1\le p\le\infty$, and put $X=\ell^p(\N_0,Z)$. Let
\[
A(x_0,x_1,x_2,\ldots)=(0,x_0,x_1,\ldots),\qquad B=A+C,
\]
where $C\in B(X)$ is compact. Then
\[
\mathbb T\subseteq\sigma_{\mathrm{ap}}(B)\subseteq\sigma_\ell(B),
\]
where $\sigma_{\mathrm{ap}}(B)=\{\zeta\in\C:\inf_{\|x\|=1}\|(\zeta I-B)x\|=0\}$. If, in addition, $\lambda I-B$ is injective for every $\lambda\in\mathbb D$, then
\[
\mathbb D\subseteq\rho_\ell(B),\qquad
\dist(0,\sigma_\ell(B))=\sup_{\substack{S\in B(X)\\SB=I}}\frac1{r(S)}=1.
\]
Under the same injectivity hypothesis, for every compact $K\subset\mathbb D$, there is a connected open set $W$ with $K\subset W\subseteq\mathbb D$ on which $B$ has a left resolvent. Its constant kernel is a finite-dimensional modification of
\[
E_0=\{(z,0,0,\ldots):z\in Z\}.
\]
\end{proposition}

The difficulty is to keep the boundary approximate eigenvectors after perturbation. Compactness of $C$ need not make their images converge to zero. It does give a subsequence of images converging in norm. If the original vectors stay uniformly separated, we can take successive differences along this subsequence and normalize them.

\begin{proof}
Fix $\zeta\in\mathbb T$ and $z\in Z$ with $\|z\|=1$, and put $m_n=3n^2$ for $n\ge1$. We first record the compactness argument to be used at the boundary. Suppose that a bounded sequence $(u_n)$ satisfies
\[
\varepsilon_n:=\|(\zeta I-A)u_n\|\longrightarrow0,
\qquad \|u_n-u_m\|\ge d>0\quad(n\ne m).
\]
Compactness gives a subsequence $(Cu_{n_j})$ converging in norm. Set
\[
d_j=\|u_{n_{2j}}-u_{n_{2j-1}}\|,\qquad
v_j=\frac{u_{n_{2j}}-u_{n_{2j-1}}}{d_j}.
\]
Then $\|v_j\|=1$, $d_j\ge d$, and
\[
\|(\zeta I-B)v_j\|
\le \frac{\varepsilon_{n_{2j}}+\varepsilon_{n_{2j-1}}+
\|Cu_{n_{2j}}-Cu_{n_{2j-1}}\|}{d}\longrightarrow0.
\]

For $1\le p<\infty$, define
\[
u_n(j)=
\begin{cases}
n^{-1/p}\zeta^{-j}z,&m_n\le j<m_n+n,\\
0,&\text{otherwise}.
\end{cases}
\]
These vectors have disjoint supports, so $\|u_n\|_p=1$ and $\|u_n-u_m\|_p=2^{1/p}$ for $n\ne m$. The interior coordinates of $(\zeta I-A)u_n$ cancel. Its only nonzero coordinates are $m_n$ and $m_n+n$, each of norm $n^{-1/p}$. Thus
\[
\|(\zeta I-A)u_n\|_p=(2/n)^{1/p}\longrightarrow0.
\]
This argument includes $p=1$ and uses no weak convergence of the test vectors.

In the supremum norm, taking coefficients of constant modulus one on an interval leaves two endpoint errors of norm one, however long the interval. Spreading each rise and fall over $n$ coordinates makes the adjacent increments at most $1/n$. For $p=\infty$ we therefore use
\[
h_n(k)=\max\{0,1-|k-n|/n\}\quad(k\in\mathbb Z),\qquad
u_n(j)=\zeta^{-j}h_n(j-m_n)z\quad(j\ge0).
\]
Here $h_n(0)=h_n(2n)=0$, $h_n(n)=1$, and $|h_n(k)-h_n(k-1)|\le1/n$. The nonzero supports $\{m_n+1,\ldots,m_n+2n-1\}$ are disjoint. Hence $\|u_n\|_\infty=1$ and $\|u_n-u_m\|_\infty=1$ for $n\ne m$. For $j\ge1$,
\[
[(\zeta I-A)u_n](j)
=\zeta^{1-j}\bigl(h_n(j-m_n)-h_n(j-1-m_n)\bigr)z.
\]
The coordinate $j=0$ is zero, and the adjacent-increment estimate includes both ends of the support. It follows that
\[
\|(\zeta I-A)u_n\|_\infty=1/n\longrightarrow0.
\]
The compactness argument now applies in the full space $\ell^\infty(\N_0,Z)$. This proof uses only the displayed test vectors and does not require finite sequences to be dense in the ambient space. Since $\zeta$ was arbitrary, this proves the unit-circle inclusion. The inclusion $\sigma_{\mathrm{ap}}(B)\subseteq\sigma_\ell(B)$ follows because a bounded left inverse gives a positive lower bound.

Now assume $\lambda I-B$ is injective throughout $\mathbb D$. Let $S$ be the backward shift, so $SA=I$, $\|S\|=1$ and $\Ker S=E_0$. For $|\lambda|<1$,
\[
L_A(\lambda)=-(I-\lambda S)^{-1}S,\qquad
L_A(\lambda)(\lambda I-A)=I,\qquad
\Ker L_A(\lambda)=E_0.
\]
By the constant-kernel argument of Section~\ref{sec:P4}, $L_A$ is a left resolvent on $\mathbb D$. Corollary~\ref{cor:zemanek} with $\rho=1$ gives $\mathbb D\subseteq\rho_\ell(B)$ and the lower bound $1$ for the supremum. The unit-circle inclusion gives $\dist(0,\sigma_\ell(B))=1$, so equality follows. Corollary~\ref{cor:compact} with $U=V=\mathbb D$ supplies the connected neighborhood $W$ and the asserted modification of $E_0$, including for $K=\varnothing$.
\end{proof}

\noindent\emph{Arbitrarily small rank-one perturbations of the shift.}
The resolvent and its kernel in Proposition~\ref{prop:standardshift} may depend on $K$. Even on scalar $\ell^2$, a rank-one perturbation of arbitrarily small norm can preserve left invertibility throughout $\mathbb D$ and destroy the existence of a left resolvent on the whole disc.

Indeed, given $\varepsilon>0$, choose $N$ with $2^{1-N}<\varepsilon$. Let $T_{\Theta_N}$ be the compression in Theorem~\ref{thm:three-norms} formed from the zeros with $j\ge N$. Its polar isometry $V_{\Theta_N}$ is a unilateral shift of multiplicity one. There is therefore a unitary $J_N$ from the compression space onto $\ell^2$ with $J_NV_{\Theta_N}J_N^*=U_+$. Put
\[
 F_N=J_N(T_{\Theta_N}-V_{\Theta_N})J_N^*,
 \qquad U_++F_N=J_NT_{\Theta_N}J_N^* .
\]
Theorem~\ref{thm:three-norms} and the estimate at the end of Appendix~\ref{app:metrics} give
\[
 \operatorname{rank}F_N=1,\qquad
 0<\|F_N\|=1-\|\Theta_N(0)\|\le 2^{1-N}<\varepsilon .
\]
Since $T_{\Theta_N}$ is a compression of an isometry, $U_++F_N$ is a contraction. It is also similar to the weighted multiplier $T_d$ by Theorem~\ref{thm:three-norms}. Similarity transports the pencil ranges and their complements. Thus $\lambda-(U_++F_N)$ is left invertible for every $\lambda\in\mathbb D$, but its ranges have no common complement on $\mathbb D$ by Theorem~\ref{thm:A}. Injectivity rules out a generalized resolvent there as well, since it would be a left resolvent.

For each fixed compact $K\subset\mathbb D$, Proposition~\ref{prop:standardshift} still gives a left resolvent near $K$. Proposition~\ref{prop:open} below shows that existence near such a fixed $K$ is open in operator norm. The shift $U_+$ itself has a left resolvent on $\mathbb D$, as the proof of Proposition~\ref{prop:standardshift} shows. The sequence $U_++F_N\to U_+$ therefore shows that existence on the whole disc fails to be open at $U_+$, even among contractions whose pencils are left invertible there.

\begin{remark}[Injectivity throughout the disc]\label{rem:injectivity}
Injectivity only at zero does not suffice. On scalar $\ell^2(\N_0)$ fix $0<a<1$ and define
\[
Cx=x_0(ae_0-e_1),\qquad B=U_++C.
\]
Then $Be_0=ae_0$ and $Be_j=e_{j+1}$ for $j\ge1$. Thus $B=a\oplus U_+$ relative to $\C e_0\oplus e_0^\perp$. It is left invertible at zero, but $\Ker(a-B)$ contains $e_0$. Its left spectrum is $\{a\}\cup\mathbb T$, so $\dist(0,\sigma_\ell(B))=a$.
\end{remark}

\section{Existence of Fredholm complements and approximation}\label{sec:open}

Theorem~\ref{thm:fredholm} corrects a given Fredholm complement near a compact set. To see what the initial choice entails, we compare this hypothesis with the existence of a left resolvent on a neighborhood of the same set.

\subsection{Reformulation}

\Needspace{10\baselineskip}
\begin{proposition}[Reformulation of the compact-set question]\label{prop:reform}
Let $U\subseteq\rho_\ell(T)$ be open and connected and $K\subset U$ compact. The following are equivalent.
\begin{enumerate}
\item[(a)] $T$ has a left resolvent on some connected open neighborhood of $K$ contained in $U$.
\item[(b)] $\{\Ran(\lambda-T)\}$ has a common closed complement on some connected open neighborhood of $K$ contained in $U$.
\item[(c)] $T$ has a Fredholm complement on some connected open $V$ with $K\subset V\subseteq U$.
\end{enumerate}
\end{proposition}

\begin{proof}
The equivalence of (a) and (b) follows from the constant-kernel argument of Section~\ref{sec:P4}. An exact common complement is a Fredholm complement of index zero, giving (c). Conversely, under (c) Theorem~\ref{thm:fredholm} applied on $V$ gives (a).
\end{proof}

For compact subsets of a connected left-invertibility domain, this gives a formulation of the question in \cite[C.13.2]{Muller} using Fredholm pairs. In the assertion for \emph{every} compact subset, asking for a connected neighborhood costs nothing. A compact set in $U$ can be enlarged to a compact connected subset of $U$ by covering it with finitely many closed discs in $U$ and joining their centers by polygonal paths in $U$. Such a set lies in one component of any open neighborhood. For the empty set we can take a single point of $U$.

\begin{question}[The compact-set problem in Banach spaces]\label{q:main}
Let $X$ be a Banach space, $T\in B(X)$, $U\subseteq\rho_\ell(T)$ open and connected, $K\subset U$ compact. Is there always a closed subspace $N_0\subseteq X$ and a connected open $V$, $K\subset V\subseteq U$, such that $\dim(N_0\cap\Ran(\lambda-T))<\infty$ and $N_0+\Ran(\lambda-T)$ is closed of finite codimension for every $\lambda\in V$?
\end{question}

The answer is negative in general. Fix $0<r<s<1$. The operator of \cite[Theorem~1.1]{GolCompact} has $U=\{\lambda:r<|\lambda|<1\}\subseteq\rho_\ell(T)$. Take $K=\{\lambda:|\lambda|=s\}$. A Fredholm complement as in the question would give a left resolvent $L$ on a connected neighborhood of $K$ by Proposition~\ref{prop:reform}. Then $G=-L$ would satisfy
\[
G(\lambda)(T-\lambda I)=I,\qquad
G(\lambda)-G(\mu)=(\lambda-\mu)G(\lambda)G(\mu)
\]
for all $\lambda,\mu$ on the circle. Every left inverse is a generalized inverse, so this is precisely the family excluded by that theorem.

For simply connected $U$ the answer is positive. Indeed, $T-\lambda I$ is Saphar for $\lambda\in U$, since it has a left inverse and zero kernel. By \cite[Theorem~1.2]{GolCompact} there is a generalized resolvent $G$ for $T-\lambda I$ on a connected neighborhood of $K$ in $U$. Injectivity turns the inner-inverse equation into $G(\lambda)(T-\lambda I)=I$. Thus $-G$ is a left resolvent for our sign convention, giving even an exact common complement. This left-invertible case also follows from \cite[Theorem~1.2]{GolRadius} applied in $B(X)$.

On a connected open set $V\subseteq U$, suppose that a quotient model $\Lambda$ as in Section~\ref{sec:model} is available. By Corollary~\ref{cor:finrecover}, a bounded injection $Y_0:Z\to X$ with closed range gives a Fredholm complement if $\Lambda(\lambda)Y_0$ is Fredholm throughout $V$. Conversely, normalize any given Fredholm complement at $\lambda_0\in V$ by Lemma~\ref{lem:normalize}, obtaining $N_0'$. Then $\Lambda(\lambda_0)|_{N_0'}$ is an isomorphism onto $Z$. Take
\[
Y_0=(\Lambda(\lambda_0)|_{N_0'})^{-1}:Z\longrightarrow N_0'\subseteq X.
\]
For every $\lambda\in V$, the kernel and cokernel identifications in the proof of Corollary~\ref{cor:finrecover} show that $\Lambda(\lambda)Y_0$ has finite-dimensional kernel and cokernel. The range $\Lambda(\lambda)N_0'$ is closed because its inverse image under the surjection $\Lambda(\lambda)$ is the closed sum $N_0'+\Ran(\lambda-T)$ and $\Lambda(\lambda)$ is a quotient map. Thus $\Lambda(\lambda)Y_0$ is Fredholm on $V$. Its value at $\lambda_0$ is $I$, so its singular set is closed and discrete by Lemma~\ref{lem:discrete}.

\begin{remark}[Necessary features of a counterexample]\label{rem:counter}
Suppose the answer to Question~\ref{q:main} is negative for $T,U,K$. Then $\Ran(\lambda-T)$ has infinite codimension throughout $U$, since otherwise local constancy would make $\{0\}$ a Fredholm complement on $U$. Also $X$ cannot be isomorphic to a separable Hilbert space, since conjugating by an isomorphism transports a left resolvent from the Hilbert-space compact-set theorem of Appendix~\ref{app:hilbert}.

If $K$ is connected, there is no representation $T=A+C$ with $C$ compact and $A$ admitting a Fredholm complement on a connected open set $V$ with $K\subset V\subseteq\rho_\ell(A)$. Indeed, intersect $V$ with $U$. The component containing $K$ lies in the injectivity set of the perturbed pencil. Proposition~\ref{prop:compact} would supply a Fredholm complement there.
\end{remark}

\subsection{A Hilbert-space test}

Theorem~\ref{thm:fredholm} does not use Hilbert-space structure. One might try to recover the Hilbert-space compact-set theorem by taking the orthogonal complement at one base point as a Fredholm complement at every other point. The following example shows that this particular choice fails.

A finite-dimensional overlap would not rule out a Fredholm pair. For the scalar similarity from Section~\ref{sec:counter}, the calculation below puts the one-dimensional orthogonal complement at zero inside another pencil range. Tensoring with a separable infinite-dimensional Hilbert space turns that line into an infinite-dimensional intersection, while the similarity still transports a different common complement on the whole disc.

In the following example, $\ell^2(\N)\otimes E$ denotes the completed Hilbert tensor product, naturally identified with $\ell^2(\N,E)$. For a bounded operator $A$ on $\ell^2(\N)$, the operator $A\otimes I_E$ on this space is determined by $(A\otimes I_E)(h\otimes e)=Ah\otimes e$.

\Needspace{13\baselineskip}
\begin{proposition}[Failure of the orthogonal base-point test]\label{q:hilbert}
Let $E$ be a separable infinite-dimensional Hilbert space and $c>1$. Use the positive operator $X=P^{1/2}$ on $\ell^2(\N)$ from \eqref{eq:P}, and put
\[
\mathsf T=T(c)\otimes I_E,\qquad T(c)=XU_+X^{-1},\qquad a=c^{-1}.
\]
Then $\lambda-\mathsf T$ is left invertible for $|\lambda|<1$ and $\mathsf T$ has a left resolvent on $\mathbb D$. Nevertheless
\[
\Ker\mathsf T^*\subseteq\Ran(a-\mathsf T),\qquad \dim\Ker\mathsf T^*=\infty.
\]
Consequently neither $\Ker\mathsf T^*$ nor any finite-dimensional modification of it forms a Fredholm pair with $\Ran(a-\mathsf T)$.
\end{proposition}

\begin{proof}
Conjugating the standard left resolvent of $U_+\otimes I_E$ by $X\otimes I_E$ gives a left resolvent for $\mathsf T$ on $\mathbb D$. The same similarity carries the first-coordinate subspace $e_1\otimes E$ to a common complement.

To test the orthogonal choice at zero, take a real $t\in(0,1)$ and put $k_t=(1,t,t^2,\ldots)\in\ell^2$. Since $T(c)^*=X^{-1}U_+^*X$, we have
\[
\Ker T(c)^*=\C X^{-1}e_1,\qquad
\Ker(t-T(c))^*=\C X^{-1}k_t.
\]
The inverse of the initial $2\times2$ block of $P$ is $\left(\begin{smallmatrix}1&-c\\-c&1+c^2\end{smallmatrix}\right)$. Hence
\[
\langle X^{-1}e_1,X^{-1}k_t\rangle
=\langle P^{-1}e_1,k_t\rangle
=1-ct.
\]
At $t=a$ this vanishes. Since $\Ran(a-T(c))$ is closed, it contains $\Ker T(c)^*$. Tensoring the orthogonal decompositions with $E$ now gives
\[
\Ker\mathsf T^*=(X^{-1}e_1)\otimes E\subseteq\Ran(a-\mathsf T).
\]
The left side is infinite-dimensional. Every finite-dimensional modification of it retains a subspace of finite codimension in that kernel, so its intersection with $\Ran(a-\mathsf T)$ remains infinite-dimensional.
\end{proof}

In particular, the orthogonal projection onto $\Ker(\mathsf T^*-a)$ vanishes on $\Ker\mathsf T^*$. This failure already occurs inside any smaller disc of radius $r$ with $a<r<1$. How far from the base point is the orthogonal choice guaranteed to work?

\begin{lemma}[A disc with a fixed complement]\label{lem:local}
Let $X$ be a nonzero Banach space, $T\in B(X)$, $\lambda_0\in\rho_\ell(T)$, and let $L_0$ be a bounded left inverse of $\lambda_0-T$. If
\[
|\lambda-\lambda_0|<\|L_0\|^{-1},
\]
then $\lambda\in\rho_\ell(T)$ and $X=\Ran(\lambda-T)\dsum\Ker L_0$. In Hilbert space, choosing $L_0=(\lambda_0-T)^+$ gives the radius $\gamma(\lambda_0-T)$.
\end{lemma}
\begin{proof}
The operator $I+(\lambda-\lambda_0)L_0$ is invertible by its Neumann series. Thus
\[
L(\lambda)=[I+(\lambda-\lambda_0)L_0]^{-1}L_0
\]
is a bounded left inverse of $\lambda-T$, and $\Ker L(\lambda)=\Ker L_0$. The complement conclusion follows. This family is analytic and has constant kernel, so it satisfies the resolvent identity. The Hilbert-space radius follows from $\|L_0\|^{-1}=\gamma(\lambda_0-T)$.
\end{proof}

For the operator in Proposition~\ref{q:hilbert} the guaranteed radius at zero is strictly less than $a$. Indeed, $U_+^*PU_+=I$ gives $\|XU_+y\|=\|y\|$. Writing the input of $T(c)$ as $Xy$ yields
\[
\gamma(\mathsf T)=\gamma(T(c))=\inf_{y\ne0}\frac{\|y\|}{\|Xy\|}
=\frac1{\|X\|}\le\frac1{\sqrt{1+c^2}}<\frac1c=a.
\]
Here $\|Xe_1\|^2=1+c^2$, and tensoring with $I_E$ preserves the lower bound and its optimality by taking orthogonal copies of $T(c)$.

In finite range codimension a complement of one range forms a Fredholm pair with every range on the same component. For the unweighted shift on $H^2(Z)$, with $Z$ any Hilbert space, the orthogonal choice is even exact throughout $\mathbb D$. Solving the adjoint shift equation $S^*h=\overline\lambda h$ for $S=M_z$ gives $h_{j+1}=\overline\lambda h_j$ on Taylor coefficients. Thus the orthogonal complement of the closed range of $\lambda-S$ is $k_\lambda Z=\{k_\lambda v:v\in Z\}$, where $k_\lambda(z)=(1-\overline\lambda z)^{-1}$. The reproducing property gives $\Ran(\lambda-S)=\{f:f(\lambda)=0\}$. Evaluation at $\lambda$ maps $k_{\lambda_0}Z$ bijectively onto $Z$ because $k_{\lambda_0}(\lambda)=(1-\overline{\lambda_0}\lambda)^{-1}\ne0$.

\subsection{Perturbation, direct summands, and approximation}

The similarity orbit of $T\in B(X)$ is $\{ATA^{-1}:A\in\GL(X)\}$. We take its closure in operator norm. Why might approximation by similarities help? If a limit operator has a left resolvent near $K$ and this property persists under small perturbations, then some operator similar to $T$ already has it.

The small-perturbation and approximation arguments have Hilbert-space counterparts in \cite[Lemma~9.9, pp.~12--13]{AFHV}. The case of a diagonal summand with invertible pencil is treated in \cite[Lemma~9.8, p.~12]{AFHV}. We give the Banach-space calculations below. For arbitrary compact perturbations the key additional ingredient is Corollary~\ref{cor:compact}.

\Needspace{13\baselineskip}
\begin{proposition}[Openness of the left-resolvent condition]\label{prop:open}
For a nonzero Banach space $X$ and compact $K\subset\C$, let $\mathcal L_X(K)$ consist of the operators in $B(X)$ having a left resolvent on some neighborhood of $K$. This set is open and invariant under similarity. If the norm closure of the similarity orbit of $T$ meets $\mathcal L_X(K)$, then $T\in\mathcal L_X(K)$.

If $Y$ is a Banach space and $T_0\in B(Y)$ satisfies $\sigma(T_0)\cap K=\varnothing$, then
\[
 T\in\mathcal L_X(K)\quad\Longleftrightarrow\quad
 T\oplus T_0\in\mathcal L_{X\oplus Y}(K).
\]
If $T\in\mathcal L_X(K)$, $C\in B(X)$ is compact and $K\subset\rho_\ell(T+C)$, then $T+C\in\mathcal L_X(K)$.

Finally, suppose $N$ complements $\Ran(\lambda-T)$ throughout an open neighborhood $O\subseteq\rho_\ell(T)$ of $K$. One can choose an open $W$ containing $K$, with $\overline W$ compact in $O$, and $\varepsilon>0$ such that the same $N$ complements $\Ran(\lambda-B)$ for every $\lambda\in W$ and every $B\in B(X)$ with $\|B-T\|<\varepsilon$.
\end{proposition}

\begin{proof}
For $K=\varnothing$ every operator belongs to $\mathcal L_X(K)$, and we can take $W=\varnothing$ in the last assertion. Assume henceforth that $K$ is nonempty.

\emph{Small perturbations.} Let $L$ be a left resolvent of $T$ on an open neighborhood $O$ of $K$. Choose an open $W$ containing $K$ with $\overline W$ compact in $O$, for instance a finite union of discs with closures in $O$. Before choosing a perturbation we thus have a uniform bound
\[
M=\max_{\lambda\in\overline W}\|L(\lambda)\|>0.
\]
Write $C=B-T$. To change $\lambda-T$ into $\lambda-B$, we can first recover the input by $L(\lambda)$ and then subtract its image under $C$. In formulas,
\[
G(\lambda)=I-CL(\lambda),\qquad
G(\lambda)(\lambda-T)=\lambda-B.
\]
If $\|C\|M<1$, the Neumann series makes $G(\lambda)$ invertible on $W$ and $L_B(\lambda)=L(\lambda)G(\lambda)^{-1}$ is an analytic left inverse of $\lambda-B$. Since $G(\lambda)$ fixes $\Ker L(\lambda)$ pointwise,
\[
\Ker L_B(\lambda)=G(\lambda)\Ker L(\lambda)=\Ker L(\lambda).
\]
Each component of $W$ lies in one component of $O$, so the kernel is constant on each component and the resolvent identity follows. Neumann inversion also gives
\[
\sup_{\lambda\in W}\|L_B(\lambda)\|
\le \frac{M}{1-\|C\|M}.
\]
This proves openness. If $N$ is a common complement throughout $O$, choose $L$ with kernel $N$. The same calculation with $\varepsilon=1/M$ proves the assertion about this fixed complement on $W$.

\emph{Direct summands.} Restrict the resolvent neighborhood to its intersection with $\C\setminus\sigma(T_0)$, still a neighborhood of $K$. If $L$ is a left resolvent of $T\oplus T_0$, the equation $L(\lambda)\operatorname{diag}(\lambda-T,\lambda-T_0)=I$ forces the upper-right block of $L(\lambda)$ to vanish. The upper-left block is a left inverse of $\lambda-T$ and satisfies the resolvent identity by taking that block in the identity for $L$. Conversely, a left resolvent of $T$ and the ordinary resolvent of $T_0$ give a diagonal left resolvent of $T\oplus T_0$.

\emph{Compact perturbations.} The components of $O$ are open and disjoint, so only finitely many meet $K$ by compactness. For each such component $V$, the set $K\cap V$ is compact because its complement in $K$ is the union of the other components intersected with $K$. Apply Corollary~\ref{cor:compact} on $V$ to $K\cap V$. The resulting left resolvents of $T+C$ on disjoint neighborhoods define a left resolvent on their union, since the identity is required only within each component.

\emph{Similarity and approximation.} Conjugation transports a left resolvent, proving similarity invariance. If $B=\lim_n A_nTA_n^{-1}\in\mathcal L_X(K)$, openness at $B$ gives $A_nTA_n^{-1}\in\mathcal L_X(K)$ for some $n$. Hence $T\in\mathcal L_X(K)$.
\end{proof}

The direction of approximation matters. With $D_n=\operatorname{diag}(1,n^{-1},n^{-1},\ldots)$, the operators $D_nU_+D_n^{-1}$ belong to $\mathcal L_{\ell^2}(\{0\})$. Their shift weights are $1/n,1,1,\ldots$, so they converge in norm to a shift killing $e_1$. This limit has no left inverse at zero.

To use the orbit criterion, seek an operator $B$ in the norm closure of the similarity orbit of $T$ and a connected open set $V$ with $K\subset V\subseteq\rho_\ell(B)$ on which the ranges of $\lambda-B$ have a common or Fredholm complement. Theorem~\ref{thm:fredholm} then gives a left resolvent for $B$ near $K$. The same argument applies to the orbit of $T\oplus T_0$ when $\sigma(T_0)$ misses $K$. Without a prescribed class of limit operators, meeting the open set $\mathcal L_X(K)$ is equivalent to membership in it, since $T$ belongs to its own orbit.

\begin{remark}[Compression requires a bounded projection]
Suppose a Banach space $X$ is a closed subspace of $Y$, $\tilde T\in B(Y)$ extends $T$, and $P:Y\to X$ is a bounded projection. On a set where $R(\lambda)=(\lambda-\tilde T)^{-1}$ exists,
\[
L(\lambda)=P R(\lambda)|_X
\]
is an analytic left inverse of $\lambda-T$, since $R(\lambda)(\lambda-\tilde T)=I_Y$. If in addition $R(\lambda)\Ker P\subseteq\Ker P$ for every parameter, then $PR(\lambda)=PR(\lambda)P$, and compression of the ordinary resolvent identity gives the left-resolvent identity. Without a bounded projection the displayed compression is not defined as a bounded $X$-valued operator by the inclusion $X\subset Y$ alone. The Hilbert-space construction recalled in \cite[Lemma 3.1 and \S3.2]{BM99} has an orthogonal projection available.
\end{remark}

\Needspace{10\baselineskip}
The two Hilbert-space examples separate the existence of a common complement from its selection by orthogonality. For the weighted multiplier of Theorem~\ref{thm:A} a line can be chosen near each compact subset of the disc, but no line works throughout the disc. This obstruction survives every similarity. The size of the perturbation needed to reach a shift depends on the Hilbert norm, and in the compression model a rank-one perturbation suffices. For the operator of Theorem~\ref{thm:B} a common complementary line does exist on the disc. The orthogonal complement at zero, however, lies in the range at $\lambda=1/c$, as the scalar calculation in Proposition~\ref{q:hilbert} shows. The Moore--Penrose inverse has spectral radius $c>1$, while an extremal left inverse has spectral radius one.

Given a Fredholm complement on a connected open subset of the left resolvent set of a Banach-space operator, the division procedure changes it in finitely many dimensions to give a common complement near any prescribed compact subset of that domain. The annular example of \cite[Theorem~1.1]{GolCompact}, applied in Section~\ref{sec:open}, shows why the initial choice matters. Even a single circle in the left resolvent set may have no neighborhood on which a Fredholm complement exists.

\appendix
\section{An extension with vanishing upper-right resolvent block}\label{app:extension}

A left resolvent on the disc supplies one fixed complement of every pencil range. To obtain an invertible extension, the auxiliary pencil must supply these missing directions at every parameter. We use a surjective auxiliary pencil whose kernel is parametrized by that complement, and couple its first coordinate to the original space.

Let $T$, $d$, and $D=\{|\lambda|<d\}$ be as in Proposition~\ref{prop:equiv}, and suppose $L$ is a left resolvent on $D$. We prove (4)$\Rightarrow$(5). The common kernel is $N=\Ker L(\lambda)$. If $N=\{0\}$, then $\lambda-T$ is invertible on $D$, and $H'=\{0\}$, $\tilde T=T$ give the required extension. Otherwise $D\subseteq\rho_\ell(T)\cap\sigma(T)$, since every pencil range has nonzero complement $N$. This is the setting of \cite[Theorem~3.3]{BM99}. We give the constant-kernel construction of \cite[\S3.4]{BM99} in coordinates adapted to $N$ and the radius $d$.

The auxiliary Hilbert space is $H'=\ell^2(\N_0,N)$. Here $V$ is its forward shift, $\epsilon:H'\to N$ is the first-coordinate map, and $J:N\to H$ is the inclusion. For the scaled backward shift $B=dV^*$, the equation $(\lambda-B)h=0$ becomes $d h_{j+1}=\lambda h_j$. Thus the first coordinate $h_0=n$ determines a geometric sequence, which belongs to $H'$ when $|\lambda|<d$. Solving $(\lambda-B)h=g$ with $h_0=0$ gives the right inverse below. For $\lambda\in D$, the operators $B,R_\lambda\in B(H')$ and $K_\lambda:N\to H'$ are given by
\[
B=dV^*,\qquad K_\lambda n=(n,(\lambda/d)n,(\lambda/d)^2n,\ldots),
\qquad R_\lambda=-d^{-1}V(I-(\lambda/d)V)^{-1}.
\]
The geometric sum gives $\|K_\lambda n\|^2=\|n\|^2/(1-|\lambda/d|^2)$, and the Neumann series gives boundedness of $R_\lambda$. By construction,
\[
\epsilon K_\lambda=I,\qquad (\lambda-B)K_\lambda=0,\qquad\epsilon R_\lambda=0.
\]
Since $(\lambda-B)V=-d(I-(\lambda/d)V)$, we have $(\lambda-B)R_\lambda=I$. Hence $h-R_\lambda(\lambda-B)h$ belongs to $\Ker(\lambda-B)$ and has first coordinate $\epsilon h$. A kernel vector is determined by that coordinate, so
\[
R_\lambda(\lambda-B)=I-K_\lambda\epsilon.
\]

The map $Q_\lambda=I-(\lambda-T)L(\lambda)$, regarded as an $N$-valued map on $H$, satisfies $Q_\lambda(\lambda-T)=0$ and $Q_\lambda J=I_N$. These identities follow from $L(\lambda)(\lambda-T)=I$ and $L(\lambda)J=0$. The coupling $J\epsilon$ in the extended pencil sends $K_\lambda Q_\lambda$ to $JQ_\lambda$, supplying the part missing from $(\lambda-T)L(\lambda)$. The extension and its inverse are
\[
\tilde T=\begin{pmatrix}T&-J\epsilon\\0&B\end{pmatrix},\qquad
(\lambda-\tilde T)^{-1}
=\begin{pmatrix}L(\lambda)&0\\K_\lambda Q_\lambda&R_\lambda\end{pmatrix}.
\]
In the product $(\lambda-\tilde T)(\lambda-\tilde T)^{-1}$, the upper-right block vanishes because $\epsilon R_\lambda=0$. In the reverse product it vanishes because $L(\lambda)J=0$.

The first product has diagonal blocks $(\lambda-T)L(\lambda)+JQ_\lambda=I$ and $(\lambda-B)R_\lambda=I$, and its lower-left block vanishes because $(\lambda-B)K_\lambda=0$. The reverse product has diagonal blocks $L(\lambda)(\lambda-T)=I$ and $K_\lambda\epsilon+R_\lambda(\lambda-B)=I$, and its lower-left block vanishes because $Q_\lambda(\lambda-T)=0$. Together with the upper-right block identities already noted, these computations show that both products are the identity. The operator $\tilde T$ is bounded and independent of $\lambda$.

\section{The Hilbert-space compact-set theorem}\label{app:hilbert}

Let $T$ be a bounded operator on a separable Hilbert space. By Badea and Mbekhta \cite[Lemma~2.1]{BM99}, every open set with compact closure in $\rho_\ell(T)$ carries a left resolvent of $T$. In finite dimension the ordinary resolvent suffices. In infinite dimension they invoke \cite[Proposition~9.17, pp.~30--32]{AFHV}. That proposition gives a right resolvent on an open set whose closure lies in the right resolvent set and on which the kernel dimension is constant, finite or infinite. The identity in \cite[\S9.2]{AFHV} is required for all pairs of parameters. We apply the result on connected sets.

A nonempty compact subset of a component of $\rho_\ell(T)$ has a connected open neighborhood $V$ with compact closure in that component. Indeed, cover the compact set by finitely many open discs with closures in the component, and join their centers to a fixed point there by paths in the component. For sufficiently small $\varepsilon>0$ the open $\varepsilon$-neighborhood of the connected compact union of the closed discs and paths has the required properties.

Put $V^*=\{\bar\lambda:\lambda\in V\}$. For $\lambda\in\overline V$ the operator $\bar\lambda-T^*$ is surjective, and its kernel dimension equals $\codim\Ran(\lambda-T)$. This number is constant on the component by (F6). Thus the right-resolvent theorem applies to $T^*$ on $V^*$. If $F$ is the resulting right resolvent, put $L(\lambda)=F(\bar\lambda)^*$. Conjugating the parameter and taking adjoints preserves analyticity. Taking adjoints in the right-inverse equation and in the resolvent identity with the parameters interchanged gives
\[
L(\lambda)(\lambda-T)=I,\qquad
L(\lambda)-L(\mu)=(\mu-\lambda)L(\lambda)L(\mu).
\]
This also gives the result on each component of any open set with compact closure in $\rho_\ell(T)$ by applying the argument to the closure of that component.

For finite positive kernel dimension $n$ one can also use \cite[Lemma~3.18, pp.~49--50]{HerreroI} with the correction in \cite[p.~523]{AFHV}. On the set
\[
\Omega_n=\{\zeta\in\rho_r(T^*):\dim\Ker(\zeta-T^*)=n\},
\]
where $\rho_r$ denotes the right resolvent set, the lemma allows the exceptional points to be confined to any prescribed $\varepsilon$-neighborhood of $\partial\Omega_n$. Since $\overline{V^*}$ is compact in $\Omega_n$, a sufficiently small $\varepsilon$ excludes every exceptional point from $\overline{V^*}$. For $n=0$ the ordinary resolvent suffices. For infinite kernel dimension the proof of \cite[Proposition~9.17]{AFHV} uses Hilbert-space approximation. We use this theorem only in its separable Hilbert-space setting and only on relatively compact parameter sets.

\section{Proof of Theorem~\ref{thm:three-norms}}\label{app:metrics}

\subsection*{From the continuous graph to the discrete norm}

We use the notation of Section~\ref{sec:codim1}. The ratio of our $\varepsilon_j$ to the upper bound $(1-a_{j+1}^2)^2\exp(-j/t_{j+1})$ in \cite[Example~2.6]{AM98} is
\[
 (1-t_j/4)^{-2}\exp\{-2\cdot2^j(2^j-j)\}\le(8/7)^2e^{-4}<1 .
\]
Both $\varepsilon_j$ and $b_j-a_j$ are smaller than $t_j/16$. We first estimate all the Blaschke products away from their nearest factors.

The intervals $J_j=\{x:2t_j/3\le1-x\le4t_j/3\}$ cover $[1/3,1)$ with disjoint interiors. For any of the three zero sequences $(\gamma_i)$ write $d_i=1-\gamma_i$, so $15t_i/16\le d_i\le t_i$. For $x\in J_j$ and $i\ne j$,
\[
 v_i=\min\left\{\frac{1-x}{d_i},\frac{d_i}{1-x}\right\}
 \le \tfrac32\,2^{-|i-j|},\qquad
 \frac{|x-\gamma_i|}{1-x\gamma_i}\ge\frac{1-v_i}{1+v_i}.
\]
Since $v_i\le3/4$ and $\sum_{i\ne j}v_i\le3$, the estimate $\log((1+v)/(1-v))\le8v$ for $0\le v\le3/4$ bounds the modulus of the product with factor $j$ omitted below by $e^{-24}$. This also holds after deleting any other factors.

In the two remaining factors for $w$, the denominators are comparable to $t_j$ and the larger numerator is comparable to $|x-a_j|+\varepsilon_j$. Hence
\[
 w(x)\asymp\frac{t_j}{|x-a_j|+\varepsilon_j}\quad(x\in J_j),\qquad
 \int_{J_j}w^2\,dx\asymp\frac{t_j^2}{\varepsilon_j}=W_j .
\]
To compare the integral with sampling, we subtract $f(a_j)$ on each interval. The zero of the difference at $a_j$ cancels the large factor in the weight. For $f\in H^2$ let $Pf$ equal $f(a_j)$ on the interior of $J_j$ and zero elsewhere. By the mean value estimate and the submean inequality on discs of radius $t_j/6$,
\[
 \int_{J_j}w^2|f-Pf|^2\,dx
 \le C t_j^3\sup_{J_j}|f'|^2
 \le C' t_j\int_{|z-a_j|<t_j/2}|f'(z)|^2\,dA(z).
\]
Every $z$ in the larger disc $|z-a_j|<t_j/2$ satisfies $t_j/2<1-|z|<3t_j/2$. Since $t_j=2^{-j}$, at most two such discs contain any one point. For normalized area $dA$, termwise integration gives
\[
 \int_{\mathbb D}(1-|z|^2)|f'(z)|^2\,dA(z)
 =\sum_{k\ge1}\frac{k}{k+1}|\widehat f(k)|^2 .
\]
On $[0,1/3]$ the weight and the evaluation norms are bounded. Thus $\|w(f-Pf)\|_{L^2(0,1)}\le C\|f\|_2$. This estimate holds on all of $H^2$. Since $\|wPf\|_{L^2(0,1)}^2=\sum_j |f(a_j)|^2\int_{J_j}w^2\,dx\asymp\sum_j W_j|f(a_j)|^2$, the triangle inequality in both directions gives $\mathcal G=\mathcal H$ with equivalent norms. The identity intertwines the multipliers.

\subsection*{From the compression to the discrete norm}

Put $p_j(z)=(a_j-z)/(1-a_jz)$ and $A_j=A/p_j$. The product bound and $t_j\le1-a_jb_j\le2t_j$ give
\[
 \inf_j |A_j(a_j)|>0,\qquad
 |B(a_j)|\asymp\sqrt{t_j/W_j},\qquad
 |B(a_j)|\le\sqrt{t_j/W_j}\le e^{-1/t_j}.
\]
The last inequality places the products within the construction of \cite[\S3.6(2)]{VM86}. For this single boundary cluster point we use the stronger two-sided estimate to identify the norm.

To pass from the compression to a scalar function, we need a map on $H^2(\C^2)$ that vanishes precisely on $\Theta H^2$. The determinant of the columns $(A,B)^{\mathsf t}$ and $(h,g)^{\mathsf t}$ gives such a map \cite[pp.~25--26]{VM86},
\[
 R(h,g)=Ag-Bh .
\]
Indeed, $Ag=Bh$ forces $h$ to vanish at every zero of $A$, since $A$ and $B$ have no common zero. Blaschke division gives $h=Aq$, and then $g=Bq$ with $q\in H^2$. Conversely, $R$ vanishes on every such pair.

To solve $R(h,g)=F$ we must have $h(a_j)=-F(a_j)/B(a_j)$. Once $h$ takes these values, $F+Bh$ is divisible by $A$. The estimate $|B(a_j)|^2\asymp t_j/W_j$ explains the sampling weight. We need to interpolate $h$ with a norm bound in terms of $\sum_j t_j|h(a_j)|^2$, which for these data is comparable to $\sum_j W_j|F(a_j)|^2$.

The map $E_{H^2}h=(\sqrt{t_j}h(a_j))_j$ is bounded and has a bounded right inverse, as in the Hardy interpolation theorem of Shapiro and Shields \cite{SS61}. Indeed the kernels $k_j(z)=\sqrt{t_j}/(1-a_jz)$ have Gram entries bounded by $2^{-|i-j|/2}$, so their synthesis operator is bounded by the row sum estimate. Its adjoint is $E_{H^2}$. To interpolate at $a_j$ alone we multiply $k_j$ by $A_j$ and normalize the remaining value. Set
\[
 q_j=\frac{1-a_j^2}{t_j A_j(a_j)}A_j k_j .
\]
Then $E_{H^2}q_j$ is the $j$th coordinate vector. The scalar prefactors are uniformly bounded. On the circle $A_j k_j=-A\bar z\,\overline{k_j}$, so synthesis with the $q_j$ is bounded by the preceding estimate applied to conjugated coefficients. Thus $Qy=\sum_j y_jq_j$ defines a bounded right inverse of $E_{H^2}$.

For $F=Ag-Bh$ we have $\|F\|_2\le\|g\|_2+\|h\|_2$ and
\[
 \sum_j W_j|F(a_j)|^2=\sum_j W_j|B(a_j)|^2|h(a_j)|^2
 \le\sum_j t_j|h(a_j)|^2\le\|E_{H^2}\|^2\|h\|_2^2 .
\]
Thus $R$ is bounded into $\mathcal H$. Conversely, for $F\in\mathcal H$ put
\[
 h=Q\big((- \sqrt{t_j} F(a_j)/B(a_j))_j\big),\qquad
 g=(F+Bh)/A .
\]
Since $t_j/|B(a_j)|^2\le C W_j$, the data have norm at most $C\|F\|_{\mathcal H}$ in $\ell^2$. Blaschke division gives $g\in H^2$ and $\|g\|_2\le\|F\|_2+\|h\|_2$. Projection of $(h,g)$ onto $\mathcal K$ leaves its image unchanged. Thus $X=R|_{\mathcal K}$ is a bounded isomorphism onto $\mathcal H$, and $XT_\Theta=T_dX$ since $RP_{\mathcal K}=R$ and $RM_z=T_dR$. This is the quotient construction in the proof of \cite[Theorem~2.5]{Gamal} for the algebraic sum $AH^2+BH^2$. Indeed, multiplication by either product is bounded from $H^2$ into $\mathcal H$ by the estimate for $R$, and bounded below by the Hardy norm.

All the bounds in this compression argument hold uniformly for products and norms restricted to $j\ge N$. Restoring the finitely many omitted evaluations gives an equivalent norm for each fixed $N$, since each evaluation is bounded on $H^2$. The constants for this last step can depend on $N$.

\smallskip
\noindent\emph{Comparison with interpolation theory.}
The same weight can be read from Hartmann's trace criterion. For $F\in H^2$, membership in $AH^2+BH^2$ is equivalent to the existence of an $H^2$ function taking the values $F(a_j)$ and $0$ at $a_j$ and $b_j$, respectively, for every $j$. Indeed, for $F=Ag-Bh$ the function $-Bh$ interpolates these data. Conversely, any such interpolant is divisible by $B$ and its difference from $F$ is divisible by $A$.

Why does the criterion treat each pair separately? By Carleson's interpolation criterion, the product bound makes each sequence interpolating for $H^\infty$. The bounds on $d_i$ give pseudohyperbolic separation at least $7/23$ for points with different indices, even across the two sequences. Within a pair, $\rho(a_j,b_j)\le e^{-4}/\sqrt2<7/184$. Let $\rho_0$ be the smaller of the two within-sequence separation infima. Since $7/184\le\rho_0/8\le1/8<7/23$, the pseudohyperbolic disc of radius $\rho_0/8$ centered at either member of a pair meets the union of the sequences in just that pair.

For these data the first pseudohyperbolic divided difference has modulus $|F(a_j)|/\rho(a_j,b_j)$ in the convention of \cite[Definition~3.4, Theorem~3.7 and Corollary~3.11]{Hartmann}. Since $1-|z|^2\asymp t_j$ at both points, the corresponding weighted square is comparable to
\[
 t_j\frac{|F(a_j)|^2}{\rho(a_j,b_j)^2}\asymp W_j|F(a_j)|^2 .
\]

\subsection*{Optimality of the polar isometry}

For the operator norm, best approximation by the polar factor among partial isometries with the same kernel is \cite[Corollary~2.5]{Chiumiento}. For contractions, a direct argument gives the comparison at every index.

Let $R=V|R|$ be any bounded-below contraction with $D=I-R^*R$ compact. Then $V$ is an isometry and
\[
 |R-V|=I-|R|,\qquad s_n(R-V)=q(s_n(D)),\qquad
 q(d)=1-\sqrt{1-d},\quad d/2\le q(d)\le d .
\]
If $s_n(D)>0$, on the span of the first $n$ eigenvectors of $D$ every unit vector $f$ satisfies $\|Rf\|\le\sqrt{1-s_n(D)}$. For each operator $F$ of rank less than $n$ we may choose such a vector in $\Ker F$. Then for any isometry $U$,
\[
 \|R-U-F\|\ge\|Rf-Uf\|\ge1-\sqrt{1-s_n(D)}=s_n(R-V).
\]
Taking the infimum over $F$ gives the asserted lower bound. The case $s_n(D)=0$ is immediate.

\subsection*{The discrete multiplier}

Write $D_d=I-T_d^*T_d$, $Ef=(\sqrt{W_j}f(a_j))_j$ and $\Delta_j=1-a_j^2$. As in Corollary~\ref{cor:weighted-geometric}, $D_d=E^*\operatorname{diag}(\Delta_j)E$ with $\|E\|\le1$, so $s_n(D_d)\le\Delta_n$. To approach this bound we seek vectors whose norm comes almost entirely from their sample values. For $y$ supported on the first $n$ coordinates put $f=Q((\sqrt{t_j/W_j}\,y_j)_j)$. Then $Ef=y$ and
\[
 \|f\|_{\mathcal H}^2\le\sum_{j\le n}(1+\|Q\|^2t_j/W_j)|y_j|^2,\qquad
 \langle D_df,f\rangle_{\mathcal H}=\sum_{j\le n}\Delta_j|y_j|^2 .
\]
These functions form an $n$-dimensional space. By the min--max principle,
\[
 s_n(D_d)\ge\min_{j\le n}\frac{\Delta_j}{1+\|Q\|^2t_j/W_j}\sim\Delta_n .
\]
Indeed every fixed initial segment has positive minimum, while on a sufficiently late tail the denominators are uniformly as close to one as desired. Since $q(d)\sim d/2$ at zero, $s_n(T_d-V_d)\sim t_n$. Purity follows from Proposition~\ref{prop:subnormal-schatten}.

\subsection*{The continuous multiplier}

Subtracting the squared graph norms of $f$ and $zf$ gives $D_c=I-T_c^*T_c=F^*F$ for the bounded map $F:\mathcal G\to L^2(0,1)$ given by $Ff(x)=\sqrt{1-x^2}\,w(x)f(x)$. We compare it with ordinary Hardy restriction
\[
 Jh(x)=\sqrt{1-x^2}\,h(x),\qquad J:H^2\longrightarrow L^2(0,1),\qquad \Lambda=J^*J.
\]
Parfenov's embedding \cite[(1), p.~82, and Corollary~1, (5), p.~83]{Parfenov} takes values in $L^2([0,1],p(x)\,dx)$. Here $p(x)=1-x^2$ decreases to zero and $1-x\le p(x)\le2(1-x)$. Multiplication by $\sqrt p$ identifies that target unitarily with $L^2(0,1)$. Thus the power-weight estimate gives $-\log s_n(J)\asymp\sqrt n$, and $s_n(\Lambda)=s_n(J)^2$. We must still compare the two norms in the presence of the unbounded factor $w$.

We want a multiplier that absorbs the weight without cancellation between the products. Normalize both products to be real on $(0,1)$. Then $m=I_1+iI_2$ satisfies $1\le w|m|\le\sqrt2$ there. By Hilbert's inequality for the matrix $(1/(k+l+1))_{k,l\ge0}$,
\[
 \int_0^1|h(x)|^2\,dx\le\pi\|h\|_2^2 .
\]
Consequently $M_m:H^2\to\mathcal G$ has squared norm at most $4+2\pi$, and $M_m^*D_c M_m\ge\Lambda$. This direction of the comparison holds for every graph of \cite[Example~2.6]{AM98}.

For the reverse estimate use the chosen dyadic sequence. Put $P_k=\prod_{j\le k}p_j$ and $Q_k=I_1/P_k$, taking $I_1=A$. On $0\le x\le1-2t_k/3$ the factors in $Q_k$ have $t_j/(1-x)\le(3/2)2^{-(j-k)}$ for $j>k$. Thus $|Q_k|\ge c>0$ there by the product estimate. Impose $f(a_j)=0$ for $j\le k$ and write $f=P_k h$. Then $\|h\|_2=\|f\|_2$ and $w|f|\le c^{-1}|h|$ on this interval since $w|I_1|\le1$. Require also that $h$ be orthogonal to the first $n-1$ eigenvectors of $\Lambda$. These are at most $k+n-1$ bounded linear conditions in all, since division by $P_k$ on this subspace preserves the Hardy norm. Denote the resulting closed subspace of $\mathcal G$ by $L_{n,k}$. The remaining interval has $1-x^2\le4t_k/3$. Hence on this subspace
\[
 \|Ff\|^2\le c^{-2}s_n(\Lambda)\|h\|_2^2+\tfrac43 t_k\|f\|_{\mathcal G}^2 .
\]
The operator $F P_{L_{n,k}^\perp}$, with $P_{L_{n,k}^\perp}$ the orthogonal projection in $\mathcal G$, has rank at most $k+n-1$. The last bound for unit vectors controls the squared norm of the error, which tends to zero as $n,k\to\infty$. Thus $D_c$ is compact. Since $\Lambda\le M_m^*D_cM_m$, the min--max principle and the ideal inequality for singular values give the first bound below. The subspace just constructed gives the second.
\[
 \frac{s_n(\Lambda)}{4+2\pi}\le s_n(D_c),\qquad
 s_{n+k}(D_c)\le c^{-2}s_n(\Lambda)+\tfrac43\,2^{-k}.
\]
Taking $k=n$ bounds $s_{2n}(D_c)$ above by $C e^{-c_1\sqrt n}$ for some $C,c_1>0$. Monotonicity gives the same order of upper bound at odd indices. The first inequality gives $s_n(D_c)\ge c_2 e^{-C_2\sqrt n}$ for some $c_2,C_2>0$. Thus $D_c$ is trace class and the bounds $d/2\le q(d)\le d$ give the claimed logarithmic order for $T_c-V_c$.

The continuous multiplier is subnormal by restriction of the normal multiplication operator on $L^2(\mathbb T)\oplus L^2(0,1)$ to the graph of $f\mapsto wf$. It is bounded below with range of codimension one by similarity, and $\bigcap_{n\ge1}\Ran T_c^n=0$ by analytic vanishing. The Wold decomposition argument in Proposition~\ref{prop:subnormal-schatten} therefore applies to $V_c$.

\subsection*{The compression}

Rank-one perturbations to shifts in this defect class go back to Nakamura, as recorded in \cite[Lemma~2.3 and p.~112]{TW98}. Benhida and Timotin give a sufficient condition for purity and prove purity for almost every isometry in their family of perturbations \cite[Proposition~5.3 and Theorem~5.5]{BT00}. Here we need purity for the particular polar isometry that realizes the minimum above.

Let $S=M_z$ on $H^2(\C^2)$, $b=S^*\Theta$, $r=\|\Theta(0)\|$, $u=\Theta(0)/r$ and $e$ a unit vector perpendicular to $u$ in $\C^2$. We have $0<A(0)<B(0)<1$, so $0<r<1$. Since $\Theta$ is an inner column, $\langle b,\Theta h\rangle=\langle\Theta,z\Theta h\rangle=\langle1,zh\rangle=0$ for all $h\in H^2$. For $f\in\mathcal K$, $zf\perp z\Theta H^2$. Consequently, with inner products linear in the first variable,
\[
 T_\Theta f=zf-\Theta\langle f,b\rangle,\qquad
 (I-T_\Theta^*T_\Theta)f=\langle f,b\rangle b,\qquad
 \|b\|^2=1-r^2 .
\]
As $T_\Theta b=r^2\Theta-ru$, the polar isometry agrees with $T_\Theta$ on $b^\perp$ and sends $b$ to $T_\Theta b/r$. Thus $V_\Theta f$ is the sum of $T_\Theta f$ and $(1/r-1)\langle f,b\rangle T_\Theta b/(1-r^2)$. Substitution gives
\[
 V_\Theta f=zf-\frac{\Theta+u}{1+r}\langle f,b\rangle .
\]
Write $\Theta=\phi u+\psi e$. The unequal positive values at zero give
\[
 \|\phi\|_\infty\le
 \frac{A(0)+B(0)}{\sqrt{2(A(0)^2+B(0)^2)}}<1 .
\]
To intertwine $V_\Theta$ with multiplication by $z$ we seek a row of analytic multipliers annihilating the correction direction $\Theta+u$. Its $u$-coordinate $1+\phi$ has a bounded analytic inverse. For $f=f_u u+f_e e$ in $H^2(\C^2)$ set
\[
 Yf=f_e-\frac{\psi f_u}{1+\phi}.
\]
This bounded map to $H^2$ kills $\Theta+u$ and commutes with multiplication by $z$, so $YV_\Theta f=zYf$ for $f\in\mathcal K$.

The restriction of $Y$ to $\mathcal K$ is injective. Indeed, if $f\in\mathcal K$ and $Yf=0$, put $h=f_u/(1+\phi)$. Then $f=(\Theta+u)h$ and
\[
 0=\langle f,\Theta h\rangle=\|h\|_2^2+\langle uh,\Theta h\rangle,\qquad
 |\langle uh,\Theta h\rangle|\le\|\phi\|_\infty\|h\|_2^2.
\]
Since $\|\phi\|_\infty<1$, we get $h=0$. If $f\in\bigcap_{n\ge1}V_\Theta^n\mathcal K$, then $Yf\in\bigcap_{n\ge1}z^nH^2=0$, hence $f=0$. Finally $T_\Theta^*=S^*|_{\mathcal K}$ and the constants in $\mathcal K$ are precisely the vectors perpendicular to $\Theta(0)$. Thus $\Ker V_\Theta^*=\Ker T_\Theta^*=\C e$. The Wold decomposition gives a pure shift of multiplicity one.

The powers of $T_\Theta^*$ tend strongly to zero because they are restrictions of the powers of the backward shift. The two defect ranks are $1$ and $2$, since $I-T_\Theta T_\Theta^*=(I-V_\Theta V_\Theta^*)+V_\Theta(I-T_\Theta^*T_\Theta)V_\Theta^*$ is a sum with orthogonal ranges.

The only nonzero singular value of $T_\Theta-V_\Theta$ is $q(1-r^2)=1-r$. Let $\Theta_N$ be the column formed from the products over $j\ge N$, both positive at zero, and set $r_N=\|\Theta_N(0)\|$. The same proof applies to these tails, and $1-r_N\le1-\prod_{j\ge N}a_j\le\sum_{j\ge N}t_j=2t_N$. This completes the proof of Theorem~\ref{thm:three-norms}.

\section*{Acknowledgment}

The author would like to acknowledge the valuable resources and support provided by the library of the Harish-Chandra Research Institute (HRI), Prayagraj (Allahabad), India, during his five-year visiting period at the institute. Work on the problems from the paper of Prof. Mbekhta, as well as part of the principal ideas pertaining to this program, was conceived sometime around 2018. This support was greatly facilitated by the then-director, Prof. Pinaki Majumdar, to whom the author is infinitely grateful, as those years played a foundational role in his unhindered mathematical and scientific pursuits. The author also expresses his immense gratitude to Prof. Ilya Spitkovsky (NYU Abu Dhabi) for his continued academic support. Finally, the author is thankful to his students at various universities for supplying him with several useful monographs and papers after he moved away from HRI.

\end{document}